\documentclass[hidelinks,onefignum,onetabnum]{siamart250211}

\usepackage{bm,bbm}
\usepackage{subfigure}
\usepackage{color}
\usepackage{array, makecell, booktabs}
\usepackage{enumitem}
\usepackage{lipsum}
\usepackage{amsfonts}
\usepackage{graphicx}
\usepackage{epstopdf}
\usepackage{algorithmic}
\ifpdf
  \DeclareGraphicsExtensions{.eps,.pdf,.png,.jpg}
\else
  \DeclareGraphicsExtensions{.eps}
\fi

\newsiamremark{remark}{Remark}
\newsiamremark{hypothesis}{Hypothesis}
\crefname{hypothesis}{Hypothesis}{Hypotheses}
\newsiamthm{claim}{Claim}
\newsiamremark{fact}{Fact}
\crefname{fact}{Fact}{Facts}

\headers{Dynamical low-rank method for the Wigner equation}{S. Shao and Y. Shao}

\title{Dynamical low-rank methods for the Wigner equation II: Low-regularity potentials\thanks{Submitted to the editors DATE.
\funding{This research was supported by the National Natural Science Foundation of China (Nos. 12325112, 12288101) and the High-performance Computing Platform of Peking University.}}}

\author{Sihong Shao\thanks{CAPT, LMAM and School of Mathematical Sciences, Peking University, Beijing 100871, China
  (\email{sihong@math.pku.edu.cn}).}
\and Yuehan Shao\thanks{CAPT, LMAM and School of Mathematical Sciences, Peking University, Beijing 100871, China 
  (\email{joshao@pku.edu.cn}).}
}

\usepackage{amsopn}

\newcommand\D{\textup{d}}

\def\mi{\mathrm{i}}
\def\me{\mathrm{e}}

\def\ba{\bm{a}}

\def\bx{\bm{x}}
\def\bz{\bm{z}}
\def\bk{\bm{k}}

\def\bq{\bm{q}}
\def\by{\bm{y}}

\def\bxi{\bm{\xi}}

\def\pdo{{\rm \Psi} \textup{DO}}

\crefname{subsection}{Section}{Sections}
\Crefname{subsection}{Section}{Sections}

\hypersetup{
	pdftitle={Dynamical low-rank methods for the Wigner equation II: Low-regularity potentials},
	pdfauthor={S. Shao and Y. Shao}
}

\begin{document}

\maketitle

\begin{abstract}
In this second paper, we develop a dynamical low-rank approximation method for the Wigner equation tailored to low-regularity potentials. 
Instead of separating the spatial coordinate $\bx$ from the relative coordinate $\by$ in the difference potential $D_V(\bx,\by)$, we separate the Wigner kernel $V_w(\bx,\bk)$ across the Fourier conjugate pairs $z_\ell=(x_\ell,k_\ell)$, $\ell=1,\ldots,d$, where $d\geq 2$ is the spatial dimension. 
Although $V_w$ depends on twice as many scalar variables as $V$, its ranks admit explicit bounds.
Under suitable integrability assumptions, we show that the real canonical polyadic rank of $V_w$ is at most $2^{d-1}$ times that of $V$ and that each tensor train (TT) rank is at most twice the corresponding rank of $V$.
The $d$-dimensional convolution in the pseudodifferential operator then reduces to 1D convolutions acting on the TT cores of the Wigner function, which we evolve using a TT projector-splitting integrator.
For the 2D logarithmic and 3D Coulomb potentials, we approximate the singular radial factor of the kernel by a sum of Gaussians, bound the resulting convolution error, and compress the expansion. 
In 4D phase space, the method agrees well with full-grid solutions for the reduced Wigner functions while substantially reducing both storage requirements and computational time per step. 
In 6D phase space, it resolves the reflection of a Gaussian wave packet at a rectangular barrier on a $200^6$ grid and its motion in an attractive Coulomb field on a $100^6$ grid.
\end{abstract}



\section{Introduction}
The Wigner equation gives a phase-space formulation of quantum mechanics \cite{wigner1932quantum} and is widely used in quantum optics \cite{schleich2015quantum} and electron transport \cite{jacoboni2001quantum,jacoboni2004wignerfunction}. 
Low-regularity potentials arise naturally in these applications: piecewise constant potentials model abrupt barriers in layered semiconductor devices \cite{frensley1987wignerfunction,chen2006novel}, and the Coulomb interaction between point charges is singular at the origin \cite{shao2023nonlocalization}. 
In 3D Coulomb dynamics, the difficulty posed by the singularity is compounded by the dimensionality of phase space. A full-grid solver must evolve a 6D Wigner function and evaluate a 3D convolution at each spatial grid point at every time step \cite{xiong2023characteristicspectralmixed}.

For a time-independent low-regularity potential $V$, the Wigner function $f$ satisfies
\begin{equation}
	\frac{\partial}{\partial t} f(\bx, \bk, t)=-\frac{\hbar \bk}{m} \cdot \nabla_{\bx} f(\bx, \bk, t)+\Theta_V[f](\bx, \bk, t):=\mathcal{L}f, \label{wigner}
\end{equation}
where $\bx\in\Omega_{\bx}\subseteq\mathbb{R}^d$ denotes position, $\bk\in\Omega_{\bk}\subseteq\mathbb{R}^d$ denotes the wave vector, $m$ is the particle mass, and $\hbar$ is the reduced Planck constant.
Throughout this paper, we denote the Fourier conjugate pairs by
$z_\ell=(x_\ell,k_\ell)$, $\ell=1,\ldots,d$.
The potential enters through the pseudodifferential operator ($\pdo$)
\begin{align}
	\Theta_V[f](\bx, \bk, t)&=\int_{\mathbb{R}^d} f\left(\bx, \bk^{\prime}, t\right) V_w(\bx,\bk-\bk^{\prime}) \D \bk^{\prime},\label{Vw to theta}\\
	V_w(\bx,\bk)&=\frac{1}{\mi \hbar(2 \pi)^d}\int_{\mathbb{R}^d} \me^{-\mi \bk\cdot\by} D_V(\bx, \by)\D \by, \label{Vw}\\
	D_V(\bx, \by) &= V\left(\bx + \frac{\by}{2}\right) - V\left(\bx - \frac{\by}{2}\right).
\end{align}

In our previous work \cite{shao2026dynamical}, we used dynamical low-rank approximation (DLRA) \cite{koch2007dynamical} to solve the Wigner equation.
To evaluate $\Theta_V[f]$, we separated the spatial coordinate $\bx$ from the relative coordinate $\by$ in $D_V$ via a truncated singular value decomposition (SVD) of the sampled matrix.
For $V\in L^2_{\mathrm{loc}}(\mathbb R^d)$, the Schmidt decomposition theorem \cite{schmidt1907zur} still permits
the separation of $\bx$ and $\by$ in $D_V$ in the $L^2$ sense on bounded product domains.
However, even when such a separated representation exists, sampling $D_V$ on a grid may introduce errors that are difficult to control before rank truncation. 
For example, when $V(\bx)$ is piecewise constant, the jumps of $D_V$ in $\by$ shift with $\bx$ and may be difficult to resolve on a fixed $\by$-grid. 

An alternative is to apply the Fourier transform in $\by$ first and then separate the resulting Wigner kernel $V_w$ in \eqref{Vw}. 
For integrable potentials, $V_w$ is continuous even when $D_V$ is discontinuous and is therefore easier to sample. 
Improved regularity alone, however, does not guarantee a low separation rank (see \cref{rem:fourier-schmidt}).
The rank also depends on how the phase-space variables are grouped.

In this work, we exploit the structure of the Wigner kernel to develop a DLRA method tailored to low-regularity potentials.
Our main contributions are threefold.

\begin{itemize}
	\item \emph{Separation across Fourier conjugate pairs.}
	Motivated by the factorization
	$\me^{2\mi\bx\cdot\bk}=\prod_{\ell=1}^d\me^{2\mi x_\ell k_\ell}$,
	we separate the Wigner kernel $V_w$ with respect to
	$z_1,\ldots,z_d$. Under suitable integrability assumptions,
	we establish bounds on the real canonical polyadic (CP) and
	tensor train (TT) ranks of $V_w$ in terms of those of $V$.
	These bounds are independent of the computational domain
	and grid resolution.

	\item \emph{Low-rank time integration.}
	This separation of $V_w$ reduces the
	evaluation of $\Theta_V[f]$ to 1D convolutions on the TT
	cores of $f$. Within the TT projector-splitting framework
	\cite{lubich2015time}, we derive the corresponding local
	evolution equations and analyze their computational cost.

	\item \emph{Weakly singular Wigner kernels.}
	For the 2D logarithmic and 3D Coulomb potentials, we
	approximate the common singular factor $|\bk|^{-2}$
	by a sum of Gaussians (SOG)
	\cite{beylkin2005Approximation}, which naturally yields
	a separated representation. We establish convolution error
	estimates to guide the choice of the SOG parameters and
	further compress the expansion to reduce the computational
	cost.
\end{itemize}

The remainder of this paper is organized as follows.
\Cref{sec::Two modifications} presents the separated
representations of the Wigner kernel and the associated rank
estimates. \Cref{sec::The projector-splitting integrator}
develops the numerical scheme.
\Cref{sec::Weakly singular Wigner kernel} addresses weakly
singular kernels.
\Cref{sec::Numerical experiments} presents numerical experiments
in 4D and 6D phase space, followed by conclusions and discussion
in \Cref{sec::Conclusion and discussion}.

\section{Separation of the Wigner kernel}
\label{sec::Two modifications}
For a real-valued potential $V\in L^1(\mathbb R^d)$, the Wigner
kernel $V_w$ is continuous in $(\bx,\bk)$ even when
$V$ is discontinuous.
To see this, we express $V_w$ in
terms of the Fourier transform of $V$,
\[
 \widehat V(\bxi)=\int_{\mathbb R^d}\me^{-\mi\bxi\cdot\bx}V(\bx)\,\D\bx.
\]
Making the changes of variables $\by'=\bx+\by/2$ and $\by'=\bx-\by/2$
in the two terms of \eqref{Vw}, respectively, and using
$\widehat V(-2\bk)=\overline{\widehat V(2\bk)}$, we obtain
\begin{equation}\label{hatVtoVw}
 V_w(\bx,\bk)=c_d\operatorname{Im}
 \big[\me^{2\mi\bx\cdot\bk}\widehat V(2\bk)\big],
 \qquad c_d=\frac{2^{d+1}}{\hbar(2\pi)^d}.
\end{equation}
The asserted continuity follows from \eqref{hatVtoVw} and the continuity of $\widehat V$. 
For a compactly supported piecewise polynomial potential, $\widehat V$ is entire and $V_w$ is real analytic in $\bk$ for each fixed $\bx$. 
Given the continuity of $V_w$, a natural approach is to apply a truncated SVD to its sampled matrix and obtain
a separated approximation of the form
\begin{equation}\label{xk-separation}
	V_w(\bx,\bk)\approx\sum_{s=1}^{R_{xk}}
	V_{X,s}(\bx)V_{K,s}(\bk).
\end{equation}

\begin{remark}\label{rem:fourier-schmidt}
	For $V\in L^2(\mathbb R^d)$ and bounded $\Omega_{\bx}$,
	Plancherel's theorem and \eqref{Vw} yield
	\[
	\sigma_s(V_w)=\frac{1}{\hbar(2\pi)^{d/2}}\,\sigma_s(D_V),
	\]
	where the Schmidt singular values correspond to the partitions
	$\bx$-$\bk$ and $\bx$-$\by$, respectively, with
	$\bk,\by\in\mathbb R^d$. Thus the relative singular value decay is unchanged. 
\end{remark}

\subsection{Separation across Fourier conjugate pairs}
\begin{figure}[h!]
	\centering
	\subfigure[The function $\sin(2xk)$.\label{fig::sin2xk_plot}]
	{\includegraphics[width=0.46\textwidth]{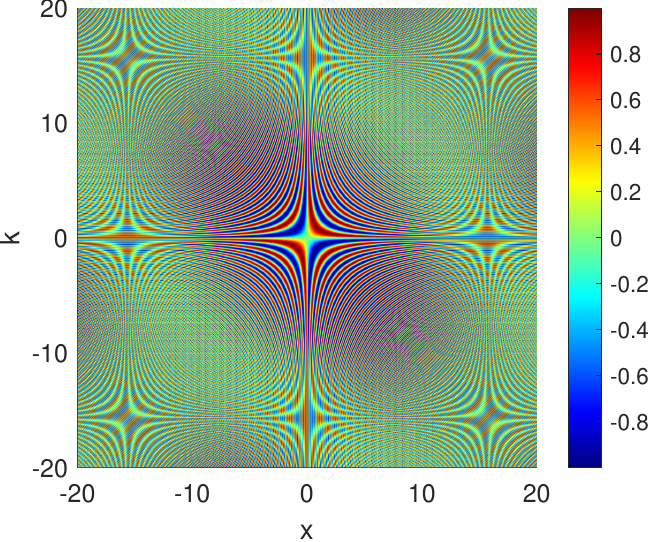}}
	\subfigure[Singular values of the sampled matrix.\label{fig::sin2xk_svd}]
	{\includegraphics[width=0.46\textwidth]{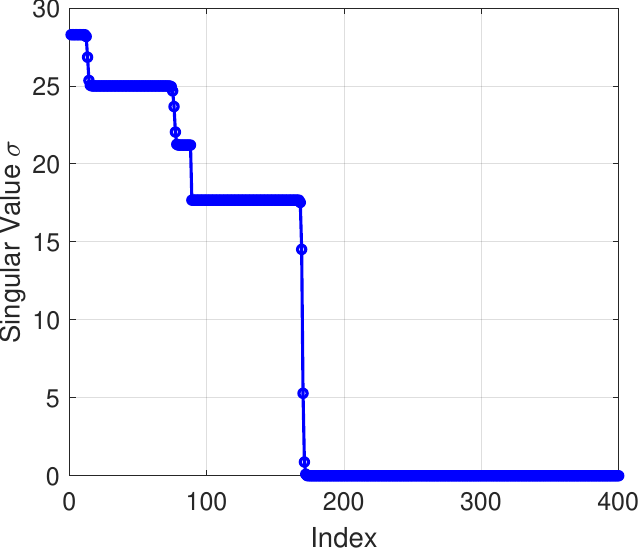}}
	\caption{Separation of $x$ and $k$ for the 1D Dirac potential.}
	\label{fig::analysis_xk}
\end{figure}

Although the improved regularity of $V_w$ facilitates grid sampling, the oscillatory factor in \eqref{hatVtoVw} may still lead to a large separation rank $R_{xk}$ in \eqref{xk-separation}. 
To isolate the effect of this factor, we first consider the 1D Dirac potential $V(x)=\alpha\delta(x)$.
For this potential, which lies outside $L^2_{\mathrm{loc}}$, \eqref{hatVtoVw} still holds with $\widehat V=\alpha$ and gives the smooth kernel
\begin{equation}\label{example::delta_Vw}
	V_w(x,k)=\frac{2\alpha}{\hbar\pi}\sin(2xk).
\end{equation}
Figure~\ref{fig::analysis_xk} shows $\sin(2xk)$ on a uniform $400\times400$ grid over $[-20,20]^2$ and the singular values of the
resulting matrix. 
At least 150 singular values exceed 15. 
Consequently, even the best approximation of rank less than 150 has an error greater than 15 in the matrix spectral norm \cite{eckart1936approximation}.

In higher dimensions, however, we can keep each Fourier conjugate pair $z_\ell$ intact and separate $V_w$ across the pairs.
To illustrate this idea, consider the 2D Dirac potential $V(\bx)=\alpha\delta(x_1)\delta(x_2)$, whose Wigner kernel reads
\begin{equation}\label{example::2Ddelta_Vw}
	V_w(\bx,\bk)=\frac{2\alpha}{\hbar\pi^2}
	\sin(2x_1k_1+2x_2k_2).
\end{equation}
We separate $z_1$ and $z_2$ using the identity
\[
\sin(2\bx\cdot\bk)=
\sin(2x_1k_1)\cos(2x_2k_2)+\cos(2x_1k_1)\sin(2x_2k_2).
\]
Thus the Wigner kernel admits the two-term representation
\begin{equation}\label{12-separation}
	V_w(\bx,\bk)=\sum_{s=1}^2 U_{1,s}(z_1)U_{2,s}(z_2),
\end{equation}
independently of the domain size and the resolution of the tensor-product grid.

More generally, suppose that $V(\bx)=\sum_{i=1}^P V_{1,i}(x_1)V_{2,i}(x_2)$
with real-valued integrable factors. Let
\[
A_{\ell,i}(z_\ell)+\mi B_{\ell,i}(z_\ell)
=\me^{2\mi x_\ell k_\ell}\widehat V_{\ell,i}(2k_\ell),
\qquad \ell=1,2,
\]
where $A_{\ell,i}$ and $B_{\ell,i}$ are real-valued. 
It follows from \eqref{hatVtoVw} that
\begin{equation}\label{special Vw}
	V_w(\bx,\bk)=c_2\sum_{i=1}^P
	\big[A_{1,i}(z_1)B_{2,i}(z_2)+B_{1,i}(z_1)A_{2,i}(z_2)\big].
\end{equation}
Hence the separation rank of $V_w$ in $z_1$ and $z_2$ is at most $2P$.
We next extend this observation to arbitrary $d\geq2$.

\subsection{CP and TT representations in higher dimensions}
We consider the CP \cite{hitchcock1927expression,kolda2009tensor}
and TT \cite{oseledets2011tensortrain} decompositions of $V$ in
$x_1,\ldots,x_d$. 
In both cases, the Fourier transform in \eqref{hatVtoVw} can be evaluated one variable at a time. 
Throughout this paper, $P$ and $R$ denote the numbers of terms in the real CP representations of $V$ in
$x_1,\ldots,x_d$ and of $V_w$ in $z_1,\ldots,z_d$, respectively.

\begin{theorem}[CP representation]\label{thm:wigner-kernel-cp}
	Suppose that the potential admits a real-valued CP representation
	\begin{equation}\label{special V}
		V(\bx)=\sum_{i=1}^P\prod_{\ell=1}^d V_{\ell,i}(x_\ell),
		\qquad V_{\ell,i}\in L^1(\mathbb R).
	\end{equation}
	Then the Wigner kernel admits a real-valued CP representation
	\begin{equation}\label{CP_toVw}
		V_w(\bx,\bk)=\sum_{s=1}^R\prod_{\ell=1}^d U_{\ell,s}(z_\ell),
		\qquad R\leq 2^{d-1}P.
	\end{equation}
\end{theorem}
\begin{proof}
	Define $A_{\ell,i}$ and $B_{\ell,i}$ as in the 2D case.
	Substituting \eqref{special V} into \eqref{hatVtoVw} gives
	\[
	V_w=c_d\sum_{i=1}^P\operatorname{Im}
	\prod_{\ell=1}^d(A_{\ell,i}+\mi B_{\ell,i}).
	\]
	For each $i$, only products containing an odd number of factors $B_{\ell,i}$ contribute to the imaginary part. 
	More precisely, with $D=\{1,\ldots,d\}$, the contribution before multiplication by $c_d$ is
	\[
	\sum_{\substack{J\subseteq D\\ |J|\ {\rm odd}}}
	(-1)^{(|J|-1)/2}
	\prod_{\ell\in J} B_{\ell,i}\prod_{\ell\notin J} A_{\ell,i}.
	\]
	There are $2^{d-1}$ such subsets, and each product is separable in
	$z_1,\ldots,z_d$.
\end{proof}

For the TT representation, we retain the real and imaginary parts of each partial product as we proceed from $z_1$ to $z_d$. 
This allows us to avoid expanding the product into individual terms.

\begin{theorem}[TT representation]\label{thm:wigner-kernel-tt}
	Suppose that the potential admits a real-valued TT representation
	\begin{equation}\label{sec2:potentialTT}
		V(\bx)=G_1(x_1)\cdots G_d(x_d),\qquad
		G_\ell(x_\ell)\in\mathbb R^{p_{\ell-1}\times p_\ell},
		\qquad p_0=p_d=1,
	\end{equation}
	where each entry of $G_\ell$ belongs to $L^1(\mathbb R)$. Then the
	Wigner kernel admits a real-valued TT representation
	\begin{equation}\label{TT_toVw}
		V_w(\bx,\bk)=U_1(z_1)\cdots U_d(z_d),\qquad
		U_\ell(z_\ell)\in\mathbb R^{R_{\ell-1}\times R_\ell},
	\end{equation}
	with $R_0=R_d=1$ and
	\begin{equation}\label{sec2:rankTT}
		R_\ell\leq 2p_\ell,\qquad 1\leq\ell<d.
	\end{equation}
\end{theorem}
\begin{proof}
	Taking the Fourier transform of each entry of $G_\ell$, we define
	\[
	H_\ell(z_\ell)=\me^{2\mi x_\ell k_\ell}\widehat G_\ell(2k_\ell)
	=A_\ell(z_\ell)+\mi B_\ell(z_\ell),
	\]
	where $A_\ell$ and $B_\ell$ are real. 
	By \eqref{hatVtoVw} and \eqref{sec2:potentialTT}, we have
	\[
	V_w=c_d\operatorname{Im}(H_1\cdots H_d).
	\]
	
	Let $P_\ell+\mi Q_\ell=H_1\cdots H_\ell$ with $P_\ell$ and $Q_\ell$
	real. Multiplication by $H_\ell$ yields the recurrence
	\[
	[\,P_\ell\;\; Q_\ell\,]=[\,P_{\ell-1}\;\; Q_{\ell-1}\,]
	\begin{bmatrix} A_\ell&B_\ell\\-B_\ell&A_\ell\end{bmatrix},
	\qquad 2\leq\ell\leq d.
	\]
	Since $P_1=A_1$, $Q_1=B_1$ and $V_w=c_d Q_d$, we may take
	\begin{equation}\label{sec2:cores}
		U_1=[\,A_1\;\;B_1\,],\quad
		U_\ell=\begin{bmatrix}A_\ell&B_\ell\\-B_\ell&A_\ell\end{bmatrix}
		\quad(2\leq\ell<d),\quad
		U_d=c_d\begin{bmatrix}B_d\\ A_d\end{bmatrix}.
	\end{equation}
	At the $\ell$th internal index, the two row vectors $P_\ell$ and
	$Q_\ell$ each have $p_\ell$ entries, which gives \eqref{sec2:rankTT}.
\end{proof}

\begin{remark}\label{sec2:cp2tt}
A potential of CP rank $P$ admits a TT representation with internal
ranks at most $P$. By \eqref{sec2:rankTT}, its Wigner kernel therefore
has TT ranks $R_\ell\leq 2P$, independently of $d$.
\end{remark}

\begin{remark}\label{sec2:approx}
	In practice, a separated approximation $\widetilde V$ of $V$ may be
	available. For real $V,\widetilde V\in L^1(\mathbb R^d)$, \eqref{hatVtoVw}
	and the Fourier transform estimate give
	\[
	\|V_w-\widetilde V_w\|_{L^\infty(\mathbb R^{2d})}
	\leq c_d\|V-\widetilde V\|_{L^1(\mathbb R^d)}.
	\]
	The rank bounds then apply to $\widetilde V_w$.
\end{remark}

\begin{remark}\label{rem:applicability}
	The approach in \cite{shao2026dynamical} exploits the separability of $D_V$ in $\bx$ and $\by$, whereas the present approach exploits the spatial separability of $V$ to separate $V_w$ across the Fourier conjugate pairs.
	For the 2D Gaussian barrier $V(\bx)=\me^{-|\bx|^2}$, the separation ranks of $D_V$ and $V_w$ are infinite and two, respectively. Conversely, for the coupled harmonic potential $V(\bx)=x_1^2+x_1x_2+x_2^2$, the respective ranks are two and four, with $V_w$ understood in the sense of distributions.
\end{remark}

\subsection{Separated representation of the $\pdo$}
We now consider the action of the $\pdo$ on a Wigner function in TT form,
\begin{equation}\label{sec2:fTT}
	f(\bx,\bk,t)
=F_1(z_1,t)\cdots F_d(z_d,t),\qquad
	F_\ell(z_\ell,t)\in\mathbb R^{r_{\ell-1}\times r_\ell},
	\quad r_0=r_d=1.
\end{equation}
For simplicity, we assume that the convolutions below are absolutely convergent. 
For the CP kernel \eqref{CP_toVw}, substituting \eqref{sec2:fTT} into \eqref{Vw to theta} and integrating successively
with respect to $k'_1,\ldots,k'_d$ gives
\begin{equation}\label{sec2:cpaction}
	\Theta_V[f]=\sum_{s=1}^R
	(F_1*_{k_1}U_{1,s})\cdots(F_d*_{k_d}U_{d,s}),
\end{equation}
where $*_{k_\ell}$ denotes the 1D convolution in $k_\ell$
applied to each entry of $F_\ell$. 
Thus $\Theta_V[f]$ is a sum of $R$ tensor trains, each with internal ranks bounded by $r_\ell$. 
Concatenating the boundary cores and forming block diagonal interior cores gives
a single TT representation with ranks at most $Rr_\ell$.

\begin{remark}\label{sec2:complexCP}
When the potential is given in the CP form \eqref{special V}, we can
evaluate the $\pdo$ directly using complex arithmetic. Let
\[
 H_{\ell,i}(z_\ell)=\me^{2\mi x_\ell k_\ell}
 \widehat V_{\ell,i}(2k_\ell),\qquad
 1\leq \ell\leq d,\quad 1\leq i\leq P.
\]
Since $f$ is real-valued, taking the imaginary part in \eqref{hatVtoVw}
commutes with convolution against $f$. Hence
\[
 \Theta_V[f]=c_d\sum_{i=1}^P\operatorname{Im}\!\left[
 (F_1*_{k_1}H_{1,i})\cdots(F_d*_{k_d}H_{d,i})\right].
\]
Taking the imaginary part after multiplying the convolved cores
allows us to work with only $P$ complex products. Expanding these
products into real and imaginary parts as in the proof of
Theorem~\ref{thm:wigner-kernel-cp} would yield up to $2^{d-1}P$
real terms in \eqref{sec2:cpaction}.
\end{remark}

For the TT kernel \eqref{TT_toVw}, let $\otimes$ denote the Kronecker product and define
\begin{equation}\label{sec2:localconv}
	W_\ell(z_\ell,t)=\int_{\mathbb R}
	F_\ell(x_\ell,k'_\ell,t)\otimes
	U_\ell(x_\ell,k_\ell-k'_\ell)\,\D k'_\ell.
\end{equation}
Using $(AB)\otimes(CD)=(A\otimes C)(B\otimes D)$ in the integrand of
\eqref{Vw to theta} and applying Fubini's theorem, we obtain
\begin{equation}\label{sec2:ttaction}
	\Theta_V[f](\bx,\bk,t)=W_1(z_1,t)\cdots W_d(z_d,t).
\end{equation}
Since $W_\ell$ has size $(r_{\ell-1}R_{\ell-1})\times(r_\ell R_\ell)$, the $\ell$th TT rank of $\Theta_V[f]$ satisfies
\begin{equation}\label{sec2:operatorrank}
	\operatorname{rank}_{\mathrm{TT},\ell}(\Theta_V[f])
	\leq r_\ell R_\ell\leq 2r_\ell p_\ell,\qquad 1\leq\ell<d,
\end{equation}
where the last inequality holds for the kernel constructed in
\eqref{sec2:cores}.

In both \eqref{sec2:cpaction} and \eqref{sec2:ttaction}, the original
$d$-dimensional convolution reduces to 1D convolutions
within the individual cores. 
The ranks of $f$ and the Wigner kernel thus give upper
bounds on the TT ranks of $\Theta_V[f]$. 
In the next section, we use
the projector-splitting integrator to evolve $f$
at prescribed TT ranks.

\section{Dynamical low-rank approximation for the Wigner equation}
\label{sec::The projector-splitting integrator}

We first recall the TT formulation of the projector-splitting integrator
for DLRA \cite{lubich2014projectorsplitting,lubich2015time}. 
We then derive the local equations for the TT cores of $f$ using the CP
representation \eqref{CP_toVw} of $V_w$.
\Cref{app::tt} gives the corresponding equations for a TT kernel.

\subsection{The TT projector-splitting integrator}
Let $\Omega_\ell=\Omega_{x_\ell}\times\Omega_{k_\ell}$,
$\mathcal H_\ell=L^2(\Omega_\ell)$ and
$\mathcal H=L^2(\Omega_1\times\cdots\times\Omega_d)$.
Let $\mathcal M_{\bm r}$ denote the manifold of real-valued functions of the form \eqref{sec2:fTT} with fixed TT ranks $\bm r=(r_1,\ldots,r_{d-1})$.
Here $r_\ell$ is the separation rank of $f$ across the partition
$(z_1,\ldots,z_\ell)$ and $(z_{\ell+1},\ldots,z_d)$.
Assuming sufficient regularity for $\mathcal L f$ to be well defined,
we project \eqref{wigner} onto the tangent space of $\mathcal M_{\bm r}$ at $f$,
\begin{equation}\label{ps:dlra}
	\partial_t f=\mathcal P_f\mathcal L f,\qquad
	f(0)=f^0\in\mathcal M_{\bm r},
\end{equation}
where $\mathcal P_f$ denotes the orthogonal projector onto
$T_f\mathcal M_{\bm r}$ in $\mathcal H$.

For $1\leq j<d$, let $X_j$ and $Y_j$ be row vectors of $r_j$
orthonormal functions of $(z_1,\ldots,z_j)$ and $(z_{j+1},\ldots,z_d)$,
respectively, such that
\begin{equation}\label{ps:cut}
	f=X_j S_jY_j^{\mathsf T},\qquad S_j\in\mathbb R^{r_j\times r_j}.
\end{equation}
With $X_0=Y_d=1$, the left and right bases are formed recursively from
the left- and right-orthogonal TT cores $Q_j$ and $\widehat Q_j$ of $f$ as
\begin{equation}\label{ps:bases}
	X_j=X_{j-1}Q_j\quad(j<d),\qquad
	Y_{j-1}^{\mathsf T}=\widehat Q_jY_j^{\mathsf T}\quad(j>1),
\end{equation}
where $\int_{\Omega_j}Q_j^{\mathsf T}Q_j\,\D z_j=I_{r_j}$ and
$\int_{\Omega_j}\widehat Q_j\widehat Q_j^{\mathsf T}\,\D z_j=I_{r_{j-1}}$.
Leaving the $\ell$th core free, we have
\begin{equation}\label{ps:center}
	f=X_{\ell-1}K_\ell(z_\ell)Y_\ell^{\mathsf T},\qquad
	K_\ell(z_\ell)\in\mathbb R^{r_{\ell-1}\times r_\ell}.
\end{equation}

Let $P_j^X$ and $P_j^Y$ denote the orthogonal projectors onto the
spans of the entries of $X_j$ and $Y_j$, respectively, with
$P_0^X=P_d^Y=1$. In this notation, the tangent space projector takes the form
\begin{equation}\label{ps:projector}
	\mathcal P_f=\sum_{\ell=1}^d\mathcal P_\ell^+
	-\sum_{\ell=1}^{d-1}\mathcal P_\ell^-,
	\quad
	\mathcal P_\ell^+=P_{\ell-1}^X\otimes I_{\mathcal H_\ell}\otimes P_\ell^Y,
	\quad
	\mathcal P_\ell^-=P_\ell^X\otimes P_\ell^Y .
\end{equation}

The $d$ positive and $d-1$ negative terms in \eqref{ps:projector}
give the $2d-1$ subproblems of the TT projector-splitting integrator.
We first put $f^n$ in right-orthogonal form $K_1^n\widehat Q_2\cdots\widehat Q_d$.
We then set $K_1(0)=K_1^n$ and perform one forward sweep of the
first-order Lie splitting with step size $h$,
\begin{equation}\label{ps:order}
	K_1,\ S_1,\ K_2,\ S_2,\ \ldots,\ K_{d-1},\ S_{d-1},\ K_d .
\end{equation}
Each subproblem is solved over $0\leq\tau\leq h$ with its outer bases
held fixed. Write $\D\bz=\prod_j\D z_j$ and
$\D\bz_{\ne\ell}=\prod_{j\ne\ell}\D z_j$.

For the $\ell$th positive term, inserting \eqref{ps:center} into
$\partial_\tau f=\mathcal P_\ell^+\mathcal L f$ gives
\begin{equation}\label{ps:K}
	\partial_\tau K_\ell=
	\int X_{\ell-1}^{\mathsf T}
	\mathcal L[X_{\ell-1}K_\ell Y_\ell^{\mathsf T}]
	Y_\ell\,\D\bz_{\ne\ell}, 
\end{equation}
here $X_{\ell-1}$ has already been updated, whereas $Y_\ell$ is
unchanged from the beginning of the sweep. For $\ell<d$, we orthogonalize
the columns of $K_\ell(h)$ by a QR factorization,
\begin{equation}\label{ps:qr}
	K_\ell(h)=Q_\ell\widetilde S_\ell,\qquad
	X_\ell=X_{\ell-1}Q_\ell .
\end{equation}

For the subsequent negative term, substituting \eqref{ps:cut} into
$\partial_\tau f=-\mathcal P_\ell^-\mathcal L f$ gives
\begin{equation}\label{ps:S}
	\frac{\D S_\ell}{\D\tau}=
	-\int X_\ell^{\mathsf T}
	\mathcal L[X_\ell S_\ell Y_\ell^{\mathsf T}]Y_\ell\,\D\bz,
	\qquad S_\ell(0)=\widetilde S_\ell .
\end{equation}
We then absorb the updated matrix into the next core by setting
\begin{equation}\label{ps:transfer}
	K_{\ell+1}(0)=S_\ell(h)\widehat Q_{\ell+1}.
\end{equation}
The sweep ends with \eqref{ps:K} for $\ell=d$, yielding
$f^{n+1}=X_{d-1}K_d(h)$.

\subsection{Local evolution equations for a CP representation of the Wigner kernel}\label{ps:cp}
To evaluate \eqref{ps:K} and \eqref{ps:S} for the Wigner equation,
we use the separation of the convolution in \eqref{sec2:cpaction}.
For each $1\leq j\leq d$ and $1\leq s\leq R$, define
\[
\mathcal T_j g=-\frac{\hbar}{m}k_j\partial_{x_j}g,\qquad
\mathcal C_{j,s}g=g*_{k_j}U_{j,s}.
\]
Both operators act entrywise on matrix-valued functions.
Since the convolutions in distinct variables commute, we have
\begin{equation}\label{ps:CPop}
	\mathcal L=\sum_{j=1}^d\mathcal T_j+
	\sum_{s=1}^R\mathcal C_{1,s}\cdots\mathcal C_{d,s}.
\end{equation}
By linearity, we can project the convolution associated with each CP term of $V_w$ separately and
sum the results in the local equations.

\paragraph{Transport term}
Let $\mathcal T_{\leq j}=\sum_{i\leq j}\mathcal T_i$ and
$\mathcal T_{>j}=\sum_{i>j}\mathcal T_i$. We define
\begin{equation}\label{ps:A}
	A_{\leq j}=\int X_j^{\mathsf T}(\mathcal T_{\leq j}X_j)\,\D\bz_{\leq j},
	\qquad
	A_{>j}=\int Y_j^{\mathsf T}(\mathcal T_{>j}Y_j)\,\D\bz_{>j},
\end{equation}
where $\D\bz_{\leq j}=\prod_{i\leq j}\D z_i$ and
$\D\bz_{>j}=\prod_{i>j}\D z_i$. For the $\ell$th TT core of $f$, we have
\[
\sum_{j=1}^d\mathcal T_j f=
(\mathcal T_{\leq\ell-1}X_{\ell-1})K_\ell Y_\ell^{\mathsf T}
+X_{\ell-1}(\mathcal T_\ell K_\ell)Y_\ell^{\mathsf T}
+X_{\ell-1}K_\ell(\mathcal T_{>\ell}Y_\ell)^{\mathsf T}.
\]
By orthonormality, the three terms contribute
$A_{\leq \ell-1} K_\ell$, $\mathcal T_\ell K_\ell$ and
$K_\ell A_{>\ell}^{\mathsf T}$ to \eqref{ps:K}, respectively.

\paragraph{Convolution term}
For the $s$th CP term of $V_w$, let $\mathcal C_{\leq j,s}=\prod_{i\leq j}\mathcal C_{i,s}$
and $\mathcal C_{>j,s}=\prod_{i>j}\mathcal C_{i,s}$. Analogously to
\eqref{ps:A}, we define
\begin{equation}\label{ps:Bcp}
	B_{\leq j,s}=\int X_j^{\mathsf T}(\mathcal C_{\leq j,s}X_j)\,\D\bz_{\leq j},
	\quad
	B_{>j,s}=\int Y_j^{\mathsf T}(\mathcal C_{>j,s}Y_j)\,\D\bz_{>j}.
\end{equation}
At the boundaries, $A_{\leq 0}=A_{>d}=0$ and $B_{\leq 0,s}=B_{>d,s}=1$.
Applying the $s$th product in \eqref{ps:CPop} to \eqref{ps:center} gives
\[
(\mathcal C_{\leq\ell-1,s}X_{\ell-1})
(\mathcal C_{\ell,s}K_\ell)
(\mathcal C_{>\ell,s}Y_\ell)^{\mathsf T}.
\]
Thus integration over $\bz_{\ne\ell}$ in \eqref{ps:K} leaves only
a convolution in $k_\ell$. Combining the two contributions yields
\begin{equation}\label{ps:cpK}
	\partial_\tau K_\ell=\mathcal T_\ell K_\ell+
	A_{\leq \ell-1} K_\ell+K_\ell A_{>\ell}^{\mathsf T}
	+\sum_{s=1}^R B_{\leq \ell-1,s}
	(\mathcal C_{\ell,s}K_\ell)B_{>\ell,s}^{\mathsf T}.
\end{equation}
For $S_\ell$, all variables are integrated out in \eqref{ps:S}, giving
\begin{equation}\label{ps:cpS}
	\frac{\D S_\ell}{\D\tau}=-A_{\leq \ell} S_\ell-S_\ell A_{>\ell}^{\mathsf T}
	-\sum_{s=1}^R B_{\leq \ell,s} S_\ell B_{>\ell,s}^{\mathsf T}.
\end{equation}

\paragraph{Recursive evaluation of the coefficients}
Substituting \eqref{ps:bases} into \eqref{ps:A} and integrating first
over the variables other than $z_j$, we obtain
\begin{equation}\label{ps:recurA}
	\begin{aligned}
		A_{\leq j}&=\int_{\Omega_j}Q_j^{\mathsf T}
		(A_{\leq j-1}Q_j+\mathcal T_j Q_j)\,\D z_j,\\
		A_{>j-1}&=\int_{\Omega_j}\widehat Q_j
		[A_{>j}\widehat Q_j^{\mathsf T}+\mathcal T_j(\widehat Q_j^{\mathsf T})]\,\D z_j .
	\end{aligned}
\end{equation}
Similarly, for each $s=1,\ldots,R$, \eqref{ps:Bcp} reduces to
\begin{equation}\label{ps:recurCP}
	\begin{aligned}
		B_{\leq j,s}&=\int_{\Omega_j}Q_j^{\mathsf T}B_{\leq j-1,s}
		(\mathcal C_{j,s}Q_j)\,\D z_j,\\
		B_{>j-1,s}&=\int_{\Omega_j}\widehat Q_j B_{>j,s}
		[\mathcal C_{j,s}(\widehat Q_j^{\mathsf T})]\,\D z_j .
	\end{aligned}
\end{equation}
Each CP term of $V_w$ gives an independent recursion in \eqref{ps:recurCP}.
Thus we can evaluate the projected convolution without assembling the
sum of tensor trains representing $\Theta_V[f]$ in \eqref{sec2:cpaction}.

\subsection{Discretization and numerical scheme}\label{ps:scheme}
We truncate the computational domain to a product of rectangles
$\Omega_j=\Omega_{x_j}\times\Omega_{k_j}$, $j=1,\ldots,d$.
On each $\Omega_j$, we use a uniform grid with $N_{x_j}$ points in
$x_j$ and $N_{k_j}$ points in $k_j$. Denote the corresponding mesh
sizes by $\Delta x_j$ and $\Delta k_j$, and let $n_j=N_{x_j}N_{k_j}$.
Discretizing the $j$th TT core $F_j$ of $f$ in \eqref{sec2:fTT} gives an array of size
$r_{j-1}\times n_j\times r_j$. In particular, for $d=3$, the three
cores contain $n_1r_1+n_2r_1r_2+n_3r_2$ entries in total, whereas
the full grid contains $n_1n_2n_3$ entries.

\paragraph{Discretization of the convolution and spatial derivatives}
Let $x_{j,p}$ and $k_{j,q}$ denote the grid points in $\Omega_{x_j}$ and $\Omega_{k_j}$, respectively.
We discretize the truncated convolution as
\begin{equation}\label{ps:gridconv}
	(\mathcal C_{j,s}g)_{p,q}\approx
	\Delta k_j\sum_{q'=0}^{N_{k_j}-1}
	U_{j,s}\big(x_{j,p},(q-q')\Delta k_j\big)\,g_{p,q'} .
\end{equation}
By \cref{ps:gridconv}, the discretization of \(U_{j,s}\) requires \(2N_{k_j}-1\) grid points in the \(k_j\)-direction, while the spatial grid remains unchanged. The discrete convolution can be efficiently evaluated by the fast Fourier transform (FFT) with zero-padding. Since the potential is time-independent, the FFTs of the CP factors of $V_w$ can be precomputed.

The spatial discretization of the transport terms in \eqref{ps:cpK}
and \eqref{ps:recurA} depends on the boundary conditions. For periodic
boundaries, we use Fourier spectral differentiation via the FFT.
For zero inflow, we set the incoming flux to zero and use a second-order
upwind reconstruction, with a first-order approximation in the cell
adjacent to the inflow boundary.

\paragraph{Orthogonalization and time integration}
At the beginning of each time step, we right-orthogonalize $f^n$
from $j=d$ down to $j=2$ \cite{oseledets2011tensortrain}.
Starting with $A_{>d}=0$ and $B_{>d,s}=1$, we compute $A_{>j-1}$
and $B_{>j-1,s}$ for $s=1,\ldots,R$ by \eqref{ps:recurA} and
\eqref{ps:recurCP}, respectively, as soon as $\widehat Q_j$ is available.

We advance \eqref{ps:cpK} by a two-stage explicit Runge-Kutta method of order two (RK2). 
Since the outer bases are fixed during the $K_j$-step, the discretized right-hand side is a linear operator independent of the local time $\tau$. 
For the matrix equation \eqref{ps:cpS}, we use the classical
fourth-order Runge-Kutta method (RK4). Algorithm~\ref{ps:alg}
summarizes one time step of the Lie splitting.

\begin{algorithm}[h!]
	\caption{One Lie splitting step for $f$ in TT format with $V_w$ in CP format}
	\label{ps:alg}
	\begin{algorithmic}[1]
		\REQUIRE TT cores $F_1^n,\ldots,F_d^n$ of $f^n$, CP factors $U_{j,s}$ of $V_w$, and step size $h$.
		\STATE Set $A_{\leq 0}=A_{>d}=0$ and $B_{\leq 0,s}=B_{>d,s}=1$ for all $s$.
		\STATE Right-orthogonalize $f^n=K_1^n\widehat Q_2\cdots\widehat Q_d$,
		computing $A_{>j-1}$ and $B_{>j-1,s}$ by \eqref{ps:recurA} and
		\eqref{ps:recurCP} as each $\widehat Q_j$ is formed for $j=d,\ldots,2$.
		\STATE Set $K_1(0)=K_1^n$.
		\FOR{$j=1,\ldots,d-1$}
		\STATE Apply RK2 to \eqref{ps:cpK} to obtain $K_j(h)$ and factorize $K_j(h)=Q_j\widetilde S_j$.
		\STATE Update $A_{\leq j}$ and $B_{\leq j,s}$ from $Q_j$ by \eqref{ps:recurA} and \eqref{ps:recurCP}.
		\STATE Apply RK4 to \eqref{ps:cpS} with $S_j(0)=\widetilde S_j$ and set $K_{j+1}(0)=S_j(h)\widehat Q_{j+1}$.
		\ENDFOR
		\STATE Apply RK2 to \eqref{ps:cpK} to obtain $K_d(h)$.
		\ENSURE $f^{n+1}=Q_1\cdots Q_{d-1}K_d(h)$.
	\end{algorithmic}
\end{algorithm}

\subsection{Computational complexity}\label{ps:cost}
For simplicity, let $N_{x_j}=N_x$, $N_{k_j}=N_k$, $n=N_xN_k$ and
$r_{\max}=\max_{1\leq j<d}r_j$. We estimate the cost of one time step for periodic
boundary conditions in space, with fixed TT ranks for $f$ and $R$ CP
terms for $V_w$. The numbers of entries in the TT cores
of $f$, the sampled CP factors of $V_w$ and the stored projection
matrices are, respectively,
\[
n\sum_{j=1}^d r_{j-1}r_j,\qquad
dR N_x(2N_k-1),\qquad
O\left((R+1)\sum_{j=1}^{d-1}r_j^2\right).
\]
Processing the CP terms of $V_w$ successively, we obtain a storage bound of
$O(dnr_{\max}^2+dRn+dRr_{\max}^2)$, including the work arrays for RK2 and RK4.
For comparison, storing the full Wigner function requires $n^d$ entries.

Consider a TT core of $f$ with adjacent ranks $a=r_{j-1}$ and $b=r_j$.
For each of its $ab$ entries, Fourier differentiation requires
$N_k$ pairs of forward and inverse FFTs of length $N_x$. The
transport term thus costs $O(nab\log N_x)$ operations, apart from
the multiplications by the projection matrices. For each CP term of $V_w$,
the zero-padded convolutions along $k_j$ cost $O(nab\log N_k)$
operations, and the left and right matrix multiplications cost
$O(nab(a+b))$. Hence one evaluation of the right-hand side of
\eqref{ps:cpK} requires
\begin{equation}\label{ps:costcore}
 O\big(nab[\log N_x+R(\log N_k+a+b)]\big)
\end{equation}
operations. The RK2 update requires two such evaluations. The
coefficient updates in \eqref{ps:recurA} and \eqref{ps:recurCP}
together have the same order of complexity as \eqref{ps:costcore}.
The two QR factorizations cost $O(na^2b)$ and $O(nab^2)$ for the
right and left orthogonalizations, respectively. For $j<d$, each
of the four RK4 stages in \eqref{ps:cpS} costs $O(Rb^3)$.

Summing over the $d$ core equations and the $d-1$ matrix equations, we we find that the cost of one time step of Algorithm~\ref{ps:alg} is 
\begin{equation}\label{ps:coststep}
 O\left(dnr_{\max}^2[\log N_x+R(\log N_k+r_{\max})]+(d-1)Rr_{\max}^3\right).
\end{equation}
For $d=2$, both cores are boundary cores and $ab=r_1$ in \eqref{ps:costcore}. 
For $d=3$, only the middle core has $ab=r_1r_2$.

\section{Weakly singular Wigner kernels}
\label{sec::Weakly singular Wigner kernel}

As shown in \Cref{sec::Two modifications}, the Wigner kernel is continuous for integrable potentials and can be sampled directly.
We now consider two low-regularity potentials for which the convolution in \eqref{Vw to theta} is well defined even though the kernel is unbounded.
The difficulty arises when we seek a separated approximation of the kernel from its point values.

To handle the weak singularity of the Wigner kernel, we use a SOG approximation of its radial factor, yielding a smooth, separated representation compatible with the DLRA framework developed in \Cref{sec::The projector-splitting integrator}.

\subsection{Logarithmic and Coulomb potentials}
The 2D logarithmic potential and the 3D Coulomb potential are, up to constant factors, the fundamental
solutions of the Poisson equation. For $\bx\neq\mathbf 0$, we write
\begin{align}
 V(\bx)&=V_0\log|\bx|,\qquad &&d=2, \label{log_pot}\\
 V(\bx)&=\frac{V_0}{|\bx|}, &&d=3. \label{Coulomb_pot}
\end{align}
For $\bxi\neq\mathbf 0$, their Fourier transforms in the sense of distributions are given by
\[
 \widehat V(\bxi)=
 \begin{cases}
 -2\pi V_0/|\bxi|^2,&d=2,\\
  4\pi V_0/|\bxi|^2,&d=3.
 \end{cases}
\]
Applying \eqref{hatVtoVw} in the sense of distributions, we obtain
\begin{equation}\label{log_Vw}
 V_w(\bx,\bk)=C_d\,\frac{\sin(2\bx\cdot\bk)}{|\bk|^2},
 \qquad \bk\neq\mathbf 0,\qquad
 C_d=\begin{cases}
 -V_0/(\pi\hbar),&d=2,\\
 2V_0/(\pi^2\hbar),&d=3.
 \end{cases}
\end{equation}

For fixed $\bx\neq\mathbf 0$, the sine factor in \eqref{log_Vw} reduces
the singularity at the origin to $O(|\bk|^{-1})$. 
Thus $V_w$ is locally integrable in both dimensions, but locally square integrable only in 3D. 
In both dimensions, however, the difference grid in \eqref{ps:gridconv} contains $\bk = \mathbf 0$, where \eqref{log_Vw} is undefined.

For the 3D Coulomb potential, the truncated kernel method in
\cite{xiong2023characteristicspectralmixed} expresses the sine in terms of
two complex exponentials. Each term leads to a convolution of $|\bk|^{-2}$ with a modulated Wigner
function. This splitting does not extend directly to 2D, where
$|\bk|^{-2}$ is not locally integrable and the two integrals generally
diverge logarithmically when evaluated separately.

\subsection{SOG approximation of the radial factor}
To treat both potentials, we approximate the singular radial factor $|\bk|^{-2}$ before separating the oscillatory factor
in \eqref{log_Vw}.
For $0<\delta<b$ and $0<\varepsilon\leq 1/2$, the construction in \cite{beylkin2005Approximation},
applied to $(r/b)^{-2}$ and rescaled, gives positive weights $w_m$ and exponents $p_m$ such that
\begin{equation}\label{SOE error}
 S_M(r)=\sum_{m=1}^M w_m\me^{-p_mr^2},\qquad
 |1-r^2 S_M(r)|\leq\varepsilon,\quad \delta\leq r\leq b.
\end{equation}
The number of terms can be chosen to satisfy
$M=O\big(\log(\varepsilon^{-1})[\log(\varepsilon^{-1})+\log(b/\delta)]\big)$.
Replacing $|\bk|^{-2}$ by $S_M(|\bk|)$, we obtain
\begin{equation}\label{soe:kernel}
 \begin{aligned}
 V_{w,M}(\bx,\bk)
 &=C_d\sin(2\bx\cdot\bk)S_M(|\bk|)\\
 &=C_d\sum_{m=1}^M w_m\operatorname{Im}
 \prod_{\ell=1}^d\me^{2\mi x_\ell k_\ell-p_m k_\ell^2}.
 \end{aligned}
\end{equation}
The smooth kernel $V_{w,M}$ vanishes at the origin. 
Since the oscillatory factor is unchanged, \eqref{SOE error} gives, uniformly in $\bx$,
\[
 |V_w(\bx,\bk)-V_{w,M}(\bx,\bk)|
 \leq\varepsilon |V_w(\bx,\bk)|,\qquad \delta\leq|\bk|\leq b.
\]
The separability of each Gaussian gives the product form in
\eqref{soe:kernel}, so we can apply 1D convolutions directly to the TT cores of $f$ as in \cref{sec2:complexCP}.

A large ratio $b/\delta$ or a small tolerance $\varepsilon$ may require many Gaussian terms.
Since the cost in \eqref{ps:costcore} grows linearly with the number of CP terms, we compress $S_M$ on the difference grid.
In 2D, we use a rank-$\widetilde M$ truncated SVD. 
In 3D, we use the same nodes $k_i$ in each direction and fit the tensor
$J_{ij\ell}=S_M((k_i^2+k_j^2+k_\ell^2)^{1/2})$ by
\begin{equation}\label{eq:coulomb-radial-fit}
 \widehat J_{ij\ell}
 =\sum_{m=1}^{\widetilde M}\widehat w_m A_{im}A_{jm}A_{\ell m},
 \qquad A_{im}=\me^{-\widehat p_m k_i^2},
 \qquad \widehat w_m,\widehat p_m>0.
\end{equation}
After compression, expanding the sine in \eqref{soe:kernel}
yields at most $2^{d-1}\widetilde M$ real CP terms.

Since \eqref{SOE error} provides no error bound near the origin, we now estimate the convolution error. 
For the uncompressed SOG approximation, we factor out $C_d$ and set
\begin{equation}\label{soe:conv}
 \begin{aligned}
 I(\bx,\bk)&=\int_{\mathbb R^d}
 \frac{\sin(2\bx\cdot\bk')}{|\bk'|^2}
 f(\bx,\bk-\bk')\,\D\bk',\\
 I_M(\bx,\bk)&=\int_{\mathbb R^d}
 \sin(2\bx\cdot\bk')S_M(|\bk'|)
 f(\bx,\bk-\bk')\,\D\bk'.
 \end{aligned}
\end{equation}
Let $E=I-I_M$. The error in the $\pdo$ is then $C_d E$.

\subsection{Error estimates for the convolution}
To control the error outside $[\delta,b]$, we use the trapezoidal construction
in Appendix~A of \cite{beylkin2005Approximation}. Applying it to
$r^{-2}=\int_{\mathbb R}\me^{t-r^2\me^t}\,\D t$ gives
\begin{equation}\label{soe:weights}
 p_m=p_1\me^{(m-1)\eta},\qquad
 w_m=\gamma_m\eta p_m,\qquad
 \gamma_1=\gamma_M=\tfrac12,\quad \gamma_m=1\quad(1<m<M),
\end{equation}
where $p_1>0$, $M\geq2$ and $\eta$ is the quadrature step size.

\begin{theorem}[Logarithmic and Coulomb potentials]\label{thm:sog-convolution}
Let $d=2$ for the logarithmic potential and $d=3$ for the Coulomb
potential. Assume $|\bx|\leq M_x$ and $|\bk|\leq M_k$ on
$\Omega_{\bx}\times\Omega_{\bk}$. Suppose $f(\bx,\cdot)\in C^1(\mathbb R^d)$
and, uniformly in $\bx\in\Omega_{\bx}$ and $\bq\in\mathbb R^d$,
\begin{equation}\label{soe:bounds}
 |f(\bx,\bq)|\leq M_f,\qquad
 |\nabla_{\bq} f(\bx,\bq)|\leq M_f^1,\qquad
 |f(\bx,\bq)|\leq C_f\me^{-\beta|\bq|},\qquad \beta>0.
\end{equation}
If $S_M$ satisfies \eqref{SOE error} and \eqref{soe:weights} with
$0<\eta\leq1$, then
\begin{align}
 |E(\bx,\bk)| &\leq \pi M_xM_f^1\delta^2
 +2\pi M_f\varepsilon\log\frac{b}{\delta}
 +\frac{2\pi C_f}{\beta b}\me^{-\beta(b-M_k)}, && d=2,
 \label{2d SOE convolution error}\\
 |E(\bx,\bk)| &\leq \frac{8\pi}{9}M_xM_f^1\delta^3
 +4\pi M_f\varepsilon(b-\delta)
 +\frac{4\pi C_f}{\beta}\me^{-\beta(b-M_k)}, && d=3.
 \label{eq:3d-soe-convolution-error}
\end{align}
If the exponential decay assumption in \eqref{soe:bounds} is replaced by
$\operatorname{supp}f(\bx,\cdot)\subseteq\{\bq:|\bq|\leq R_f\}$
uniformly in $\bx$, the last term in each bound vanishes for $b\geq M_k+R_f$.
\end{theorem}

See \cref{app:sog-proof} for the proof in 2D. For a tolerance $\tau$
on $|E|$, we choose $\delta$ and $b$ so that the first and last terms
are each at most $\tau/3$. For the middle term, we take
\[
 \varepsilon\leq
 \begin{cases}
 \tau/[6\pi M_f\log(b/\delta)],&d=2,\\
 \tau/[12\pi M_f(b-\delta)],&d=3,
 \end{cases}
\]
and construct $S_M$ on $[\delta,b]$ with this relative accuracy.

\section{Numerical experiments}
\label{sec::Numerical experiments}
We compare DLRA with a full-grid solver in 4D phase space, then study
barrier scattering and Coulomb dynamics in 6D.

Throughout, we set $\hbar=m=1$ and start from a normalized Gaussian wave
packet,
\begin{equation}\label{common_initial_value}
 f(\bx,\bk,0)=\frac{1}{\pi^d}\prod_{j=1}^d
 \exp\!\left[-\frac{(x_j-x_{j,0})^2}{2a_j^2}
             -2a_j^2(k_j-k_{j,0})^2\right],
\end{equation}
where $(\bx_0,\bk_0)$ is the packet center and $\ba=(a_1,\ldots,a_d)$ gives the spatial standard deviations. 
The initial Gaussian has TT rank one across every partition. 
We initialize the working TT ranks listed in \cref{tab:parameters} by extending each basis orthonormally and setting the additional coefficients to zero.

\begin{table}[!htbp]
\centering
\caption{Low-regularity potentials, initial data, and discretization parameters for the five examples.}
\label{tab:parameters}
\footnotesize
\setlength{\tabcolsep}{1pt}
\renewcommand\arraystretch{1.23}
\begin{tabular*}{\linewidth}{@{\extracolsep{\fill}}lccccc@{}}
\toprule
 & \textbf{\ref{sec:dirac-example}} & \textbf{\ref{sec:goos-4d}} & \textbf{\ref{sec:log-example}} & \textbf{\ref{sec:goos-6d}} & \textbf{\ref{sec:coulomb-example}}\\[-1pt]
 & 2D Dirac delta & 2D barrier & 2D logarithmic & 3D barrier & 3D Coulomb \\
\midrule
$V(\bx)$ & $5\pi\delta(\bx)$ & $2\chi_{\mathcal{R}_2}(\bx)$ & $-\log|\bx|$ & $10\chi_{\mathcal{R}_3}(\bx)$ & $-1/|\bx|$\\
$\bx_0$ & $(1,0)$ & $(-10,-10)$ & $(1,0)$ & $(-10,-10,-10)$ & $(1,0,0)$\\
$\bk_0$ & $(0,0)$ & $(1,1)$ & $(0,0)$ & $(1,1,1)$ & $(0,0,0)$\\
$\ba$ & $(1,1)$ & $(3,3)$ & $(1,1)$ & $(3,3,3)$ & $(1,1,1)$\\
\midrule
$\Omega_{\bx}$ & $[-10,10]^2$ & $[-30,30]^2$ & $[-10,10]^2$ & $[-30,30]^3$ & $[-10,10]^3$\\
$\Omega_{\bk}$ & $[-6,6]^2$ & $[-\pi,\pi]^2$ & $[-6,6]^2$ & $[-\pi,\pi]^3$ & $[-6,6]^3$\\
Grid size & $100^4$ & $200^4$ & $100^4$ & $200^6$ & $100^6$\\
TT ranks of $f$ & $100$ & $100$ & $100$ & $(50,50)$ & $(50,50)$\\
Spatial BCs & Periodic & Periodic & Periodic & Periodic & Zero inflow\\
\midrule
\multicolumn{6}{@{}l}{\textit{Wave packet evolution}}\\
$T$ & $3$ & $25$ & $2$ & $25$ & $10$\\
$\Delta t$ & $1/2000$ & $1/400$ & $1/5000$ & $1/400$ & $1/1000$\\
\bottomrule
\end{tabular*}
\end{table}

We visualize the solution using the reduced Wigner functions
\[
 W_i(x_i,k_i,t)=\int_{\mathbb R^{2d-2}} f(\bx,\bk,t)
       \prod_{\ell\ne i}\D x_\ell\,\D k_\ell,\qquad 1\le i\le d.
\]
For $1\le i<j\le d$, the spatial marginal is
\[
 X_{ij}(x_i,x_j,t)=
 \begin{cases}
   \displaystyle\int_{\mathbb R^2} f(\bx,\bk,t)\,\D\bk,
       & d=2,\quad (i,j)=(1,2),\\[4pt]
   \displaystyle\int_{\mathbb R}\int_{\mathbb R^3}
       f(\bx,\bk,t)\,\D\bk\,\D x_\ell,
       & d=3,\quad \ell\in\{1,2,3\}\setminus\{i,j\}.
 \end{cases}
\]
We obtain these marginals by integrating the TT cores over the omitted
variables and contracting the resulting factors.

On the domain $\mathcal X\times\mathcal K$ of each pair, we compare the
DLRA solution $W_i^{\mathrm{num}}$ with the full-grid reference solution
$W_i^{\mathrm{ref}}$ using the errors
\[
 \begin{aligned}
 \varepsilon_{i,2}(t)&=\|W_i^{\mathrm{ref}}(\cdot,\cdot,t)-W_i^{\mathrm{num}}(\cdot,\cdot,t)\|_{L^2(\mathcal X\times\mathcal K)},\\
 \varepsilon_{i,\infty}(t)&=\max_{(x,k)\in\mathcal X\times\mathcal K}
 |W_i^{\mathrm{ref}}(x,k,t)-W_i^{\mathrm{num}}(x,k,t)|.
 \end{aligned}
\]

\subsection{2D Dirac delta potential}\label{sec:dirac-example}
\begin{figure}[h!]
	\centering
	\includegraphics[width=0.4\linewidth]{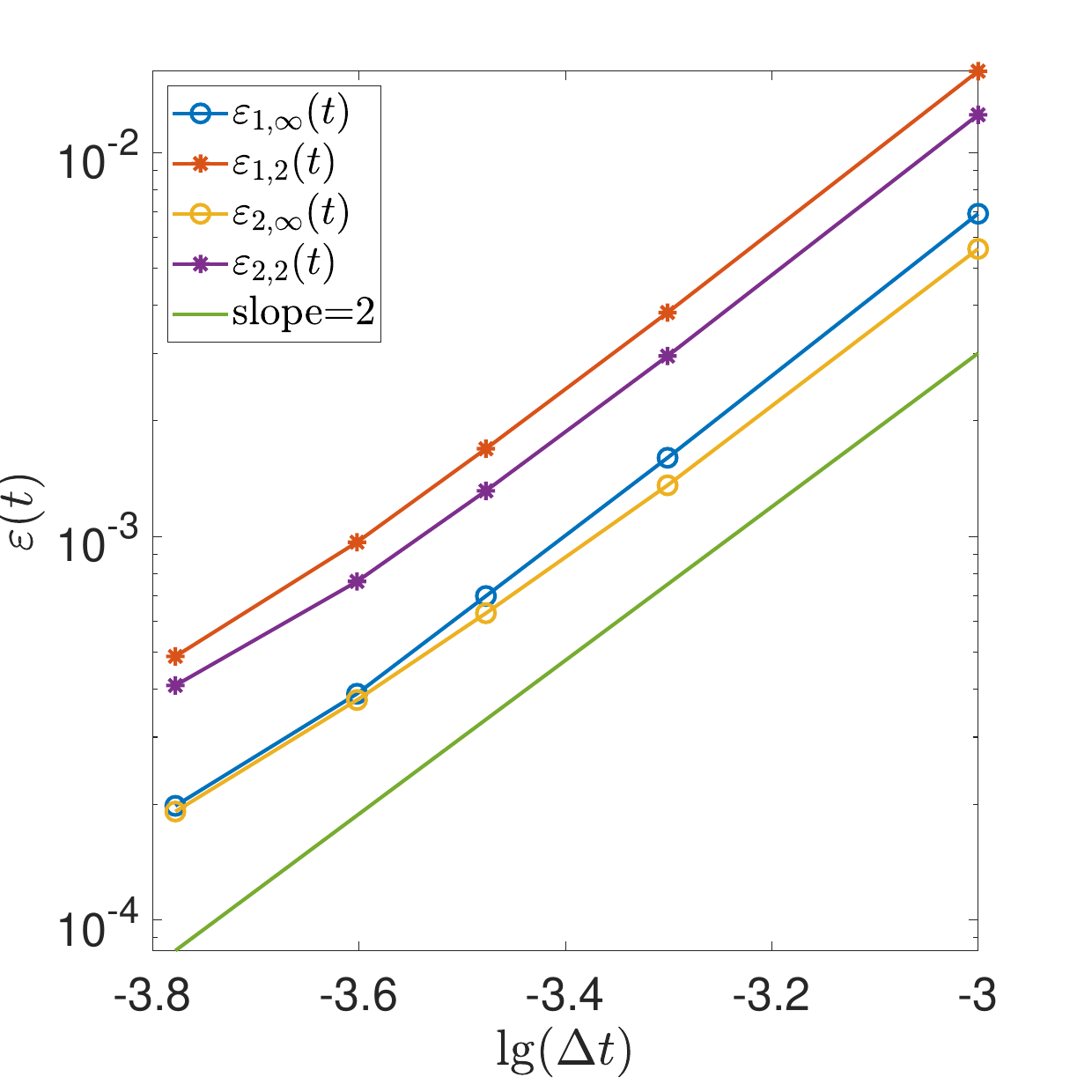}
	\caption{2D Dirac delta potential. Temporal convergence of the reduced Wigner functions at $T=1$.}
	\label{fig::dirac_rate}
\end{figure}

By \eqref{example::2Ddelta_Vw}, the Wigner kernel has amplitude
$10/\pi$ and separation rank $R=2$. We test temporal convergence at $T=1$
for $\Delta t=1/1000$, $1/2000$, $1/3000$, $1/4000$ and $1/6000$.
We compute the full-grid reference solution by a Runge-Kutta method with
the exact Wigner kernel. As in \cite{shao2026dynamical}, both errors
decrease approximately quadratically with $\Delta t$ for $W_1$ and $W_2$
(\cref{fig::dirac_rate}).

\begin{figure}[h]
	\centering
	\subfigure[$W_1(x,k,1)$.]
	{\includegraphics[width=0.32\textwidth,height=0.25\textwidth]{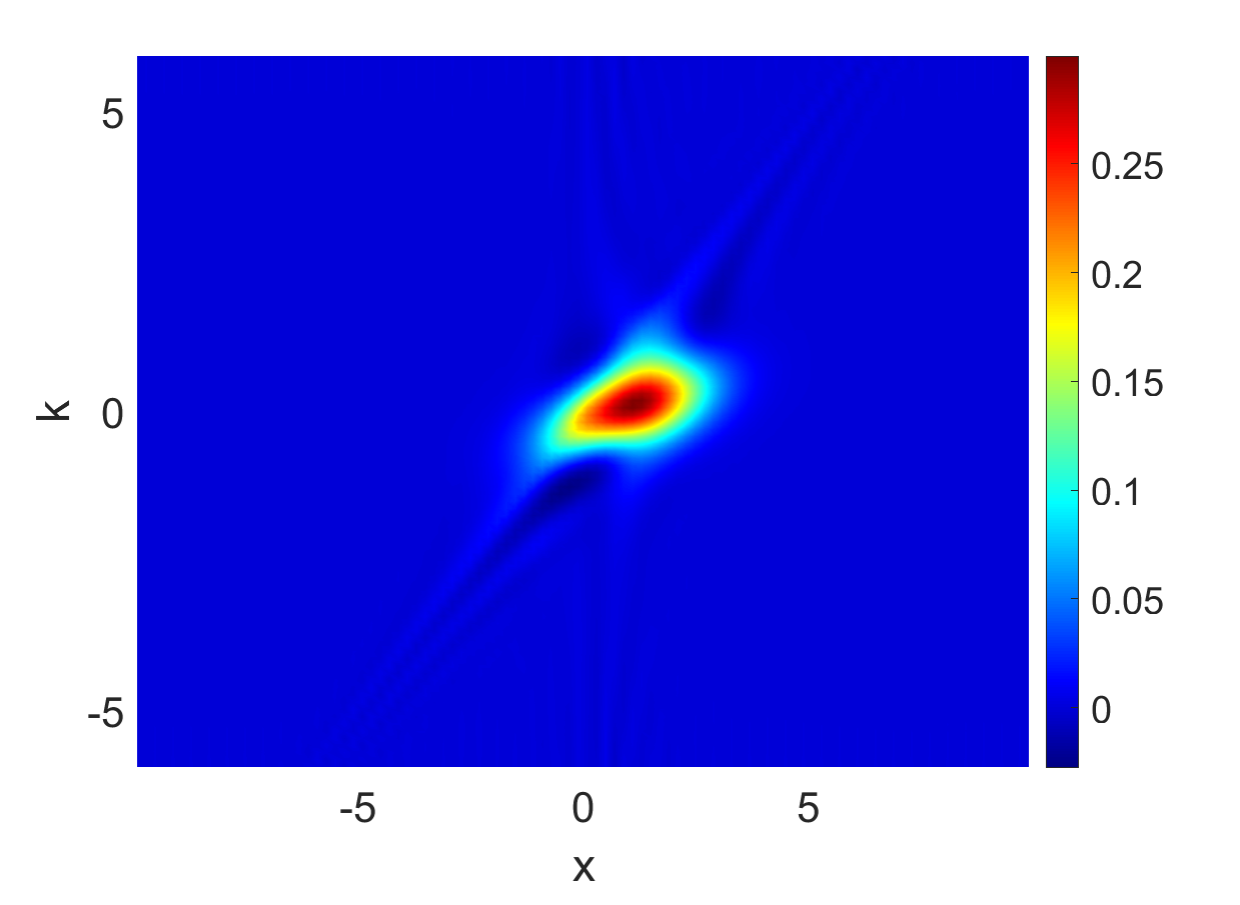}}
	\subfigure[$W_1(x,k,2)$.]
	{\includegraphics[width=0.32\textwidth,height=0.25\textwidth]{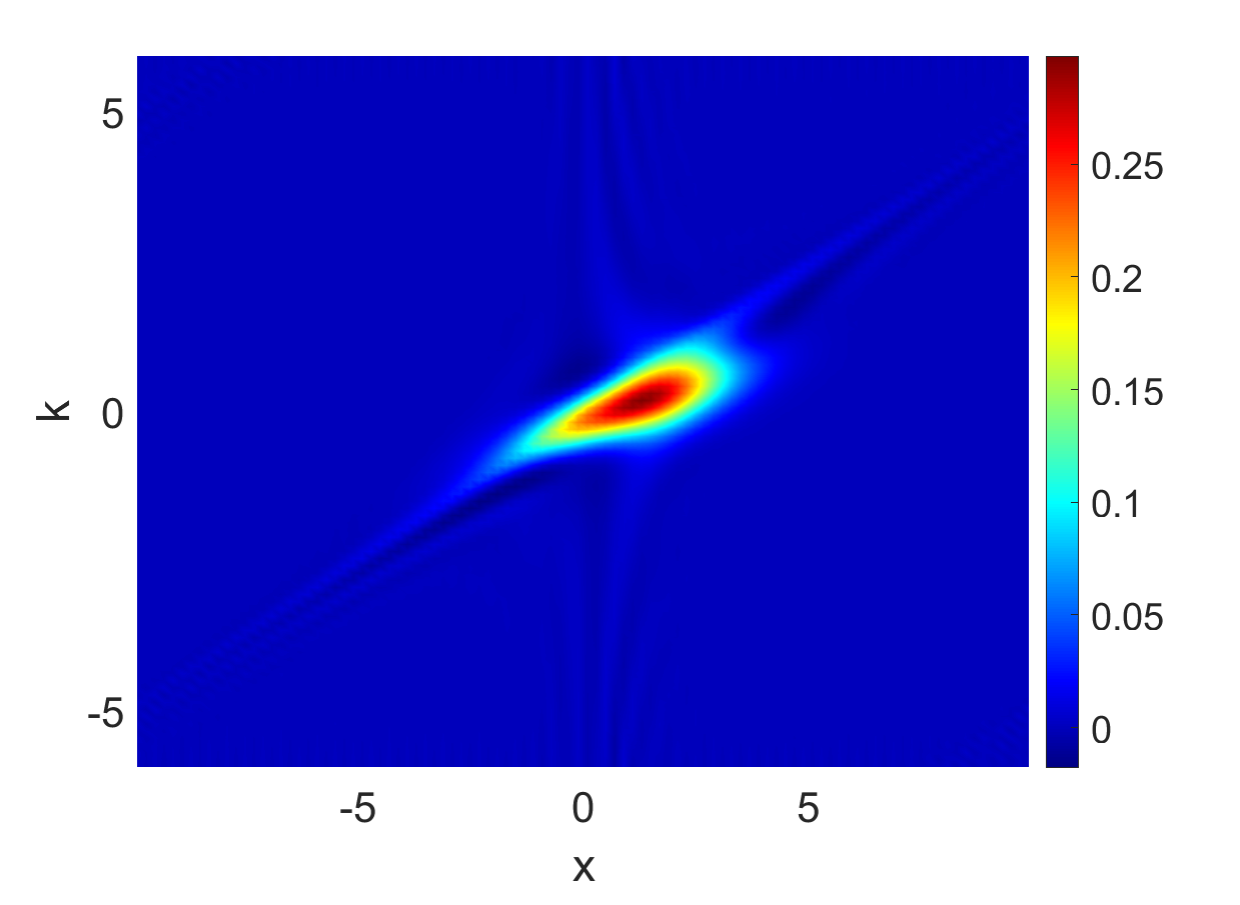}}
	\subfigure[$W_1(x,k,3)$.]
	{\includegraphics[width=0.32\textwidth,height=0.25\textwidth]{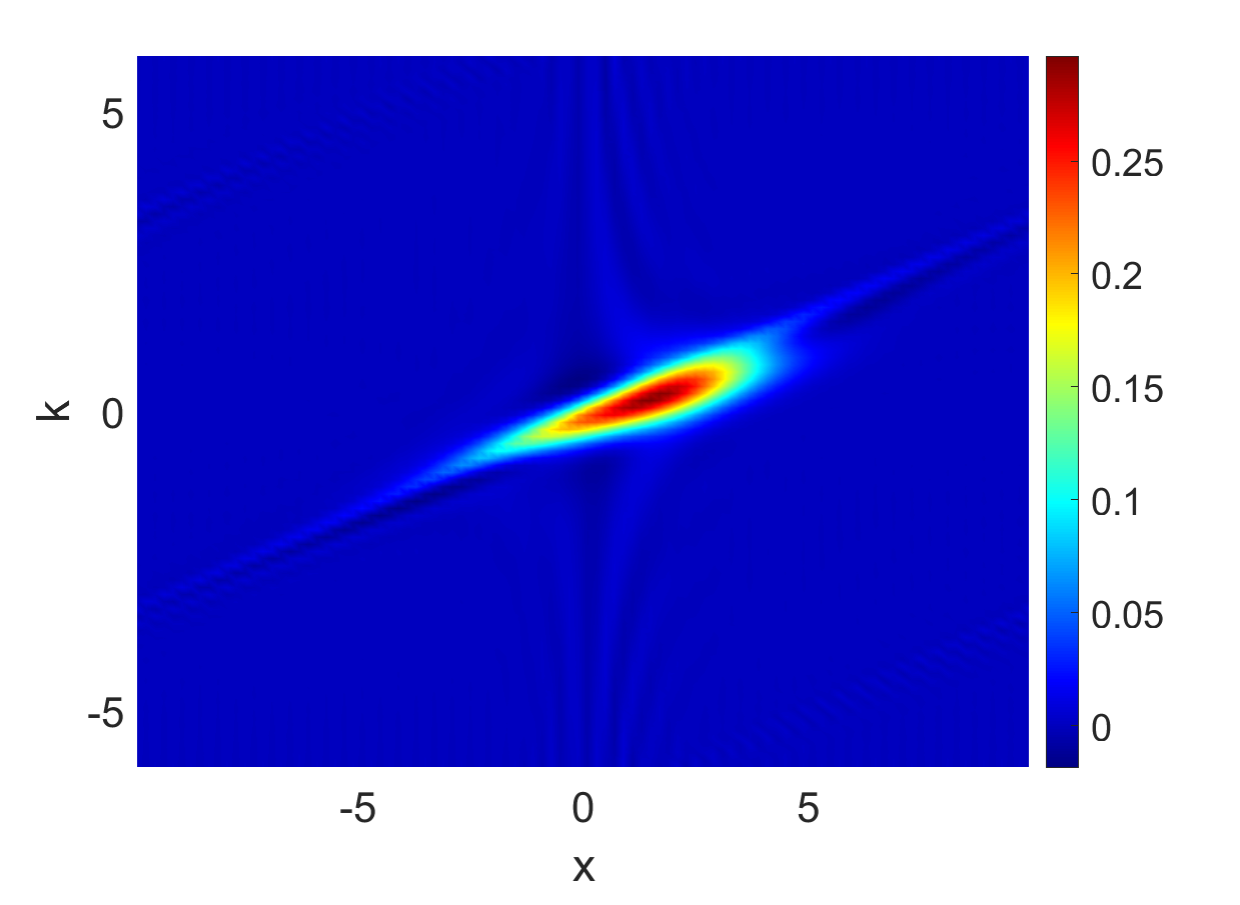}}\\
	\subfigure[$W_2(x,k,1)$.]
	{\includegraphics[width=0.32\textwidth,height=0.25\textwidth]{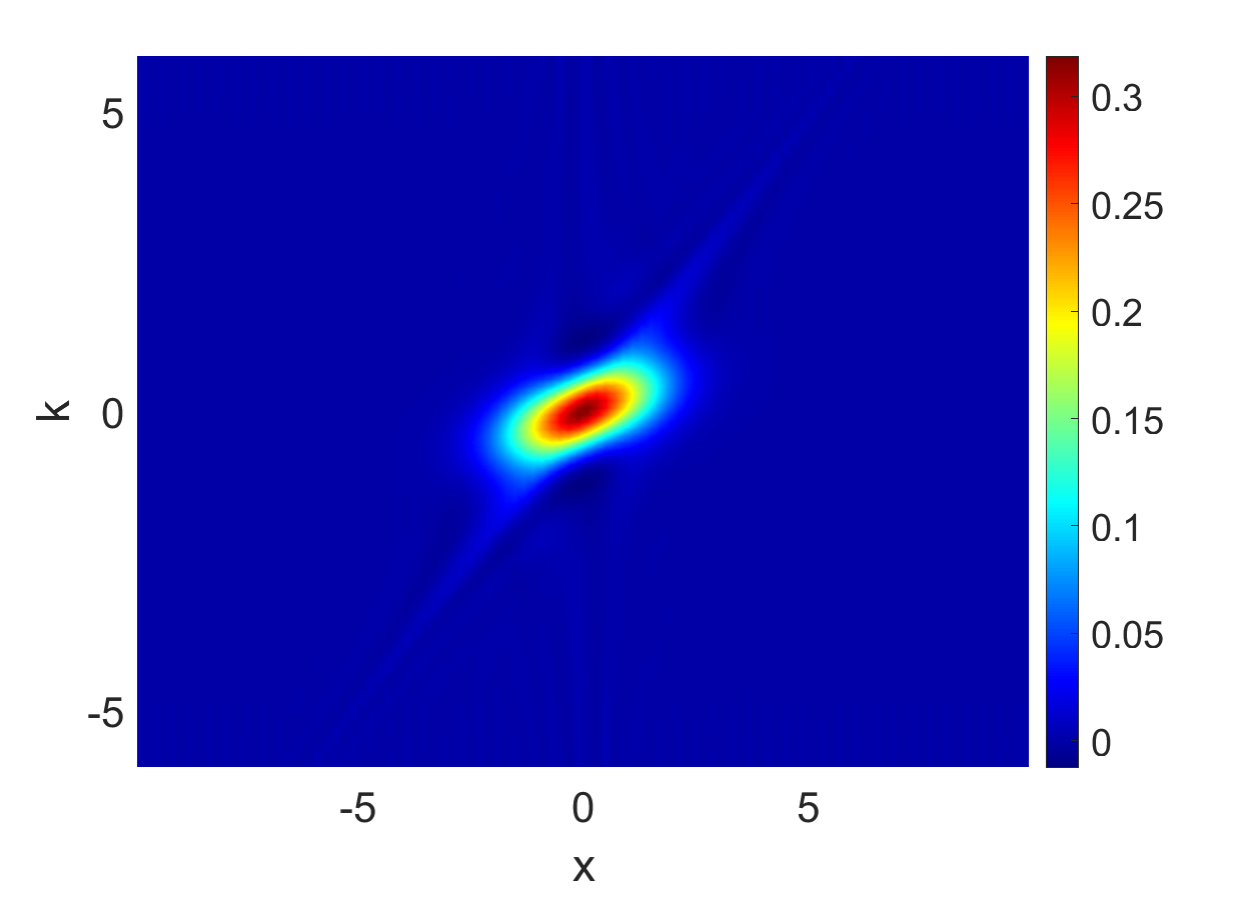}}
	\subfigure[$W_2(x,k,2)$.]
	{\includegraphics[width=0.32\textwidth,height=0.25\textwidth]{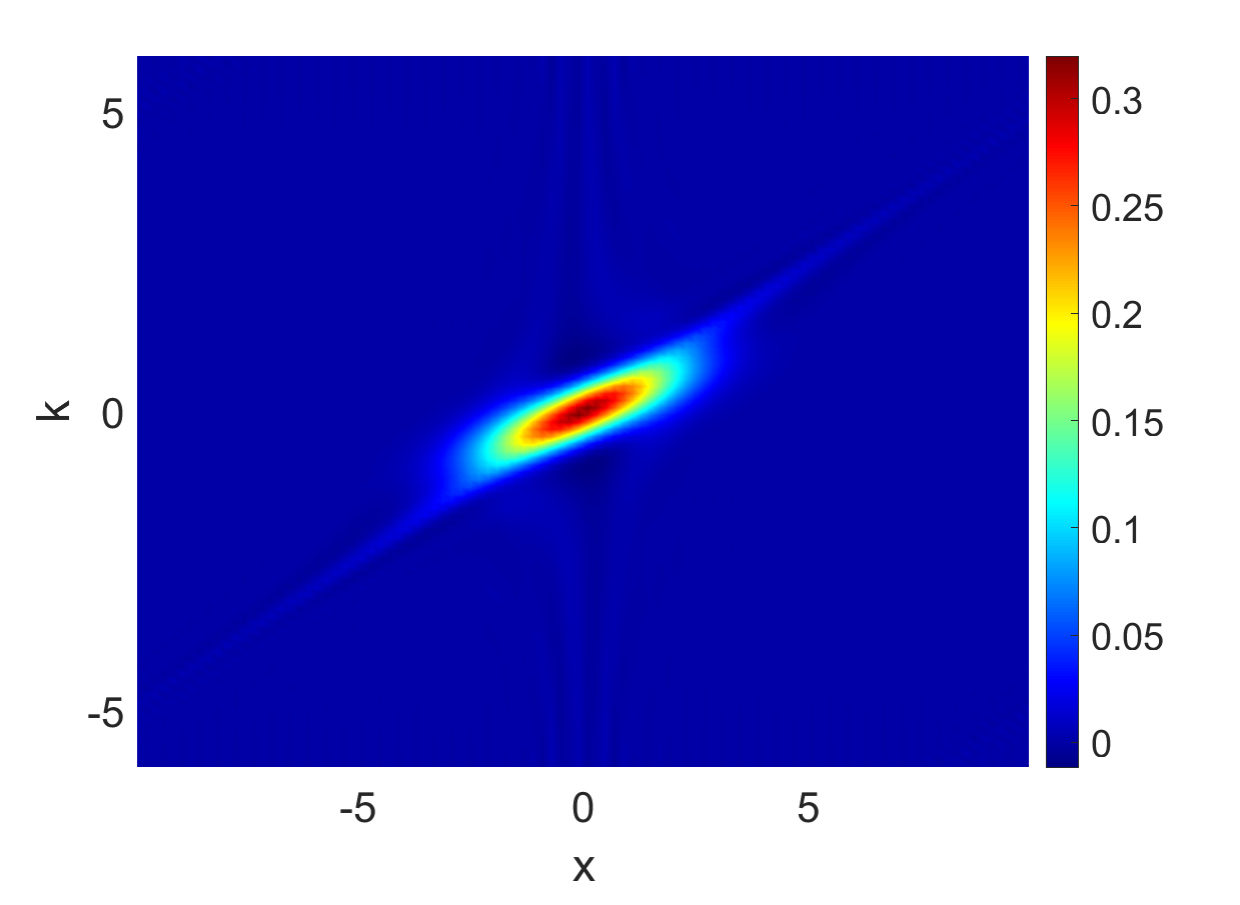}}
	\subfigure[$W_2(x,k,3)$.]
	{\includegraphics[width=0.32\textwidth,height=0.25\textwidth]{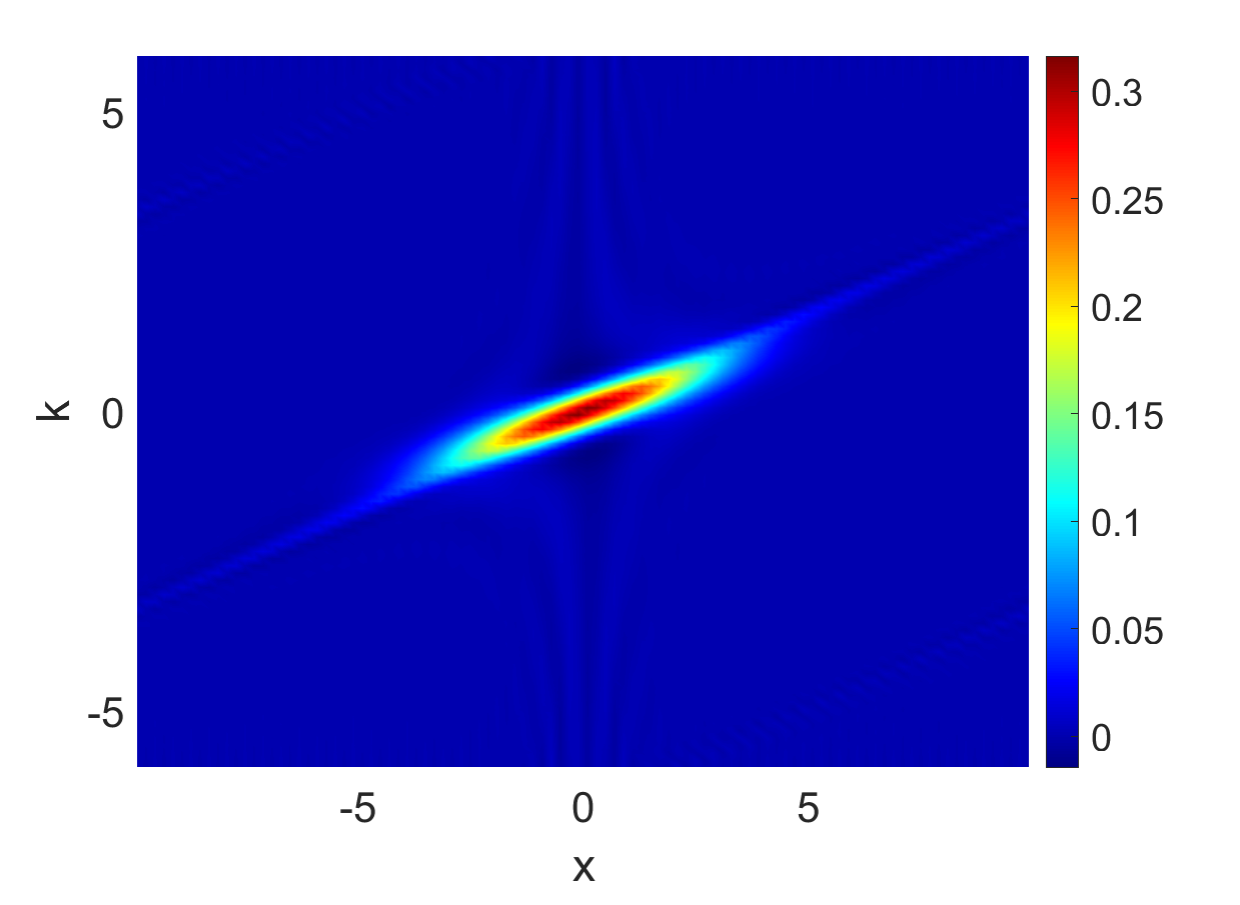}}
	\caption{2D Dirac delta potential. Reduced Wigner functions. The top and bottom rows show $W_1$ and $W_2$, respectively. The columns correspond to $t=1,2,3$ from left to right.}
	\label{fig::dirac_w12}
\end{figure}

In \cref{fig::dirac_w12}, both Gaussian profiles elongate as components
with opposite signs of $k$ travel in opposite directions. Oscillations
develop near the point interaction at $x=0$.

\Cref{reality compare} reports the estimated storage for $f$ and $V_w$ in
double precision and the measured time per step. At $r_1=100$, DLRA reduces
storage from $3.696$ to $0.015$~GiB and time per step from $79.3$ to
$0.4$~s.
\begin{table}[h]
	\centering
	\renewcommand\arraystretch{1.2}
	\caption{Estimated storage and measured time per step for the Dirac delta potential on a $100^4$ grid.}
	\label{reality compare}
	\begin{tabular}{ >{\centering\arraybackslash}p{9em} | *{5}{>{\centering\arraybackslash}c} }
		\hline
		& Full grid & $r_1=50$  & $r_1=100$ & $r_1=150$ & $r_1=200$ \\ [1pt]\hline
		\makecell[cc]{Estimated storage \\ (GiB)}
		& 3.696 & 0.008 & 0.015 & 0.023 & 0.030 \\ [1pt]\hline
		\makecell[cc]{Running time \\ per step (s)} 
		& 79.3 & 0.2 & 0.4 & 0.62 & 0.85  \\ \hline
	\end{tabular}
\end{table}

\subsection{2D rectangular barrier (Goos-H\"anchen shift)}\label{sec:goos-4d}
\begin{figure}[h!]
	\centering
	\subfigure[Beam geometry and lateral shift $S_r$.\label{fig::Gooshanchen}]{%
		\includegraphics[trim=187bp 0bp 88bp 0bp,clip,height=0.455\linewidth]{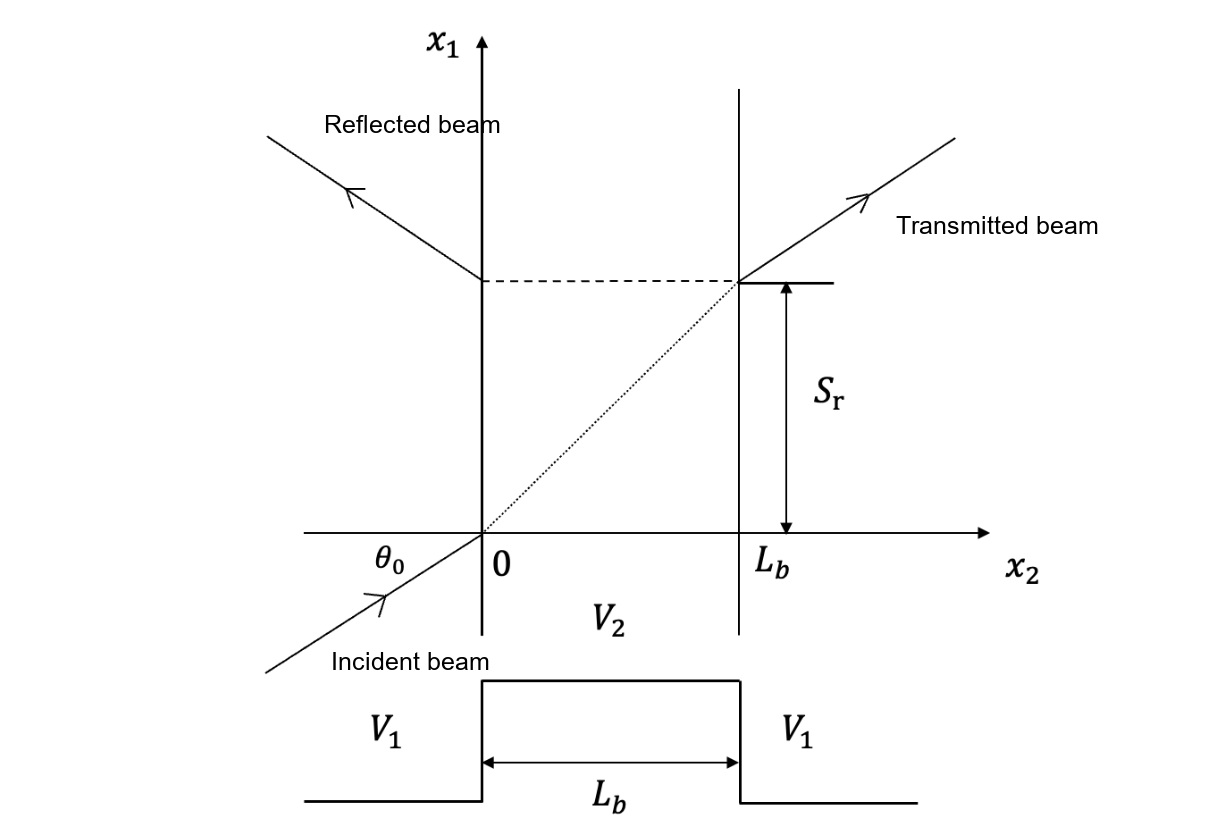}}
	\hspace{0.035\linewidth}
	\subfigure[Temporal convergence at $T=1$.\label{fig::Gooshanchen_rate}]{%
		\includegraphics[height=0.455\linewidth]{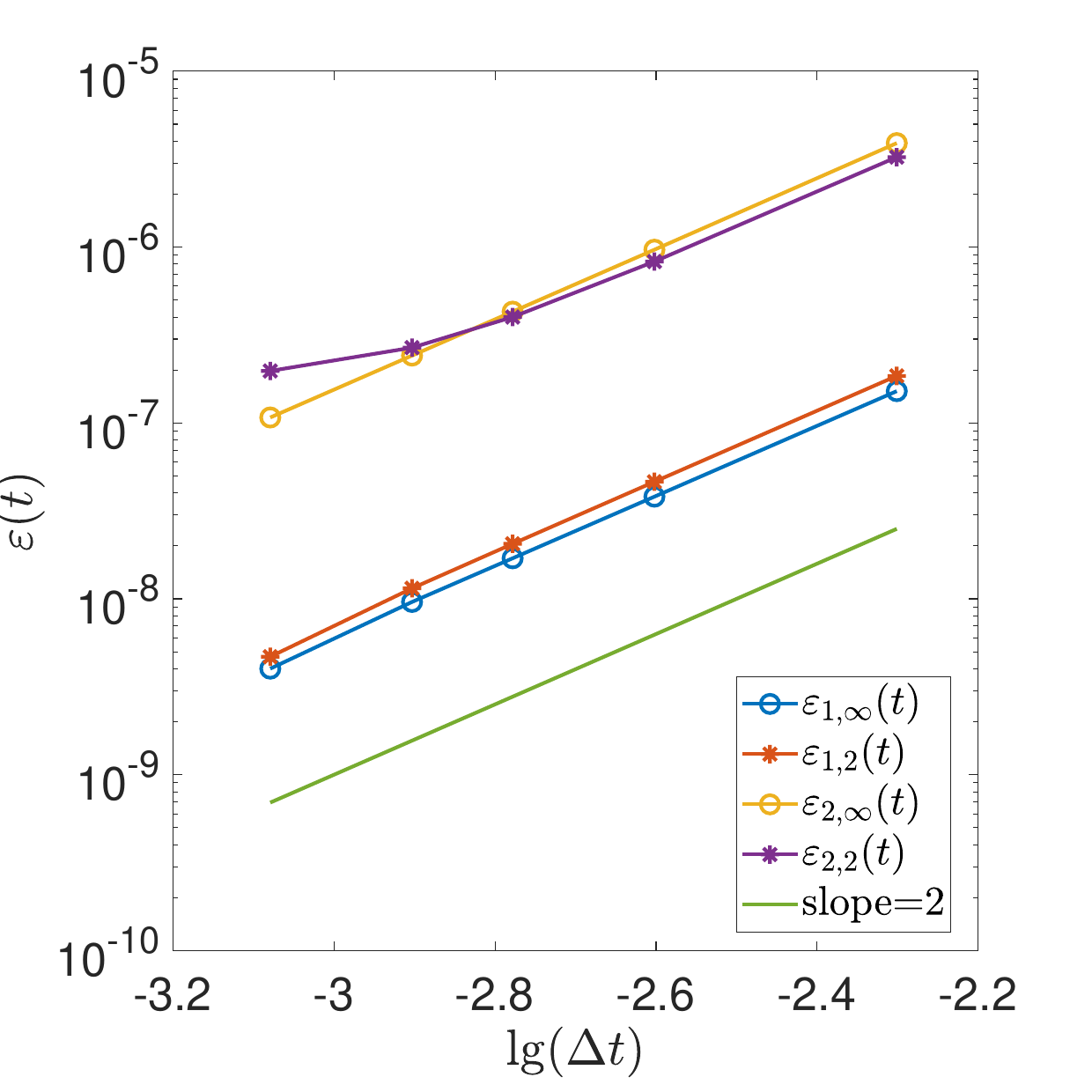}}
	\caption{2D rectangular barrier (Goos-H\"anchen shift). Beam geometry for a barrier of height $V_2-V_1$ and convergence of the reduced Wigner functions.}
	\label{fig::Gooshanchen_setup_rate}
\end{figure}

An electron beam reflected at a barrier of height $V_2-V_1>0$ can be
displaced along the interface relative to the specular path
(\cref{fig::Gooshanchen}). This displacement is the Goos-H\"anchen shift
\cite{majari2023Electronic}.

Following \cite{su2025nonlocalized}, we consider a rectangular barrier occupying $\mathcal R_2=[-30,30]\times[0,30]$.
More generally, for $V(\bx)=V_d\chi_{\mathcal R_d}(\bx)$
with $\mathcal R_d=\prod_{j=1}^d[L_j,U_j]$, \eqref{hatVtoVw} gives
\begin{equation}\label{eq:barrier-kernel}
 V_w(\bx,\bk)=\frac{2V_d}{\hbar\pi^d}
 \prod_{j=1}^d\frac{\sin[k_j(U_j-L_j)]}{k_j}
 \sin\!\left(\sum_{j=1}^d k_j(2x_j-L_j-U_j)\right),
\end{equation}
where the quotient at $k_j=0$ equals $U_j-L_j$. For $d=2$, we have $R=2$.

We test temporal convergence at $T=1$ with
$\Delta t=1/200$, $1/400$, $1/600$, $1/800$ and $1/1200$.
Using the same reference solver as in \cref{sec:dirac-example}, we observe nearly second-order temporal convergence for both reduced Wigner functions, as shown in \cref{fig::Gooshanchen_rate}.

\begin{figure}[h]
	\centering
	\subfigure[$X_{12}(x_1,x_2,0)$.\label{fig::Gooshanchen_X_t0}]
	{\includegraphics[width=0.32\textwidth,height=0.25\textwidth]{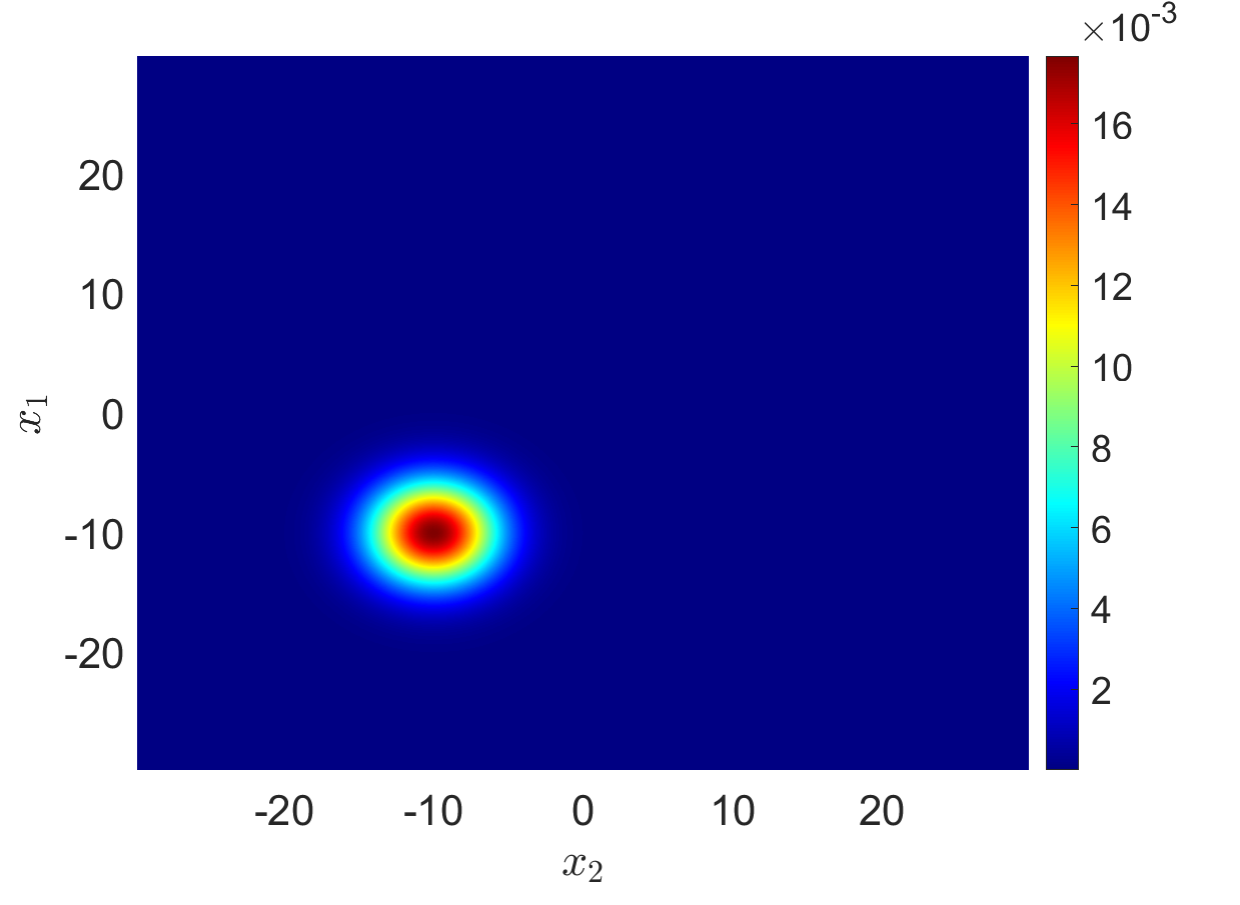}}
	\subfigure[$X_{12}(x_1,x_2,5)$.\label{fig::Gooshanchen_X_t5}]
	{\includegraphics[width=0.32\textwidth,height=0.25\textwidth]{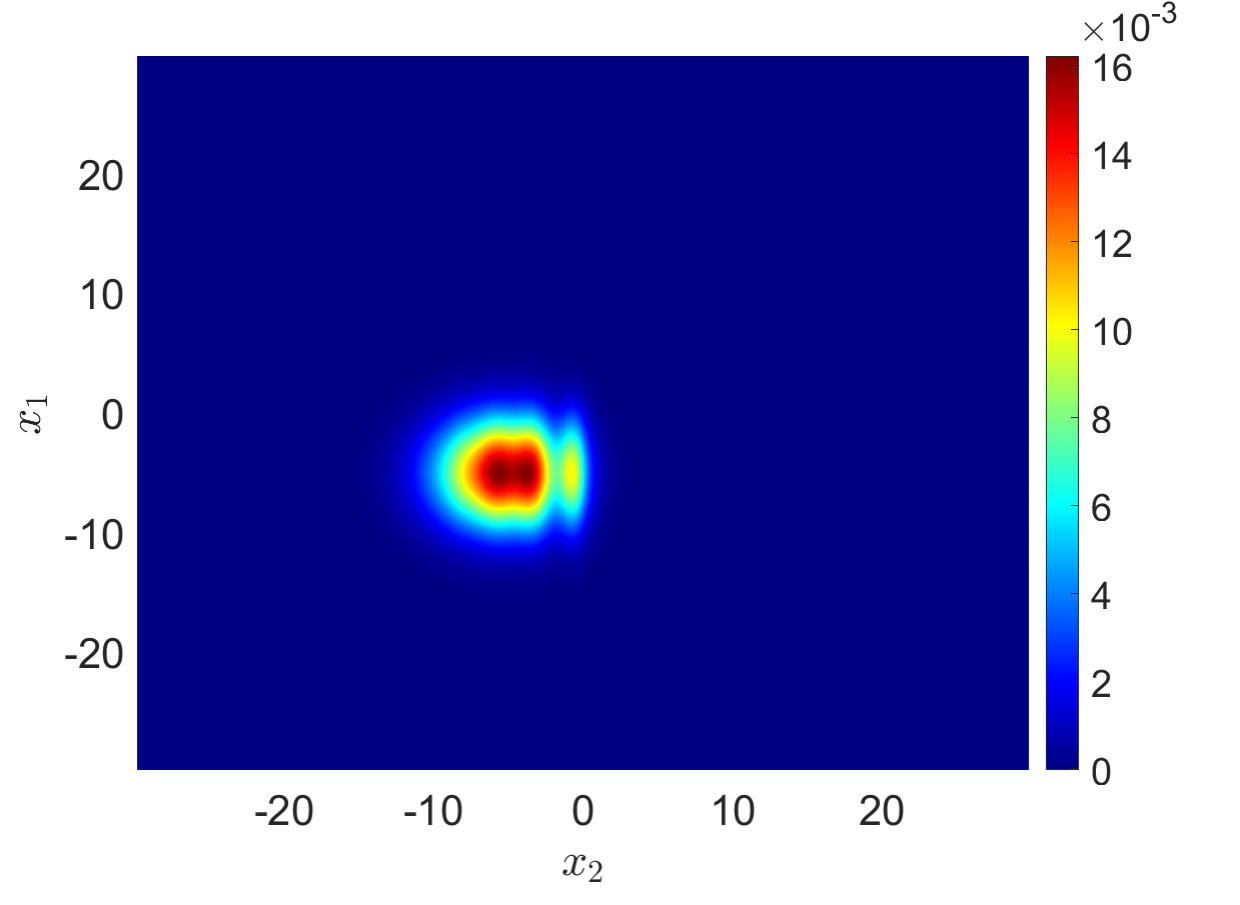}}
	\subfigure[$X_{12}(x_1,x_2,10)$.\label{fig::Gooshanchen_X_t10}]
	{\includegraphics[width=0.32\textwidth,height=0.25\textwidth]{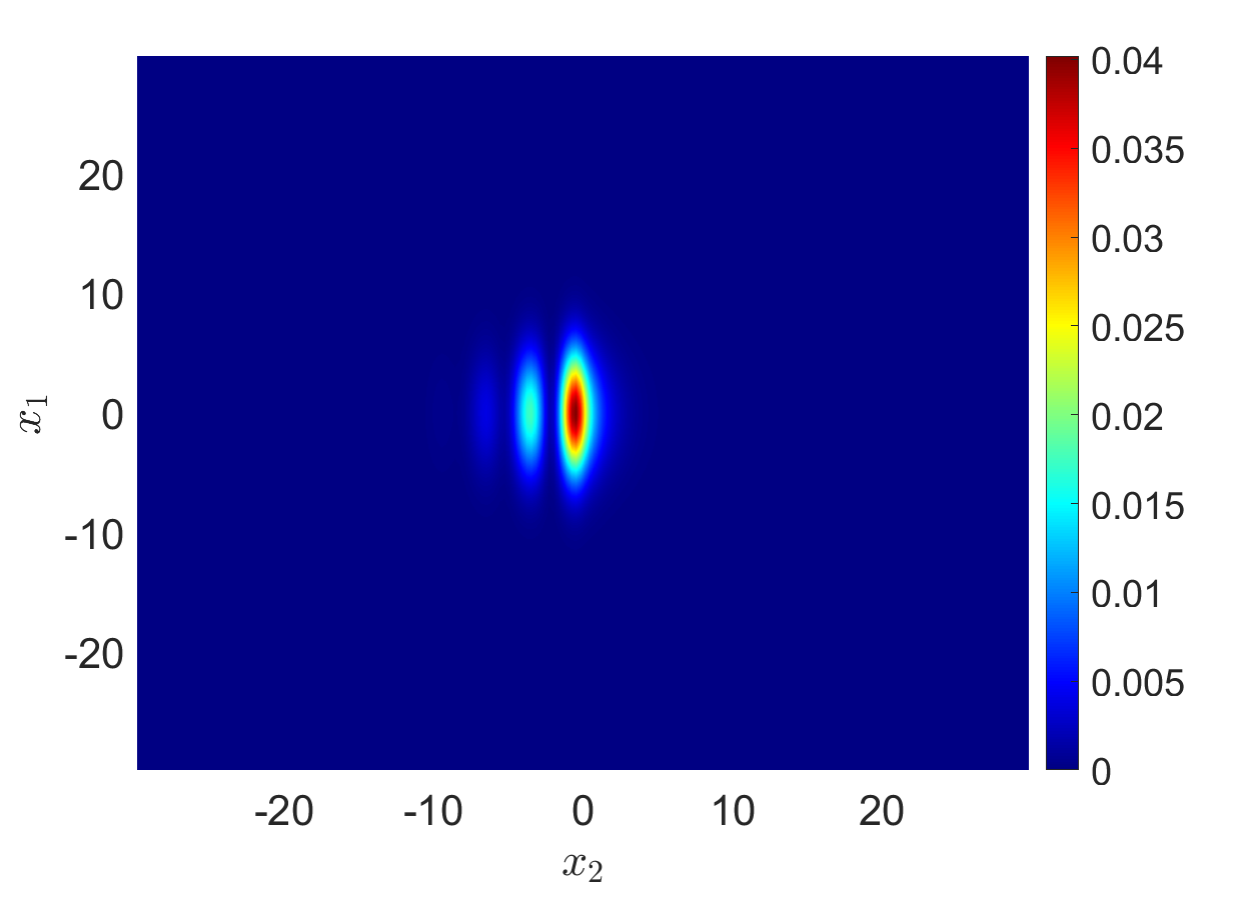}}\\
	\subfigure[$X_{12}(x_1,x_2,15)$.\label{fig::Gooshanchen_X_t15}]
	{\includegraphics[width=0.32\textwidth,height=0.25\textwidth]{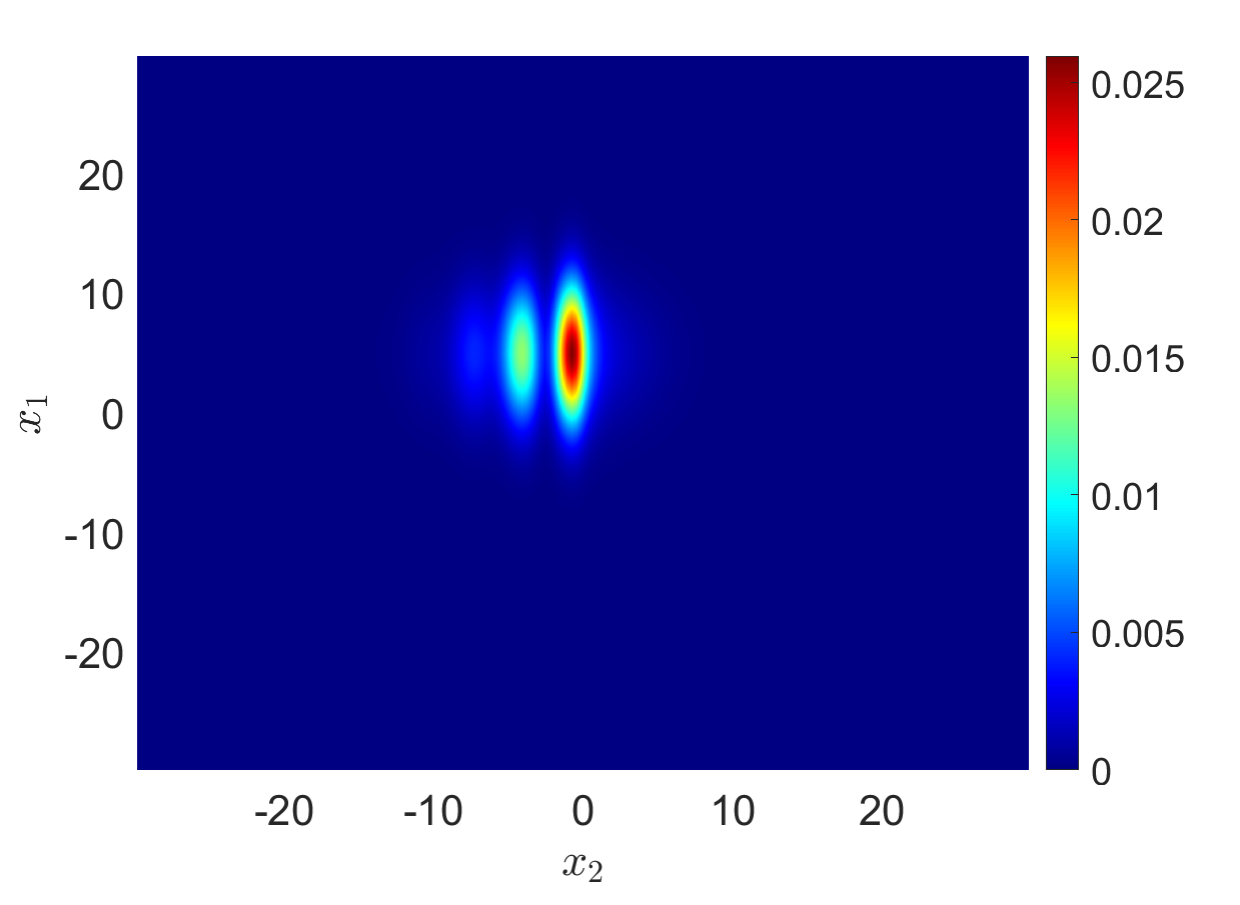}}
	\subfigure[$X_{12}(x_1,x_2,20)$.\label{fig::Gooshanchen_X_t20}]
	{\includegraphics[width=0.32\textwidth,height=0.25\textwidth]{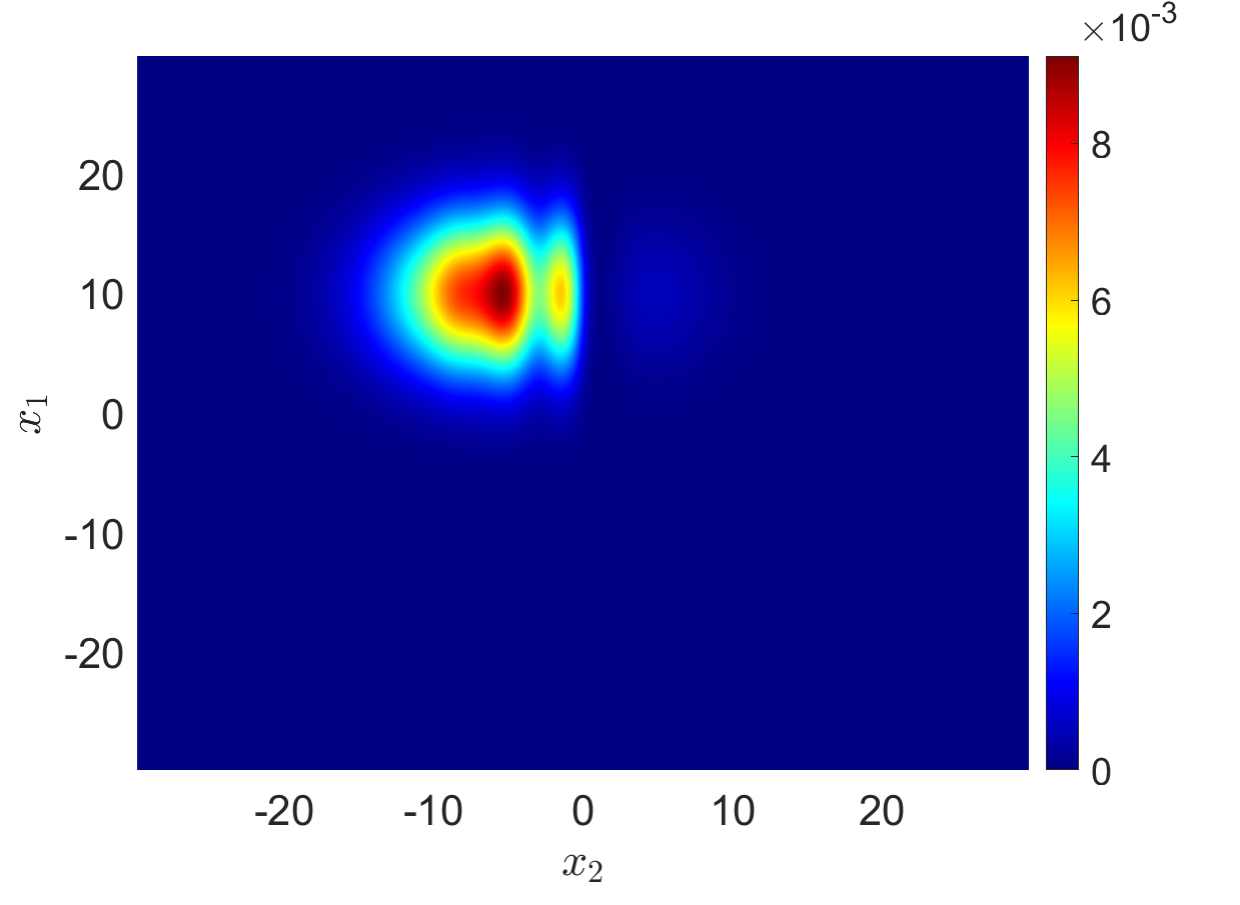}}
	\subfigure[$X_{12}(x_1,x_2,25)$.\label{fig::Gooshanchen_X_t25}]
	{\includegraphics[width=0.32\textwidth,height=0.25\textwidth]{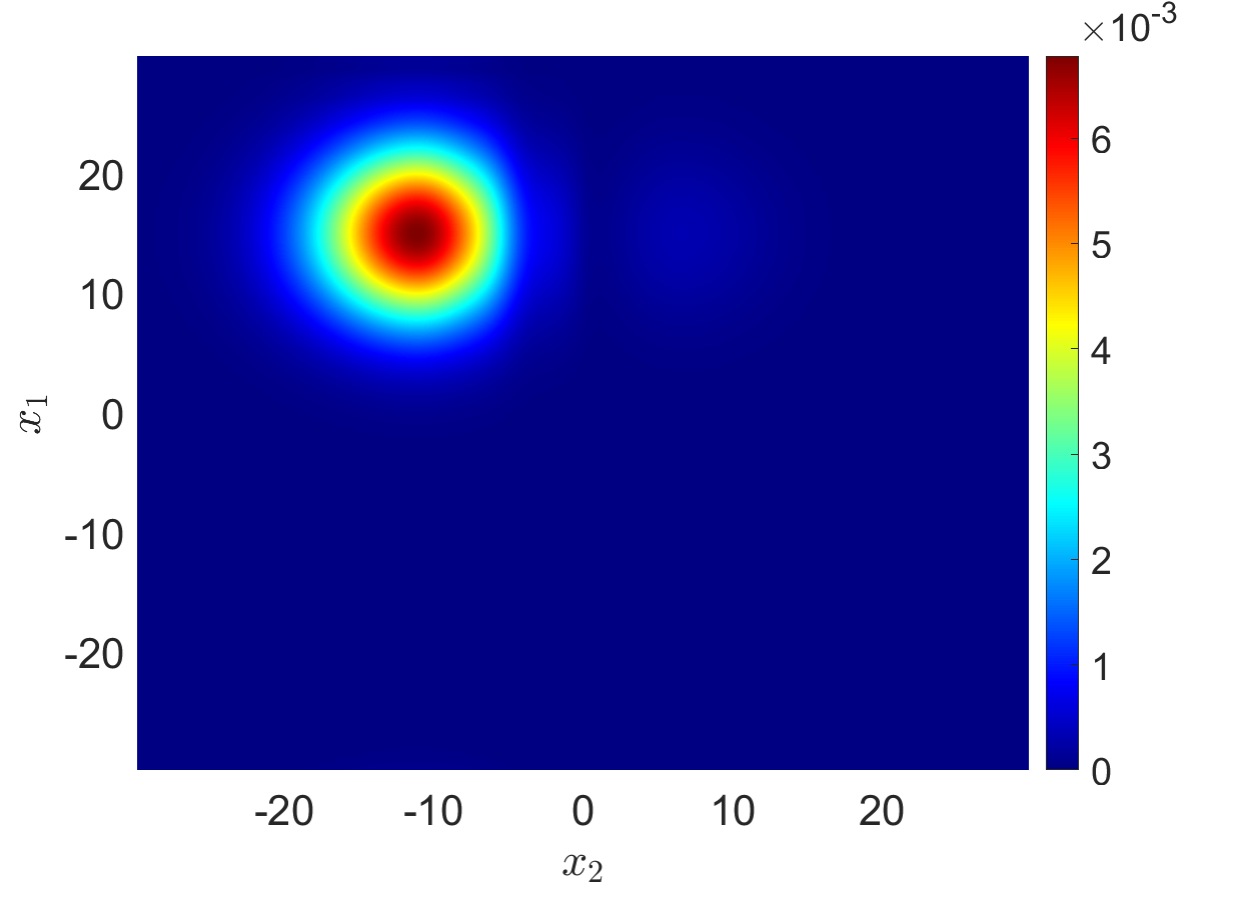}}
	\caption{2D rectangular barrier (Goos-H\"anchen shift). Reflection of the Gaussian wave packet at the interface $x_2=0$. The panels show the spatial marginal $X_{12}$ from $t=0$ to $t=25$.}
	\label{fig::Gooshanchen_Xfig}
\end{figure}

In \cref{fig::Gooshanchen_Xfig}, the packet approaches the interface
$x_2=0$ along $x_1=x_2$. Interference fringes form where the incident and
reflected packets overlap. 
The reflected packet then moves toward larger $x_1$ and smaller $x_2$. 
Its profile becomes nearly Gaussian again but is broader than the incident profile.

\begin{figure}[h]
	\centering
	\subfigure[Varying $k_{1,0}=k_{2,0}$ at $V_2=2$.\label{fig::change_k}]
	{\includegraphics[width=0.48\textwidth,height=0.4\textwidth]{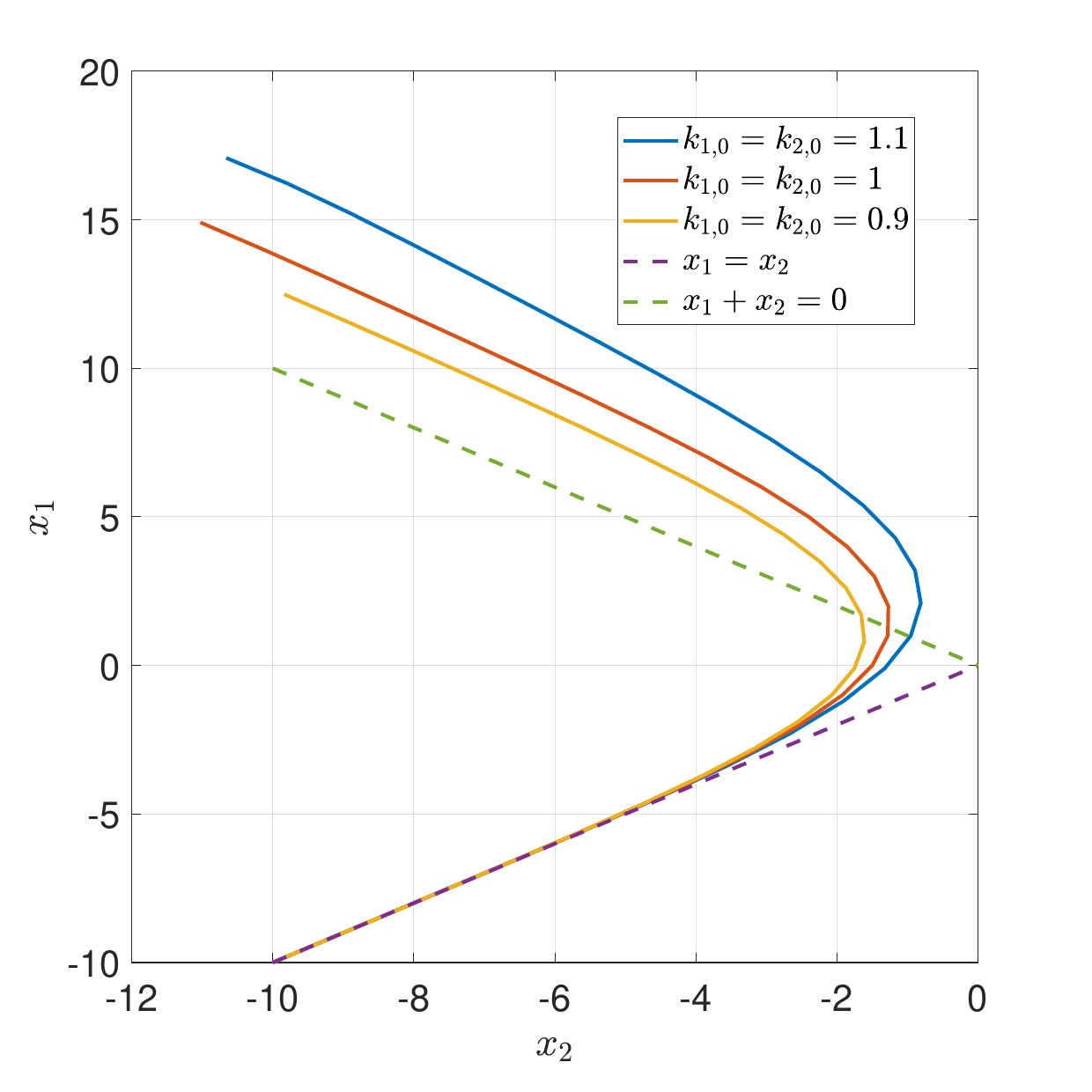}}
	\subfigure[Varying $V_2$ at $k_{1,0}=k_{2,0}=1$.\label{fig::change_V}]
	{\includegraphics[width=0.48\textwidth,height=0.4\textwidth]{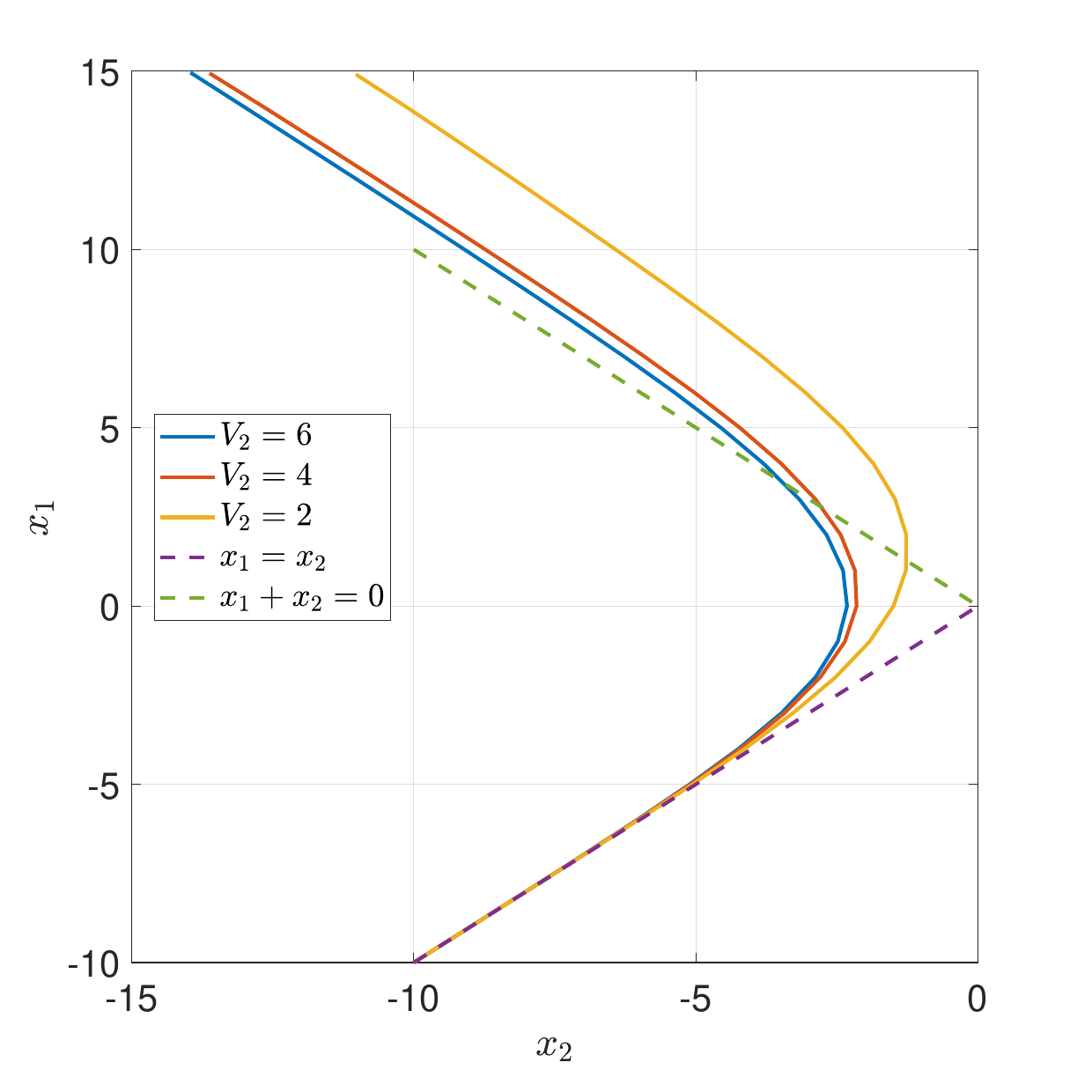}}
	\caption{2D rectangular barrier (Goos-H\"anchen shift). Trajectories of the mean position $\bar{\bx}(t)$ in the $(x_2,x_1)$-plane. The dashed lines indicate the incident path and the path of specular reflection.}
	\label{fig::Gooshanchen_meanx}
\end{figure}

To examine the lateral displacement upon reflection, we track the
mean position of the wave packet,
\begin{align}
	\bar{\bx}(t):=(\bar{x}_1(t),\bar{x}_2(t))=\int_{\mathbb{R}^2} \int_{\mathbb{R}^2} \bx f(\bx, \bk ,t) \D \bx \D \bk.
\end{align}
In \cref{fig::Gooshanchen_meanx}, the reflected trajectory is nearly
parallel to the specular path $x_1=-x_2$. The offset between them
indicates the lateral shift.
Starting from the values in \cref{tab:parameters}, we vary either the
incident wave vector or the barrier height. Increasing $k_{1,0}$ and
$k_{2,0}$ equally keeps the incidence angle fixed and brings the turning
point closer to the interface (\cref{fig::change_k}). 
When transmission becomes appreciable, the mean position no longer accurately tracks the center of the reflected wave packet.
Increasing $V_2$ at fixed $\bk_0$ reduces the lateral shift
(\cref{fig::change_V}).

\subsection{2D logarithmic potential}\label{sec:log-example}
\begin{figure}[h!]
	\centering
	\subfigure[Relative error $|1-r^2S_M(r)|$ on $\lbrack\delta,b\rbrack$ for different values of $M$.\label{SOG_approx}]{\includegraphics[width=0.48\textwidth,height=0.4\textwidth]{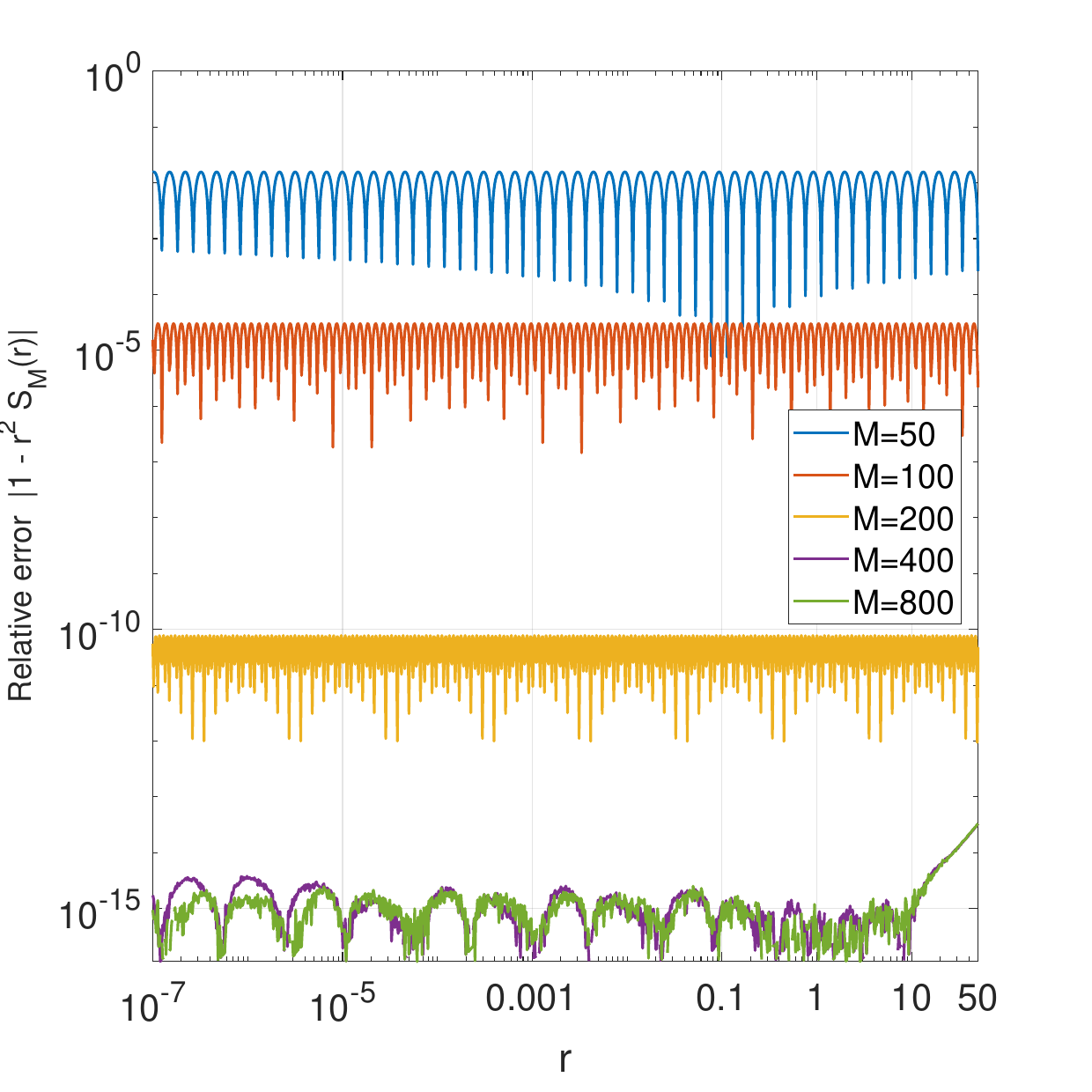}}
	\subfigure[Temporal convergence at $T=2$.\label{log_rate}]{\includegraphics[width=0.48\textwidth,height=0.4\textwidth]{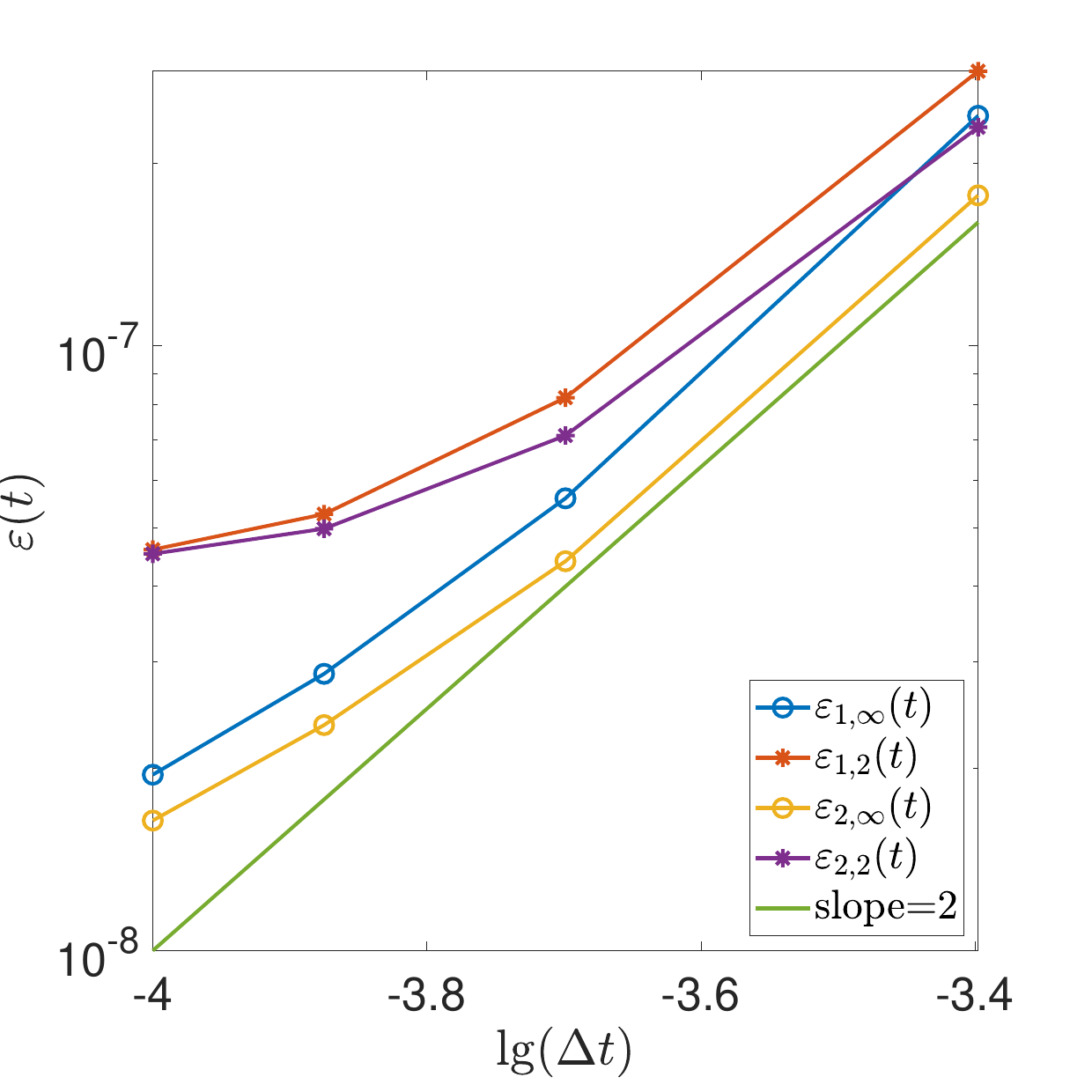}}
	\caption{2D logarithmic potential. SOG approximation of the radial factor and temporal convergence of the reduced Wigner functions.}
	\label{fig::Fermion_and_rate}
\end{figure}

For the logarithmic potential \eqref{log_pot}, we target an absolute SOG
error of $10^{-10}$ in the potential term. We take
$[\delta,b]=[10^{-7},50]$ and $\varepsilon=10^{-13}$. With
$M_x=10\sqrt{2}$, $M_k=6\sqrt{2}$ and the empirical estimates
$M_f=C_f=10$, $M_f^1=50$ and $\beta=1$, \eqref{2d SOE convolution error}
gives an estimated bound of $1.48\times10^{-10}$ on $|E|$, or
$4.71\times10^{-11}$ on $|C_2E|$ since $C_2=1/\pi$.
With the weights in \eqref{soe:weights}, $M=400$ suffices to meet the relative tolerance at the sampled radii (\cref{SOG_approx}).
Truncating the SVD of the sampled $S_{400}$ to $\widetilde M=23$
terms gives a relative Frobenius error of $4.81\times10^{-13}$ on
the nonzero grid points. We use $R=46$ real CP terms for $V_w$.

We test temporal convergence at $T=2$ with $\Delta t=1/2500$, $1/5000$,
$1/7500$ and $1/10000$. Both solvers use the same SOG approximation of
the kernel. In \cref{log_rate}, the errors initially decrease
approximately quadratically with $\Delta t$. Convergence slows as $\Delta t$ decreases further. 
The errors are mainly concentrated near the boundary of the truncated $\bk$-domain. 
The accuracy of Wigner simulations depends on both the size of the truncated wave vector domain and its discretization \cite{shao2011adaptive,shao2023nonlocalization,shao2026adaptive}.
This suggests that the truncation in $\bk$ may contribute to the observed slowdown in convergence.

\begin{figure}[h!]
	\centering
	\subfigure[$W_1(x,k,0.5).$]
	{\includegraphics[width=0.32\textwidth,height=0.25\textwidth]{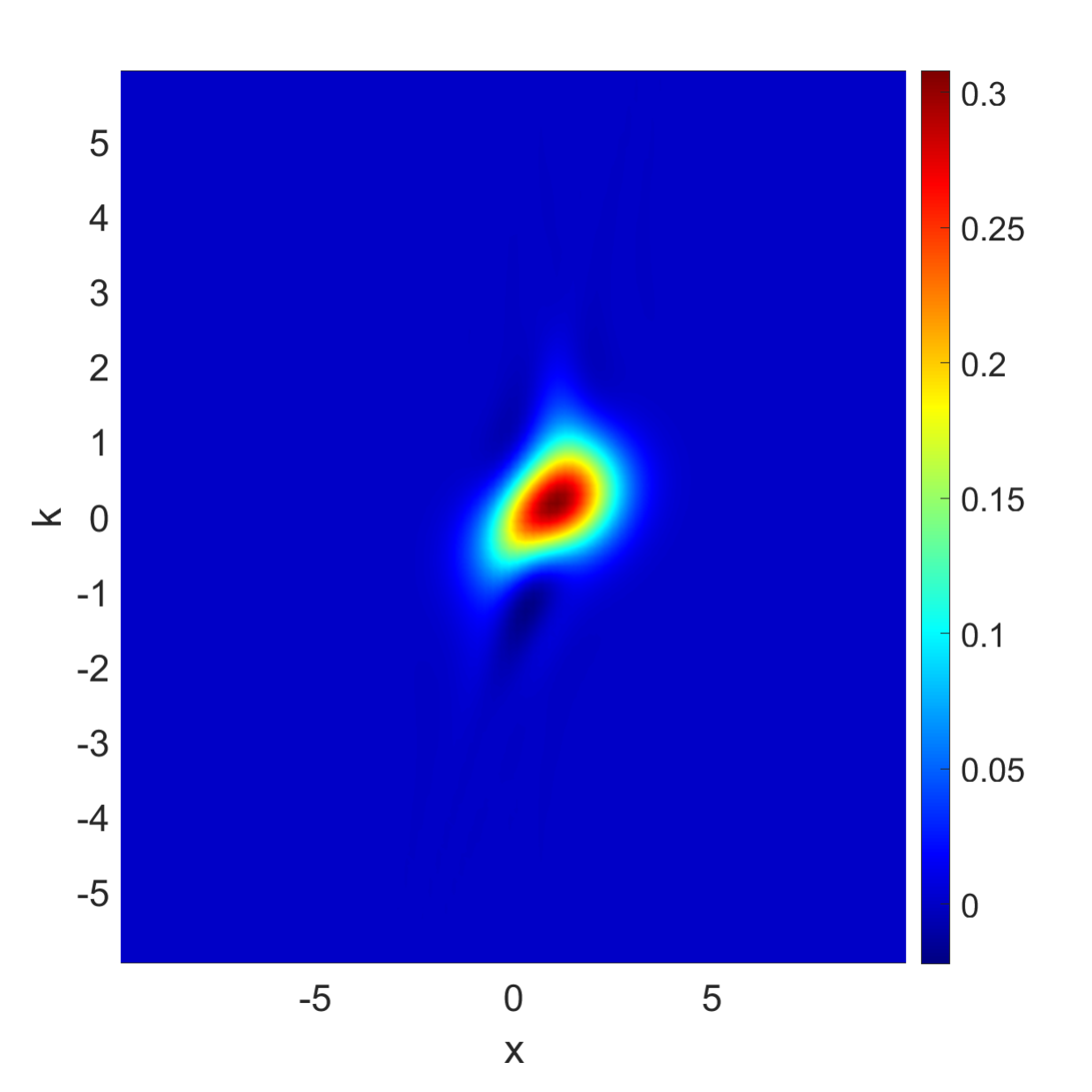}}
	\subfigure[$W_2(x,k,0.5).$]
	{\includegraphics[width=0.32\textwidth,height=0.25\textwidth]{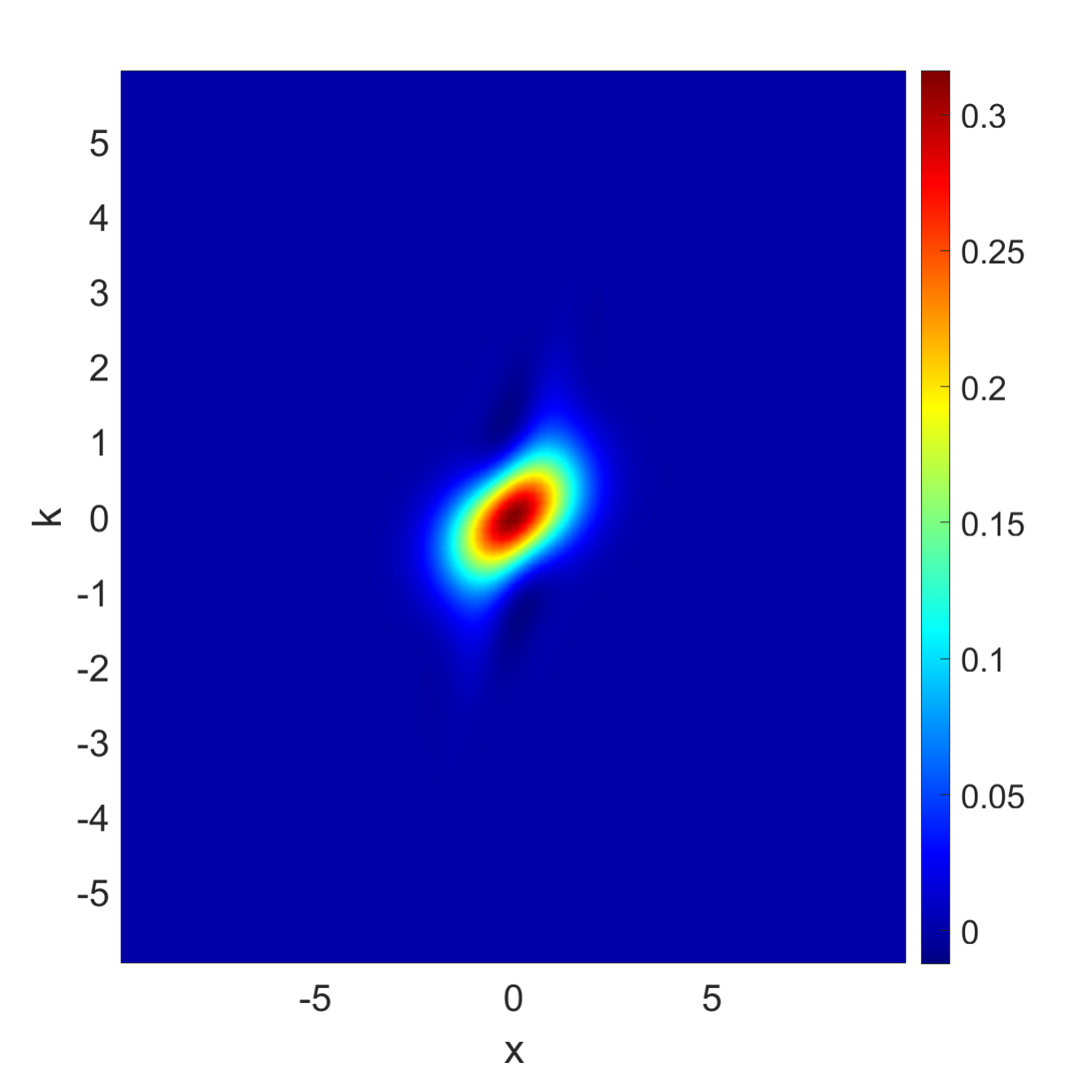}}
	\subfigure[$X_{12}(x_1,x_2,0.5).$]
	{\includegraphics[width=0.32\textwidth,height=0.25\textwidth]{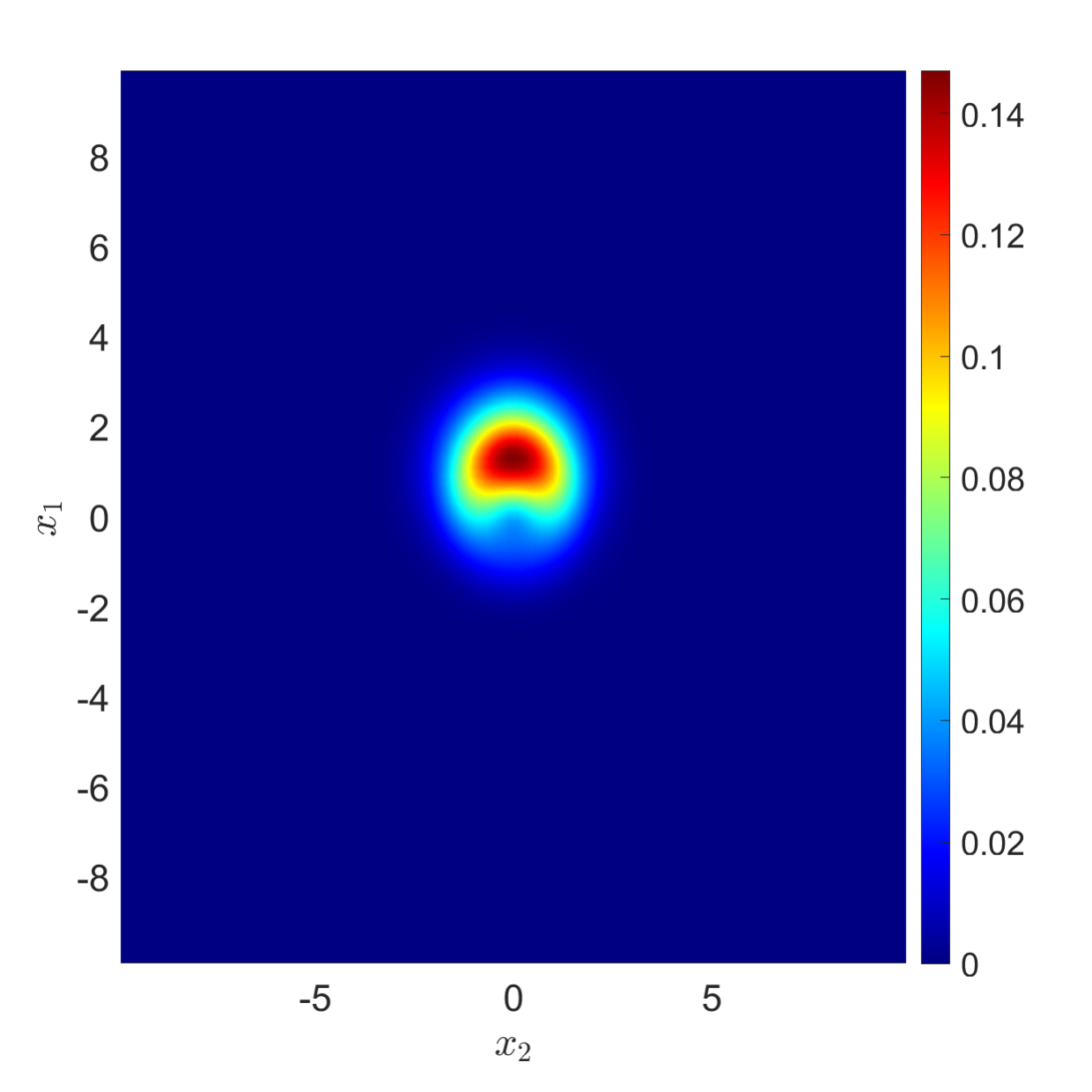}}\\
	\subfigure[$W_1(x,k,1).$]
	{\includegraphics[width=0.32\textwidth,height=0.25\textwidth]{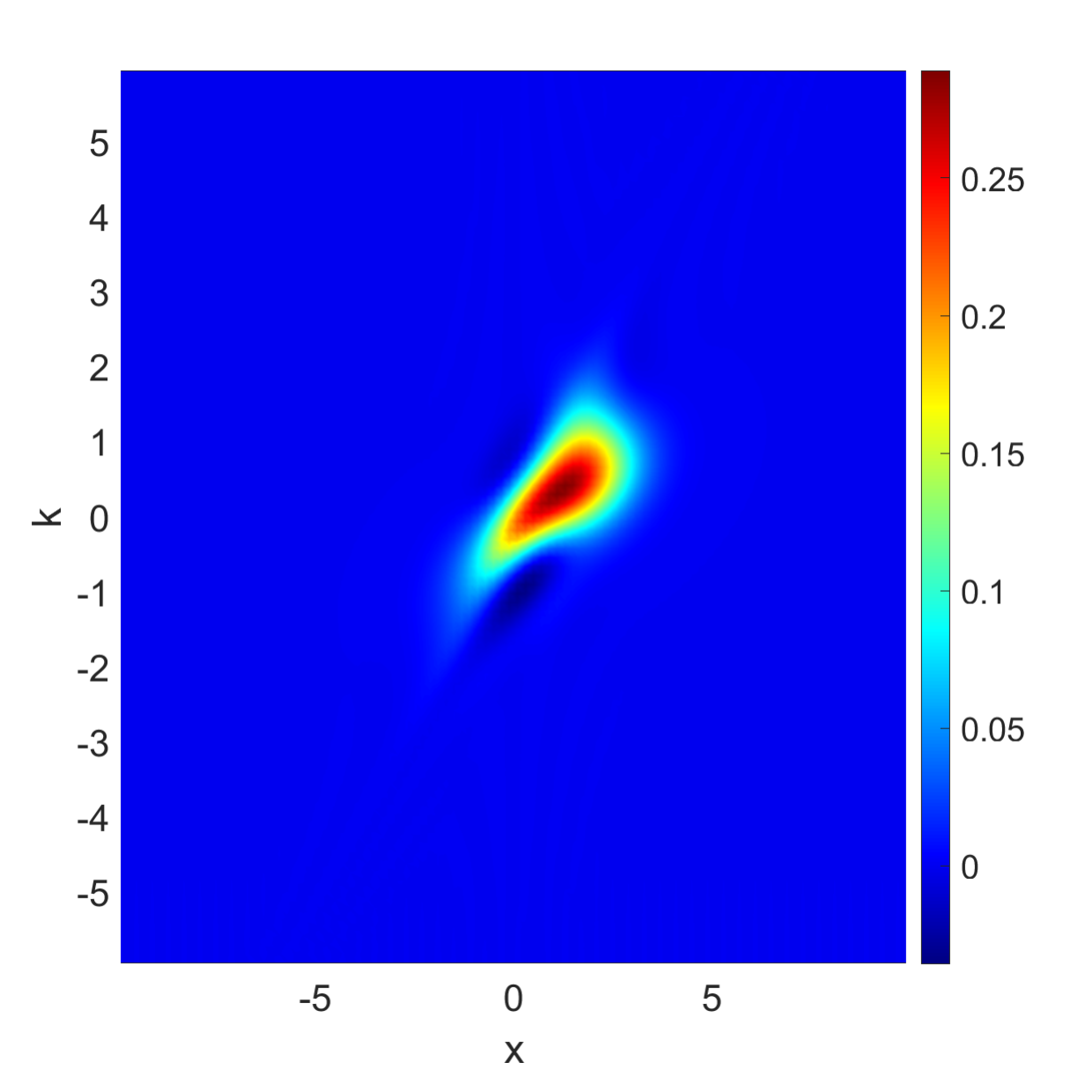}}
	\subfigure[$W_2(x,k,1).$]
	{\includegraphics[width=0.32\textwidth,height=0.25\textwidth]{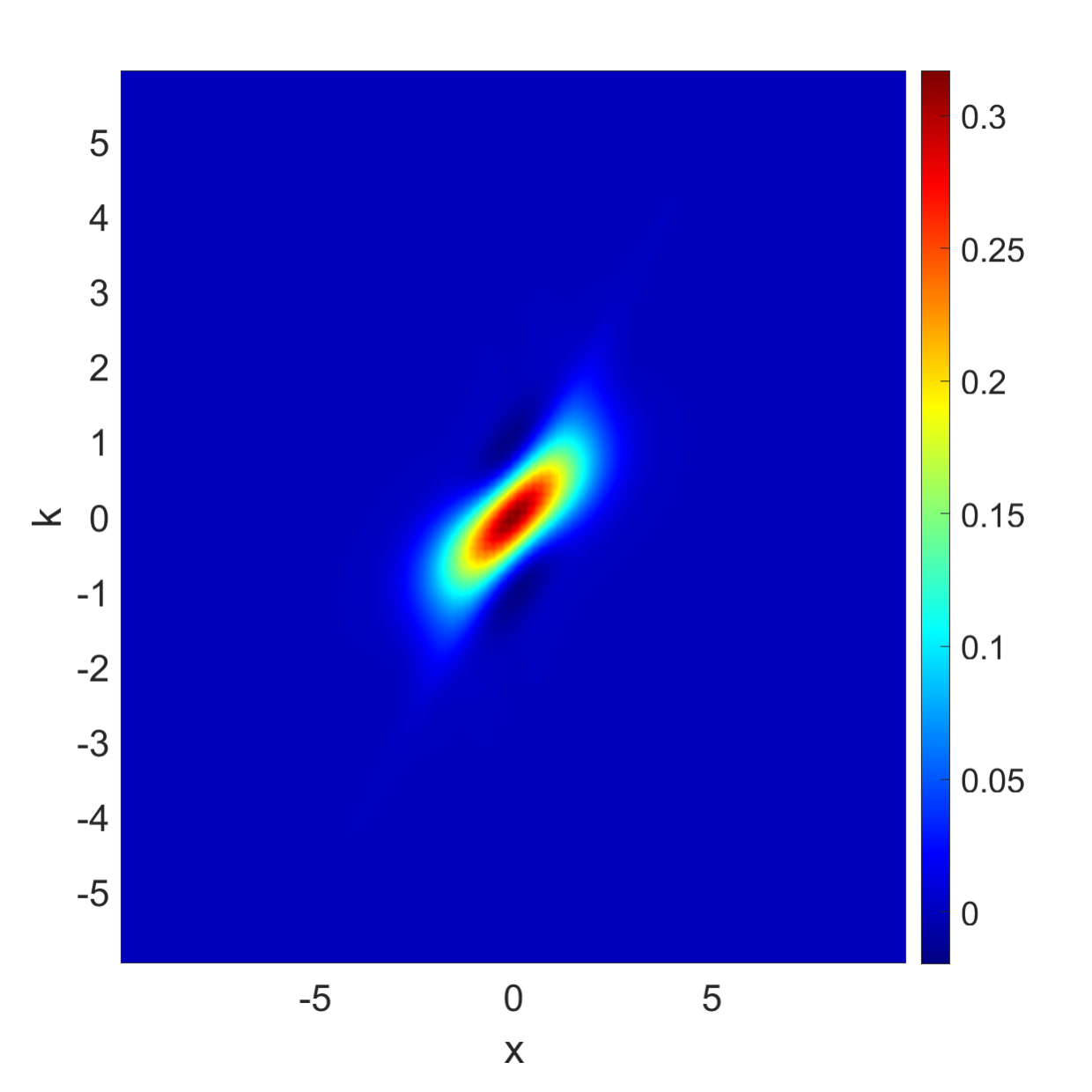}}
	\subfigure[$X_{12}(x_1,x_2,1).$]
	{\includegraphics[width=0.32\textwidth,height=0.25\textwidth]{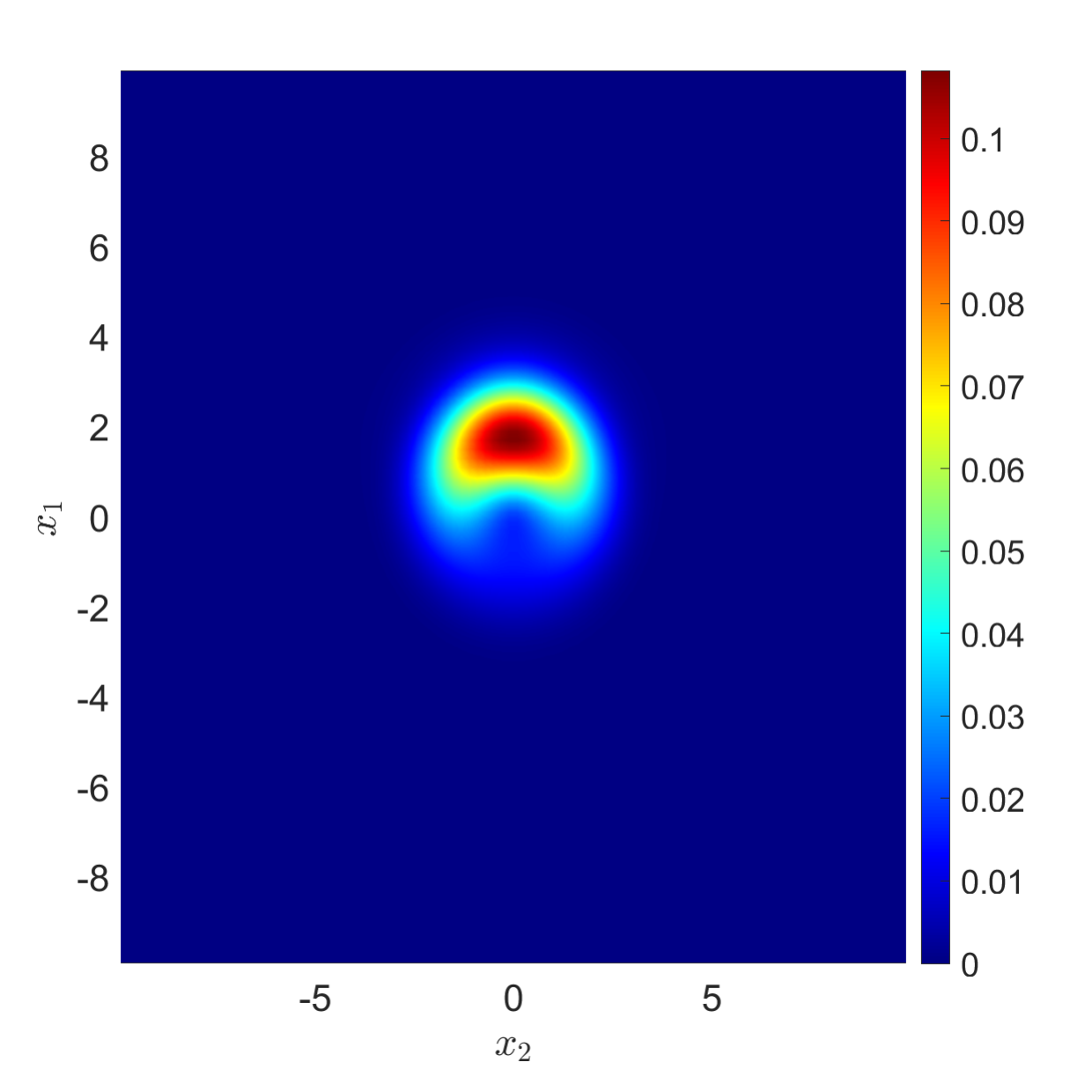}}\\
	\subfigure[$W_1(x,k,1.5).$]
	{\includegraphics[width=0.32\textwidth,height=0.25\textwidth]{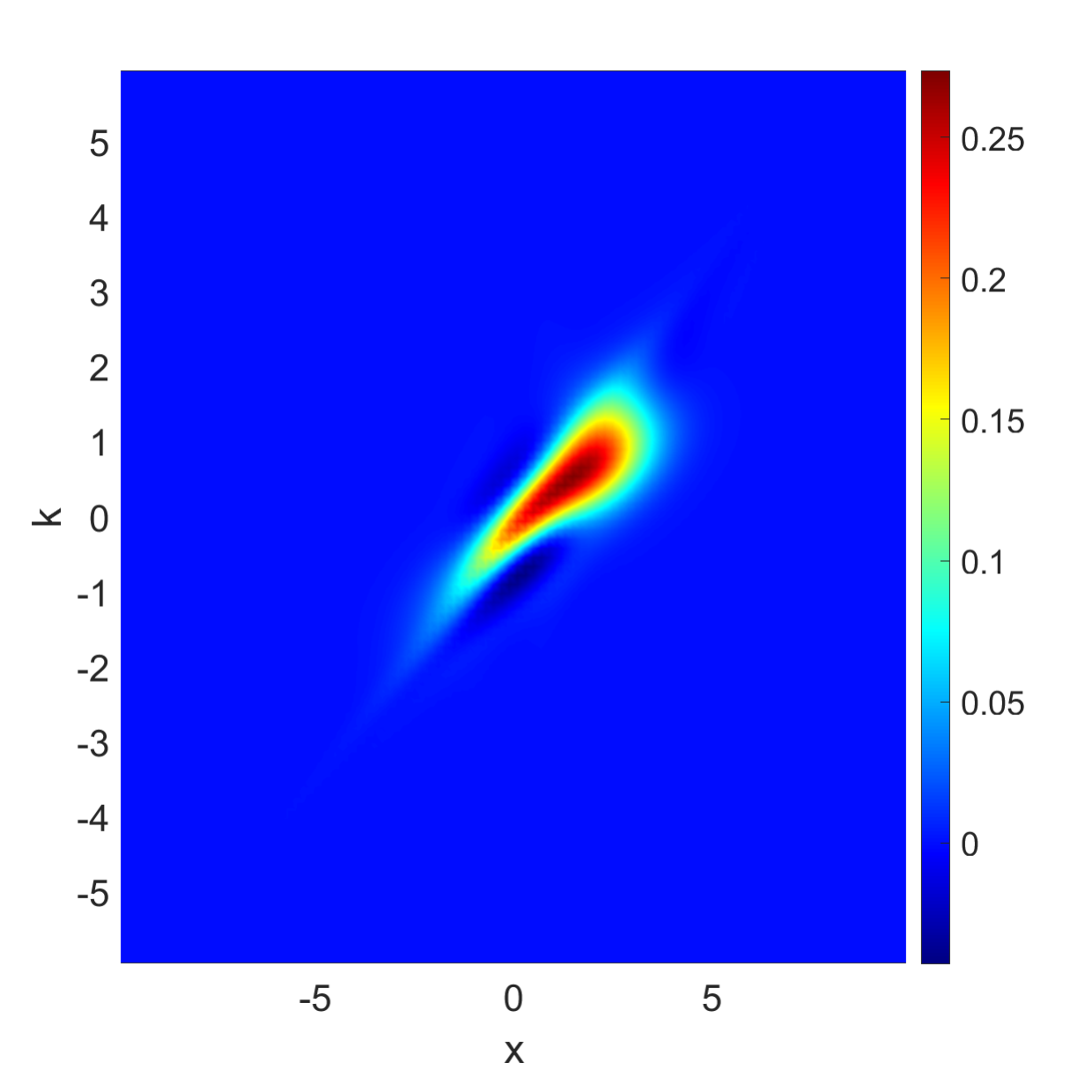}}
	\subfigure[$W_2(x,k,1.5).$]
	{\includegraphics[width=0.32\textwidth,height=0.25\textwidth]{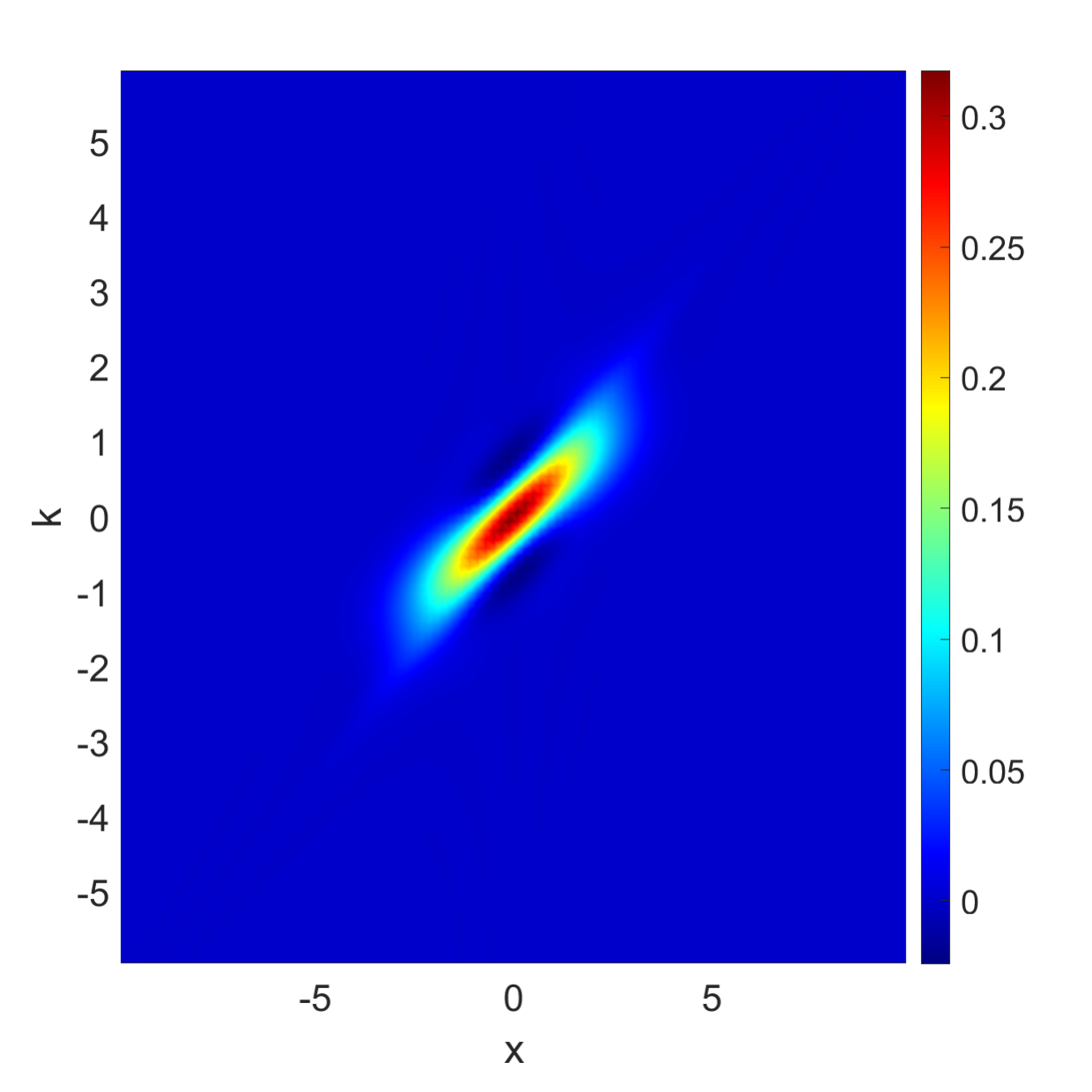}}
	\subfigure[$X_{12}(x_1,x_2,1.5).$]
	{\includegraphics[width=0.32\textwidth,height=0.25\textwidth]{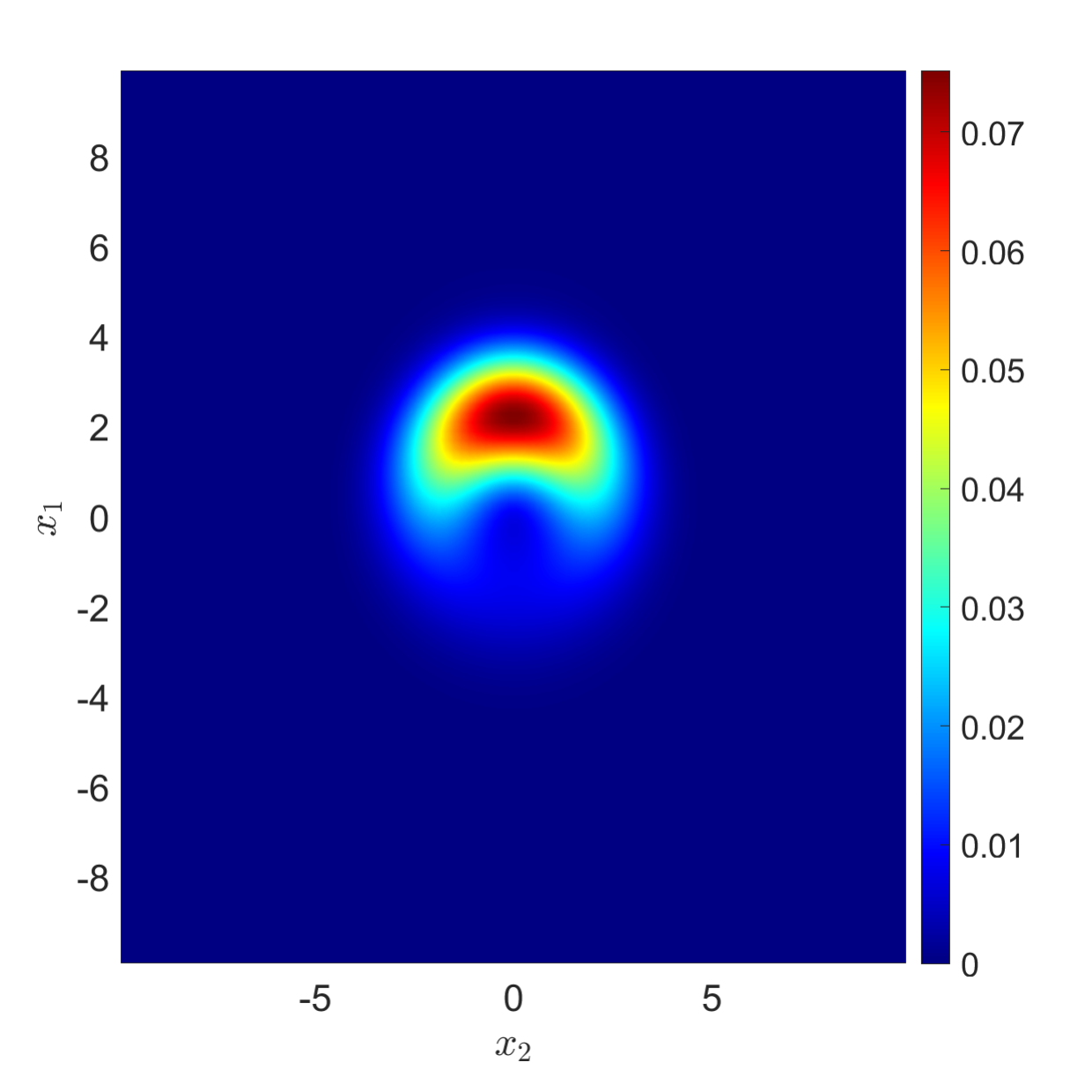}}\\
	\subfigure[$W_1(x,k,2).$]
	{\includegraphics[width=0.32\textwidth,height=0.25\textwidth]{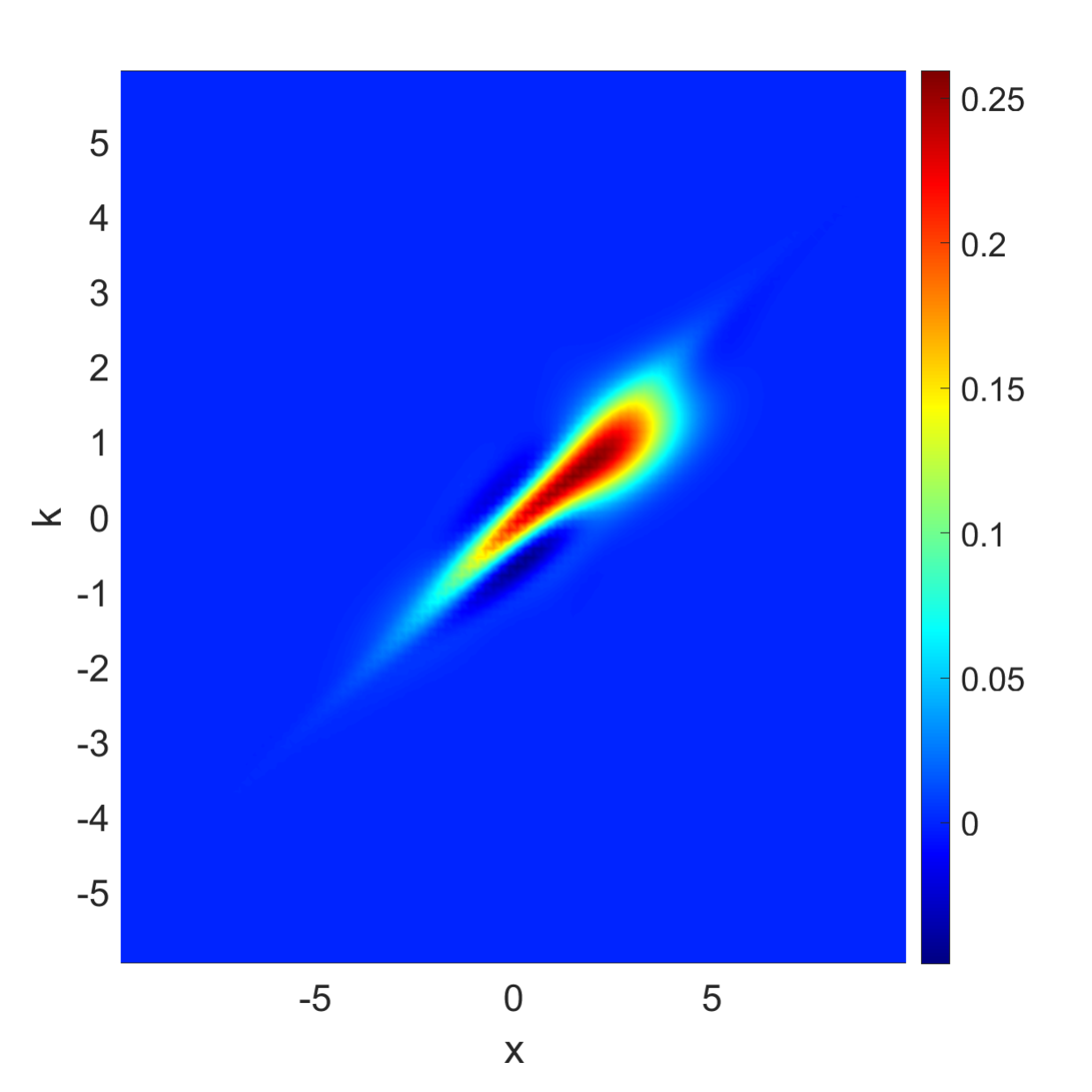}}
	\subfigure[$W_2(x,k,2).$]
	{\includegraphics[width=0.32\textwidth,height=0.25\textwidth]{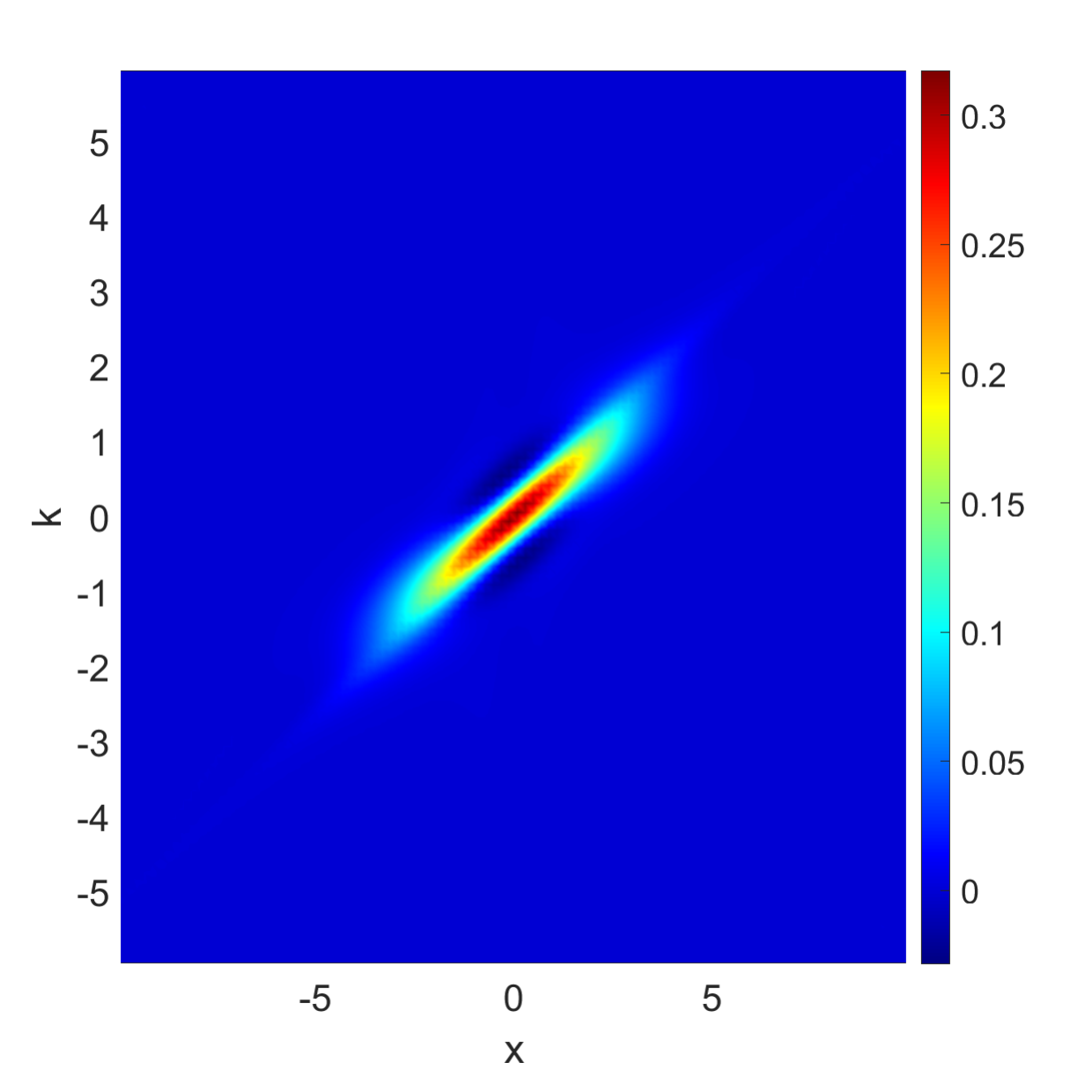}}
	\subfigure[$X_{12}(x_1,x_2,2).$]
	{\includegraphics[width=0.32\textwidth,height=0.25\textwidth]{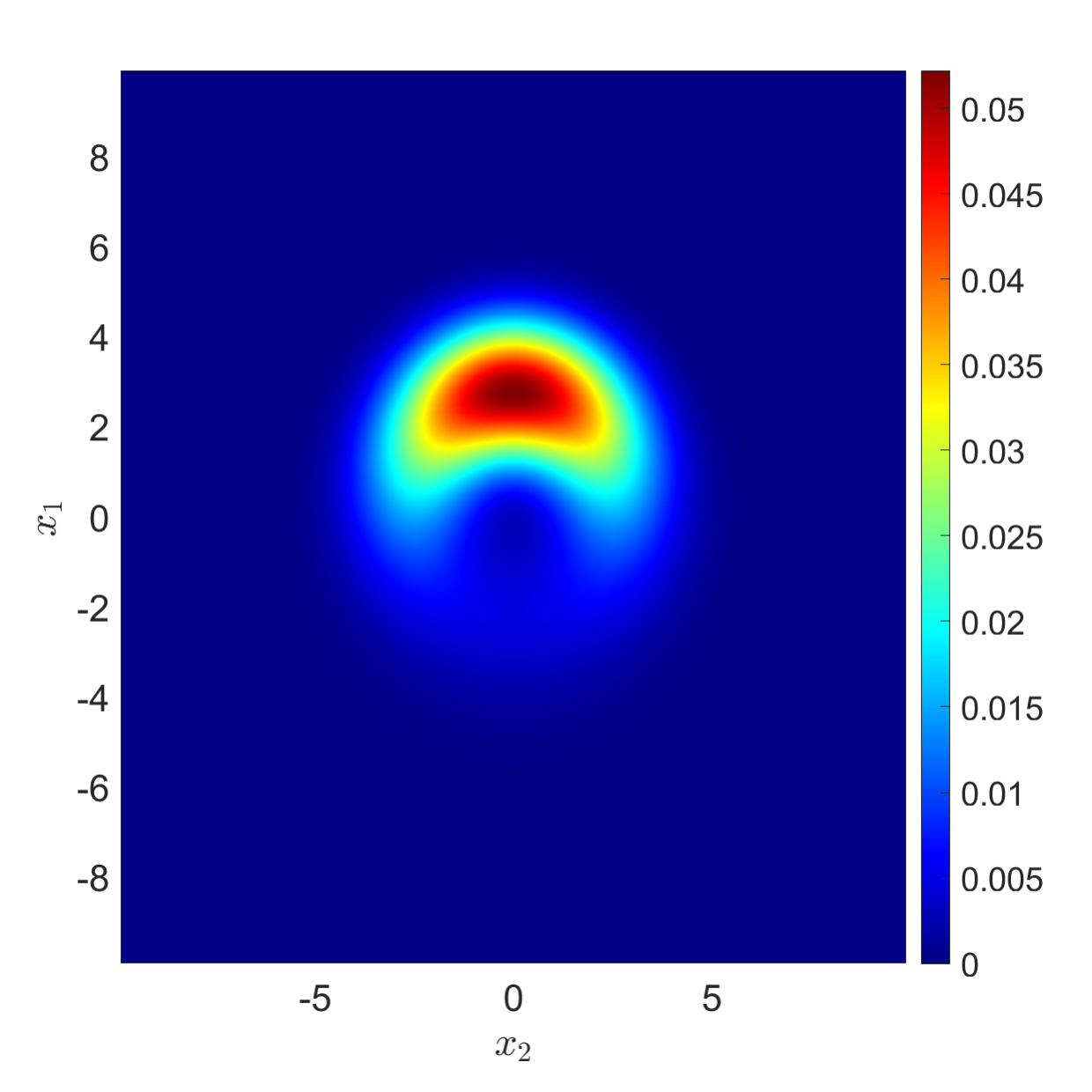}}
	\caption{2D logarithmic potential. The columns show $W_1$, $W_2$ and $X_{12}$ from left to right. The rows correspond to $t=0.5,1,1.5,2$ from top to bottom.}
	\label{fig::log_WX}
\end{figure}

In \cref{fig::log_WX}, $W_1$ and $W_2$ spread out as in
\cref{fig::dirac_w12}, with weaker oscillations near $x=0$ and along the
transport characteristics. 
The low density near the origin and the curved
band of higher density in $X_{12}$ are consistent with the repulsive
force for $V_0=-1$.

\subsection{3D rectangular barrier}
\label{sec:goos-6d}

We extend the experiment in \cref{sec:goos-4d} to the 3D barrier
$\mathcal R_3=[-30,30]^2\times[0,10]$, with the wave packet
incident on the face $x_3=0$. Since the barrier has CP rank one,
\cref{thm:wigner-kernel-cp} yields a real CP representation of
the kernel in \eqref{eq:barrier-kernel} with $R = 4$.

\begin{figure}[h!]
	\centering
	\subfigure[$X_{13}(x_1,x_3,0)$.]
	{\includegraphics[width=0.32\textwidth,height=0.25\textwidth]{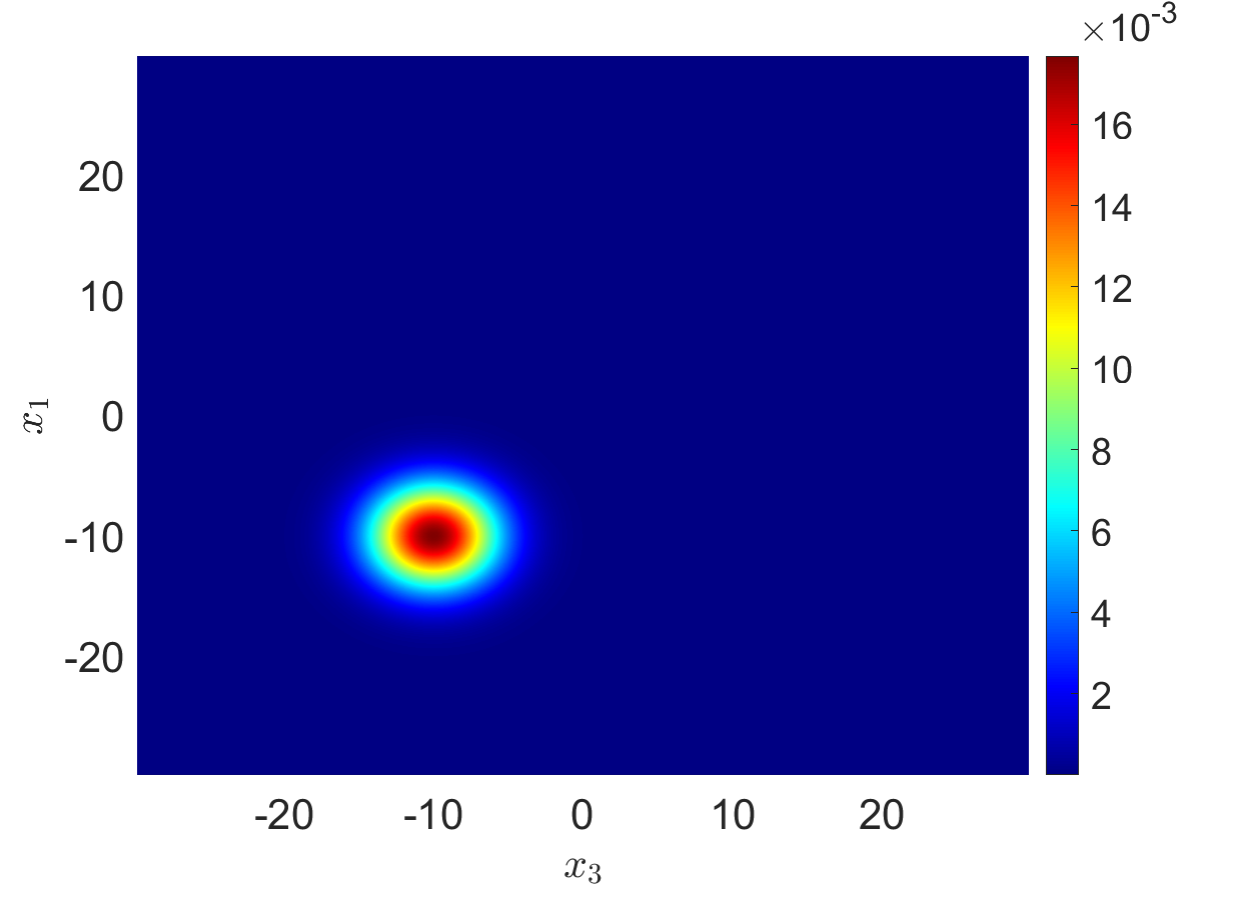}}
	\subfigure[$X_{13}(x_1,x_3,5)$.]
	{\includegraphics[width=0.32\textwidth,height=0.25\textwidth]{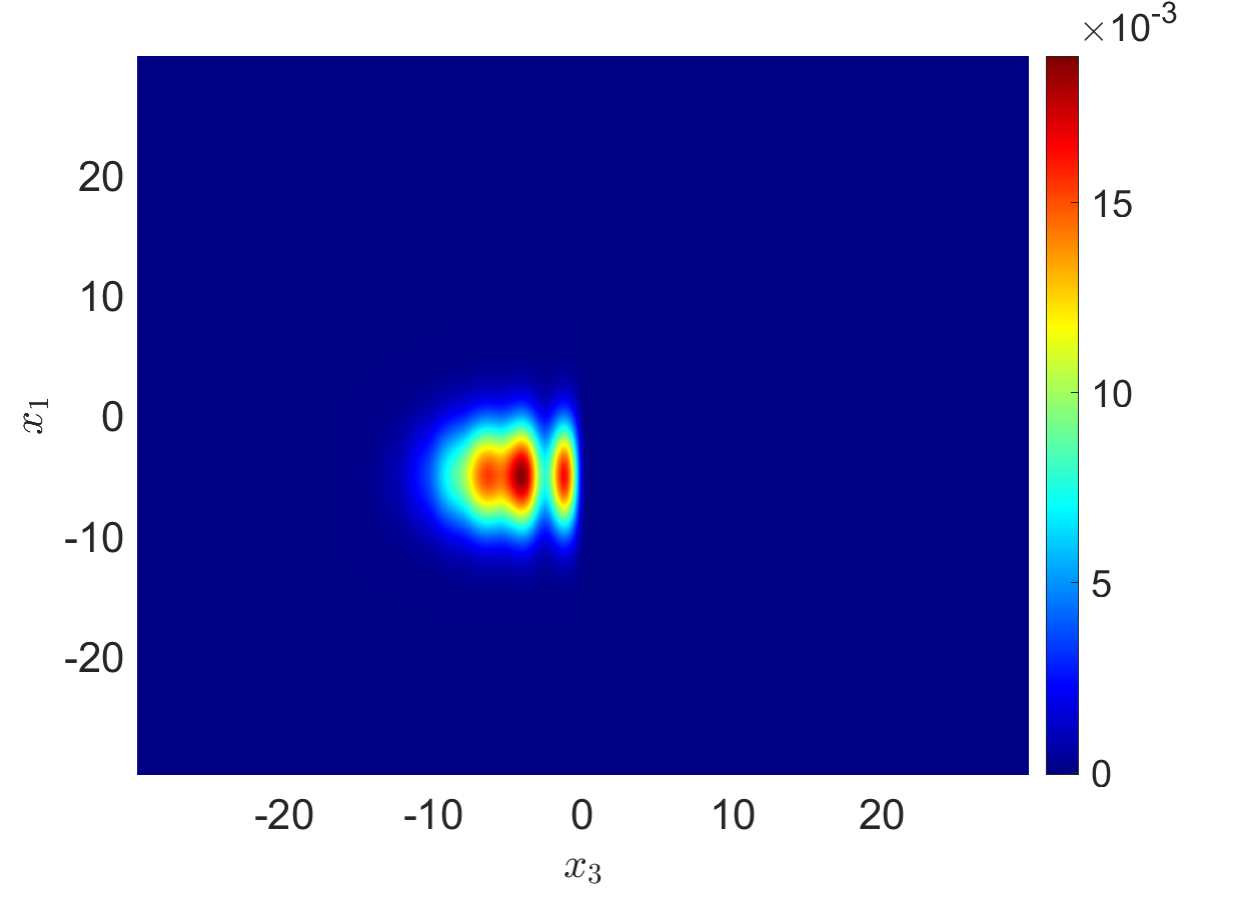}}
	\subfigure[$X_{13}(x_1,x_3,10)$.]
	{\includegraphics[width=0.32\textwidth,height=0.25\textwidth]{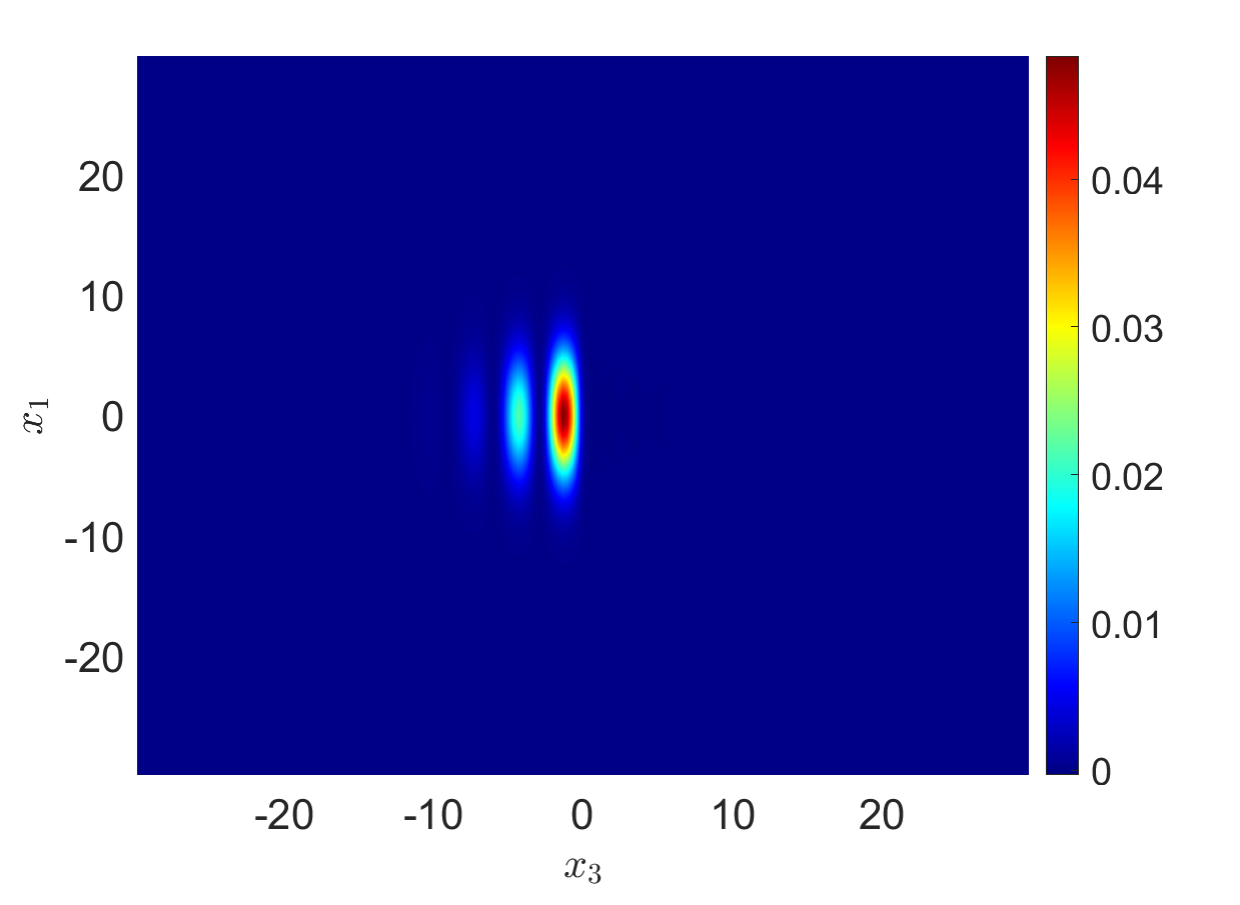}}\\
	\subfigure[$X_{13}(x_1,x_3,15)$.]
	{\includegraphics[width=0.32\textwidth,height=0.25\textwidth]{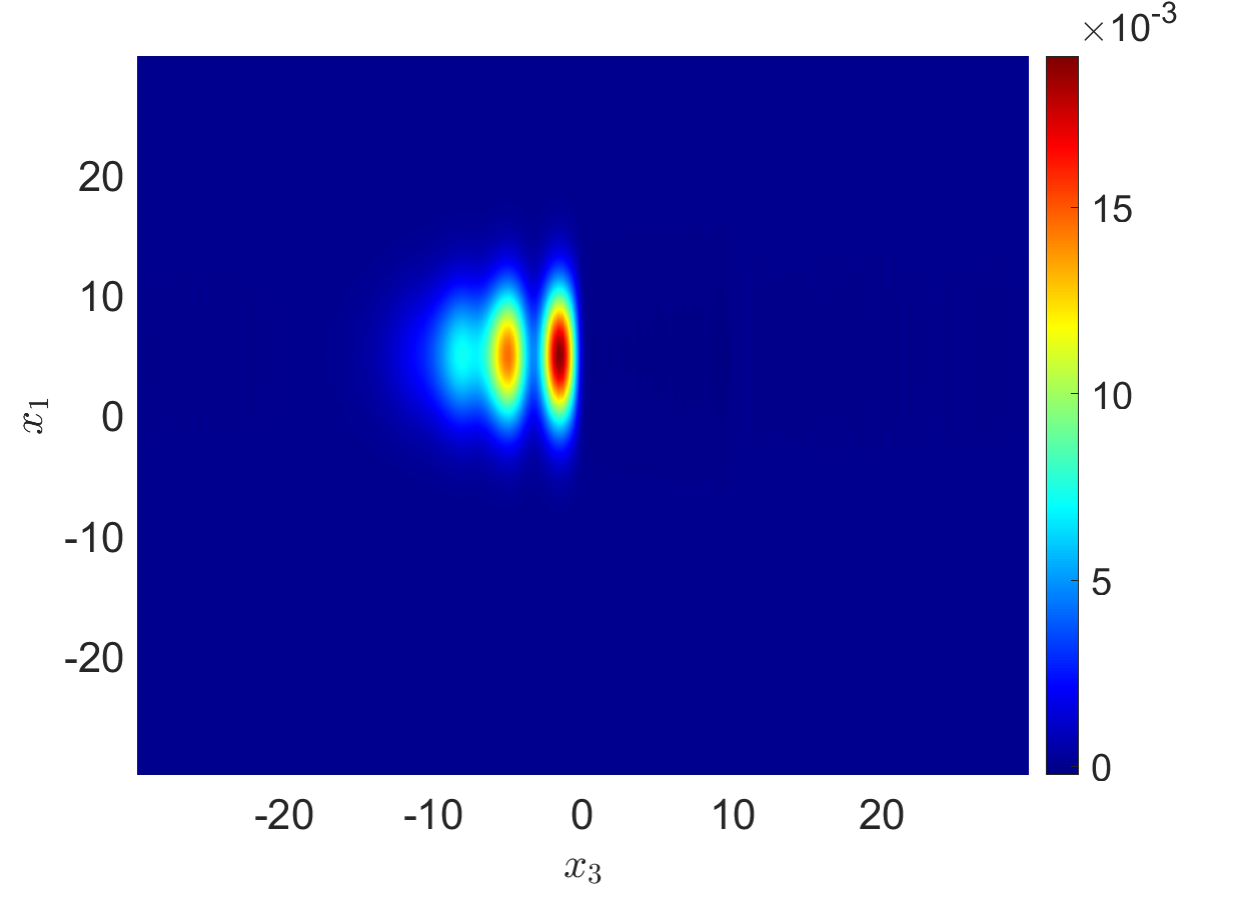}}
	\subfigure[$X_{13}(x_1,x_3,20)$.]
	{\includegraphics[width=0.32\textwidth,height=0.25\textwidth]{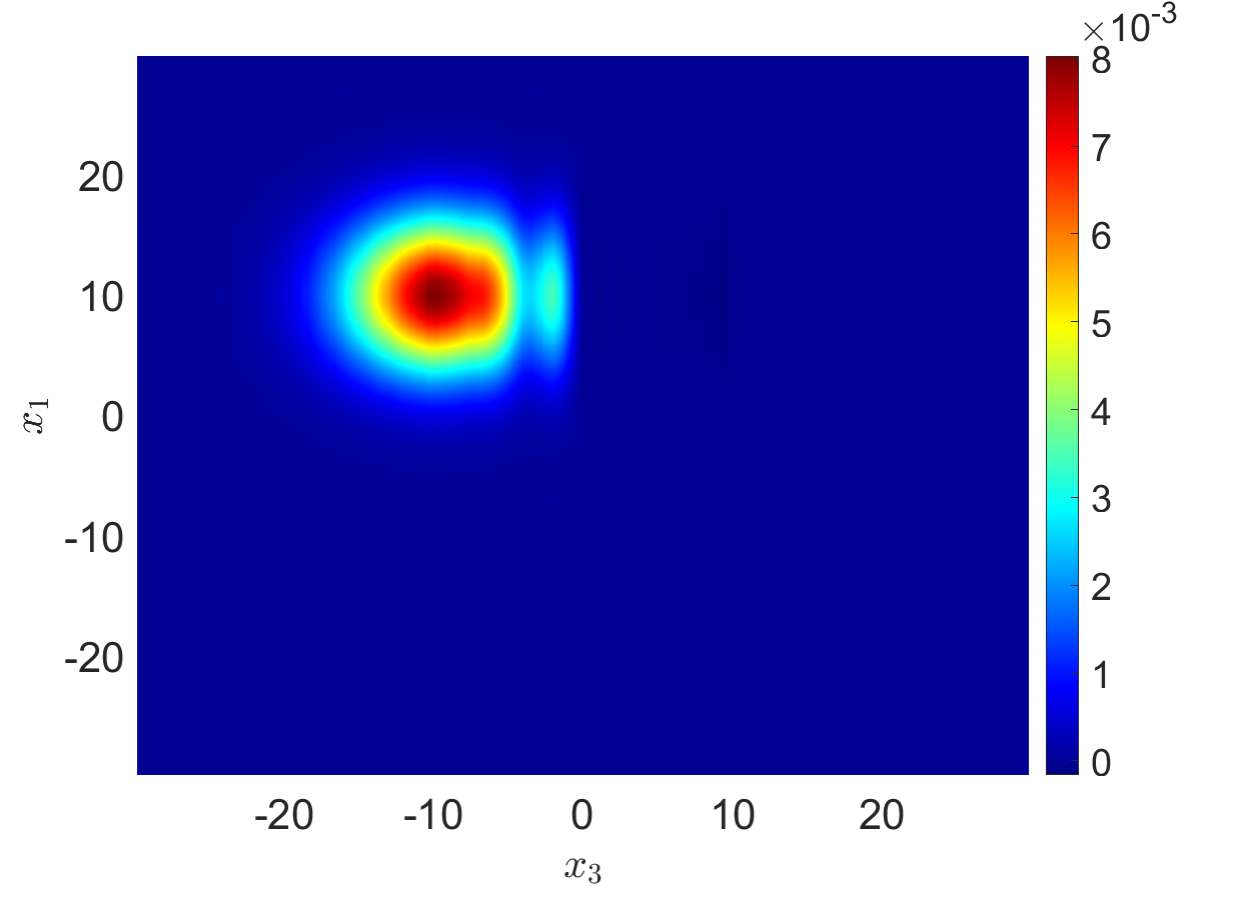}}
	\subfigure[$X_{13}(x_1,x_3,25)$.]
	{\includegraphics[width=0.32\textwidth,height=0.25\textwidth]{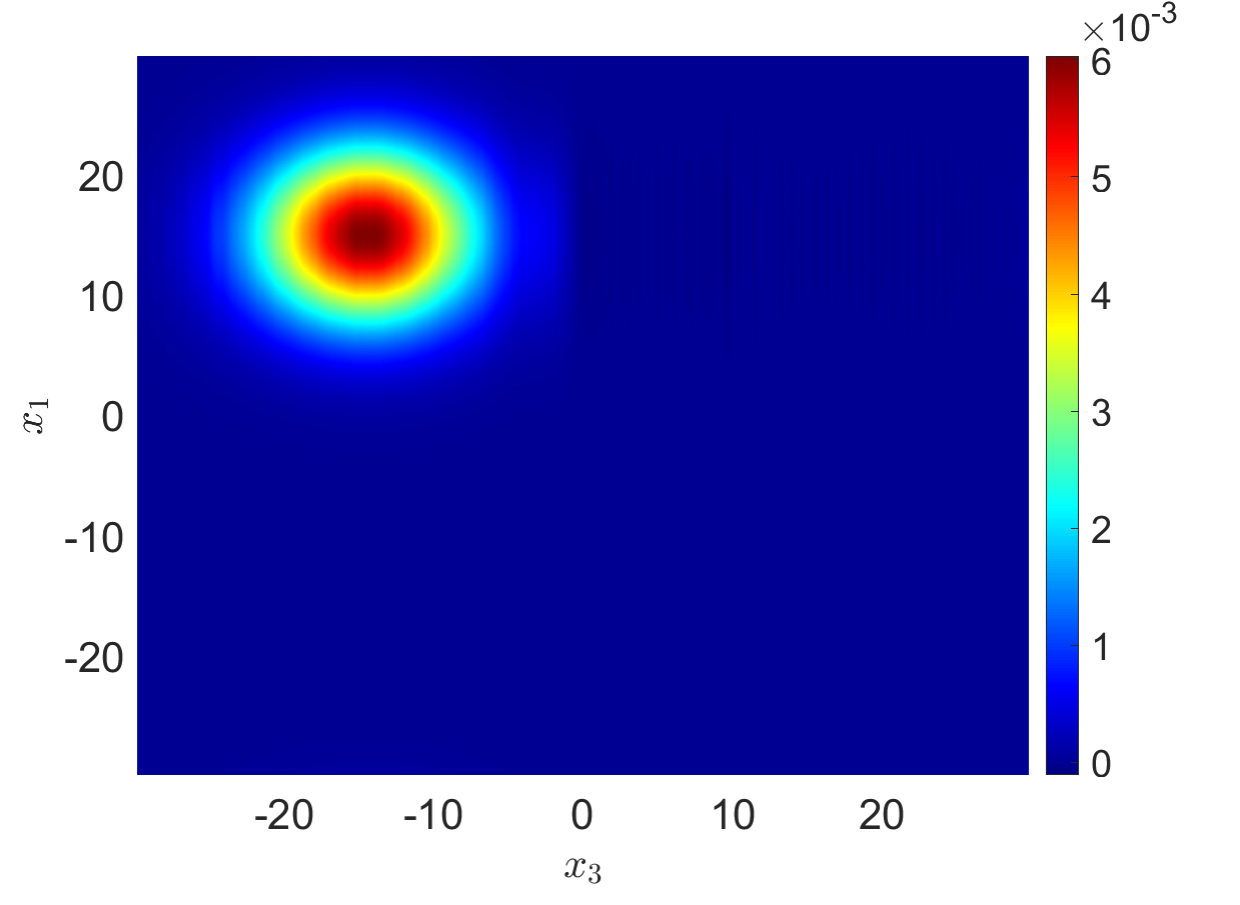}}
	\caption{3D rectangular barrier. Spatial marginal $X_{13}$ from $t=0$ to $t=25$.}
	\label{fig:goos-6d-marginals}
\end{figure}

In \cref{fig:goos-6d-marginals}, the packet approaches the barrier along $x_1=x_3$. 
Around $t=10$, oscillations appear near $x_3=0$ due to interference between the incident and reflected waves.
After reflection, the packet broadens as it moves toward larger $x_1$ and smaller $x_3$. 
By symmetry, $X_{23}$ evolves in the same way as $X_{13}$.

\subsection{3D Coulomb potential}\label{sec:coulomb-example}
As in \cite{xiong2023characteristicspectralmixed}, we consider the attractive Coulomb potential \eqref{Coulomb_pot} generated
by a proton at the origin.
We impose zero inflow to avoid numerical artifacts arising from spatial periodicity.

\begin{figure}[!htbp]
	\centering
	\subfigure[Relative error $|1-r^2S_M(r)|$ on $\lbrack\delta,b\rbrack$ for different values of $M$.\label{fig:coulomb-sog-error}]{\includegraphics[width=0.48\textwidth,height=0.4\textwidth]{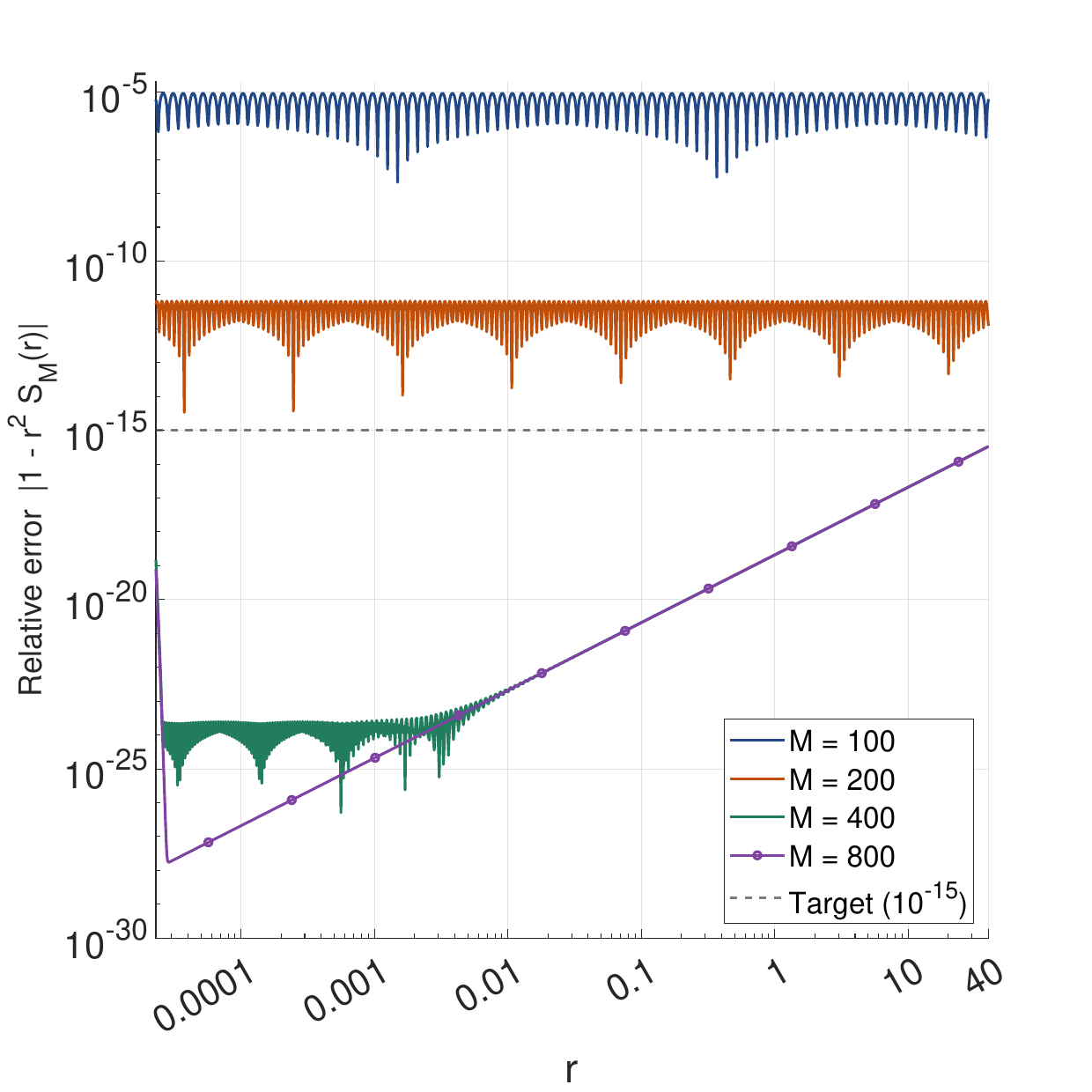}}
	\subfigure[Mean position $\langle x_1\rangle$ and mean momentum $\langle k_1\rangle$ as functions of time.\label{fig:coulomb-means}]{\includegraphics[width=0.48\textwidth,height=0.4\textwidth]{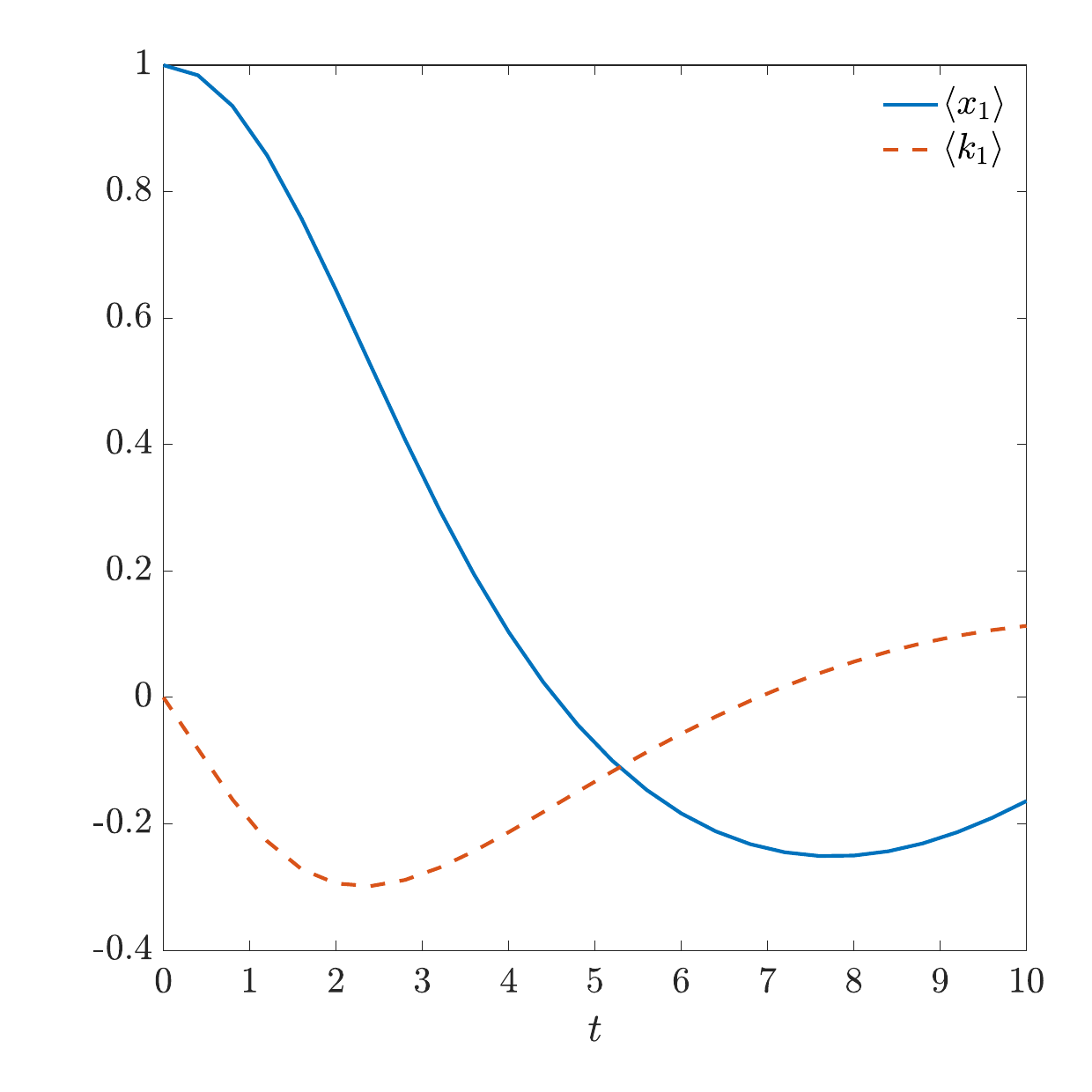}}
	\caption{3D Coulomb potential. SOG approximation of the radial factor and motion of the wave packet along the $x_1$-axis.}
	\label{fig:coulomb-soe-means}
\end{figure}

\begin{figure}[!htbp]
	\centering
	\subfigure[$W_1(x,k,2).$]
	{\includegraphics[width=0.32\textwidth,height=0.25\textwidth]{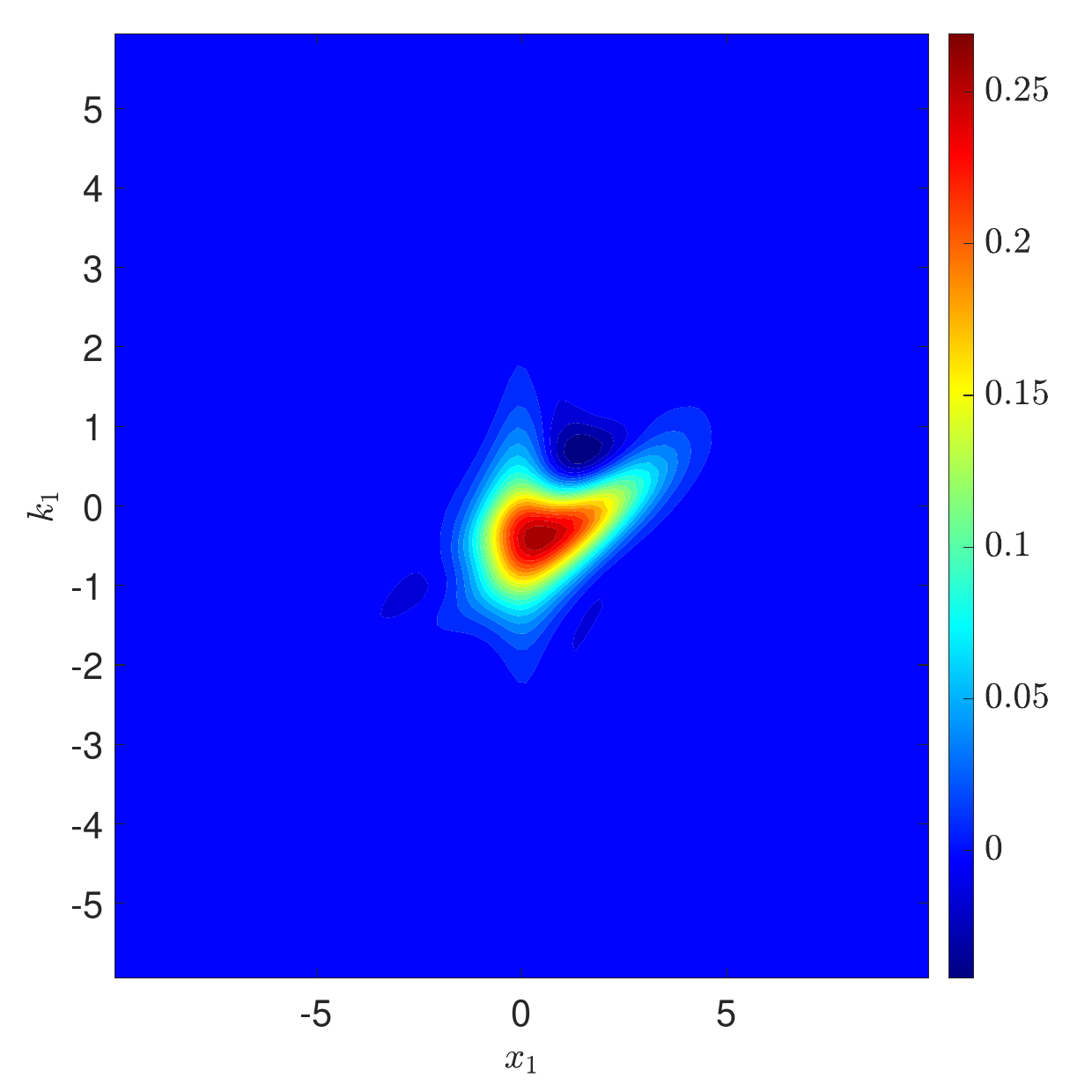}}
	\subfigure[$W_2(x,k,2).$]
	{\includegraphics[width=0.32\textwidth,height=0.25\textwidth]{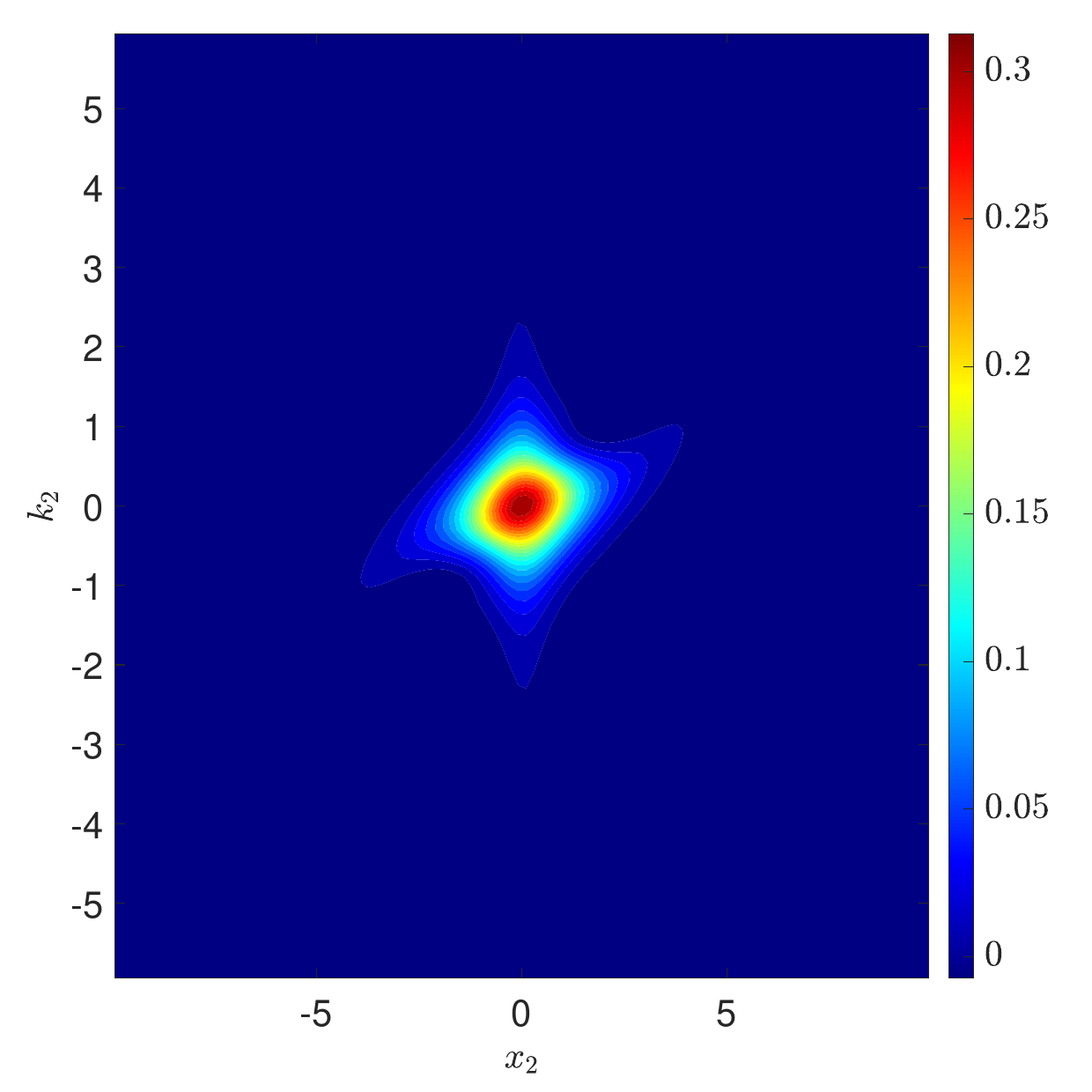}}
	\subfigure[$X_{12}(x_1,x_2,2).$]
	{\includegraphics[width=0.32\textwidth,height=0.25\textwidth]{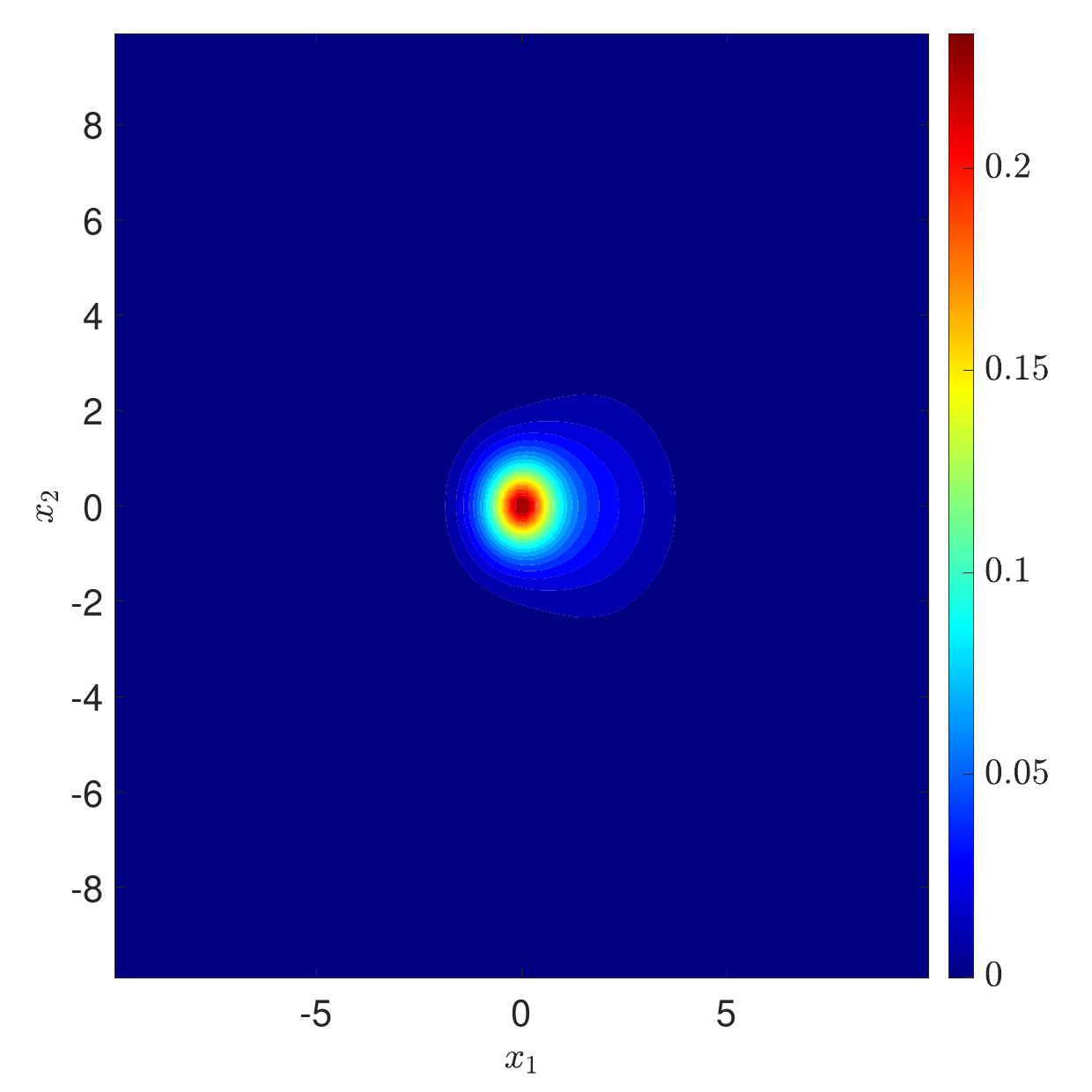}}\\
	\subfigure[$W_1(x,k,4).$]
	{\includegraphics[width=0.32\textwidth,height=0.25\textwidth]{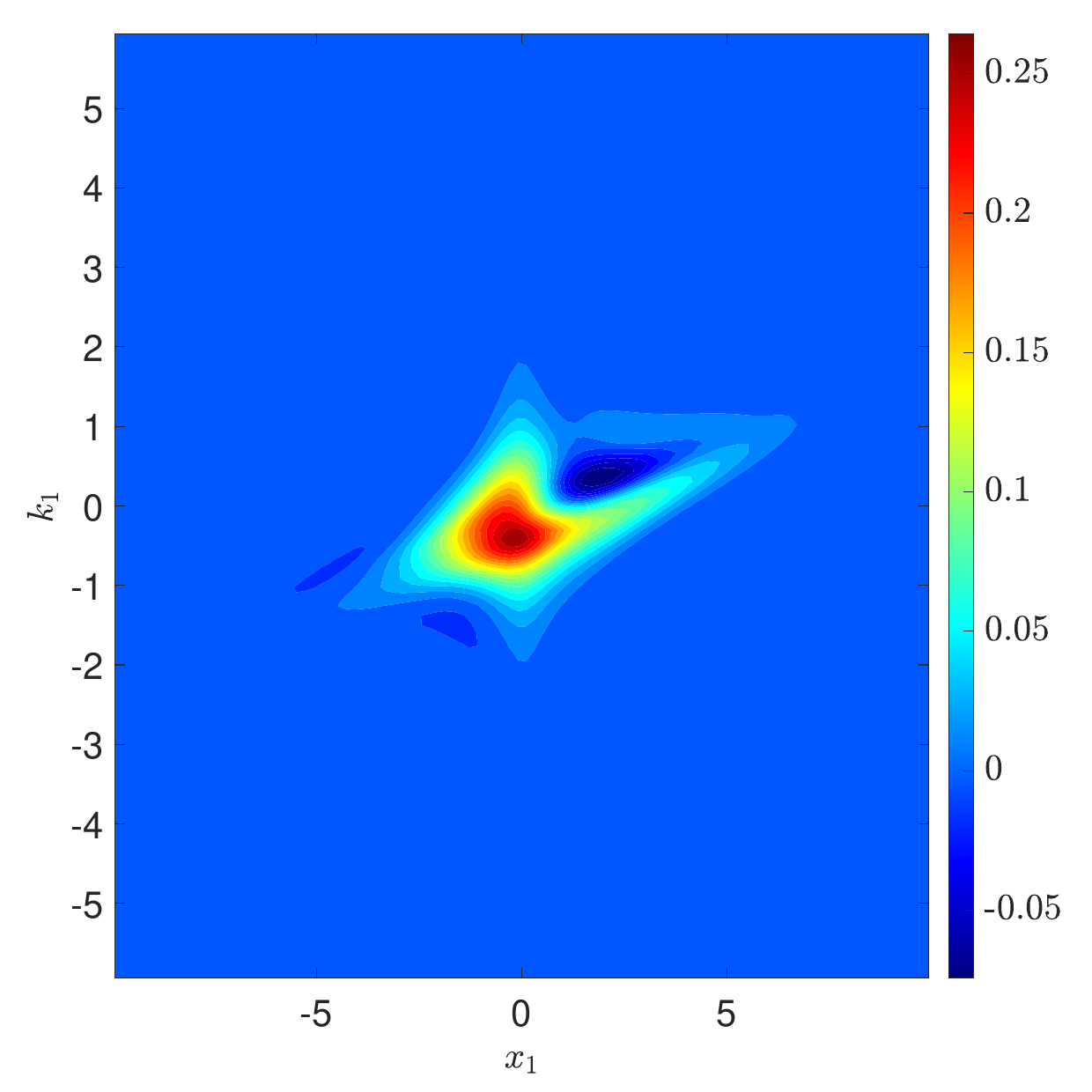}}
	\subfigure[$W_2(x,k,4).$]
	{\includegraphics[width=0.32\textwidth,height=0.25\textwidth]{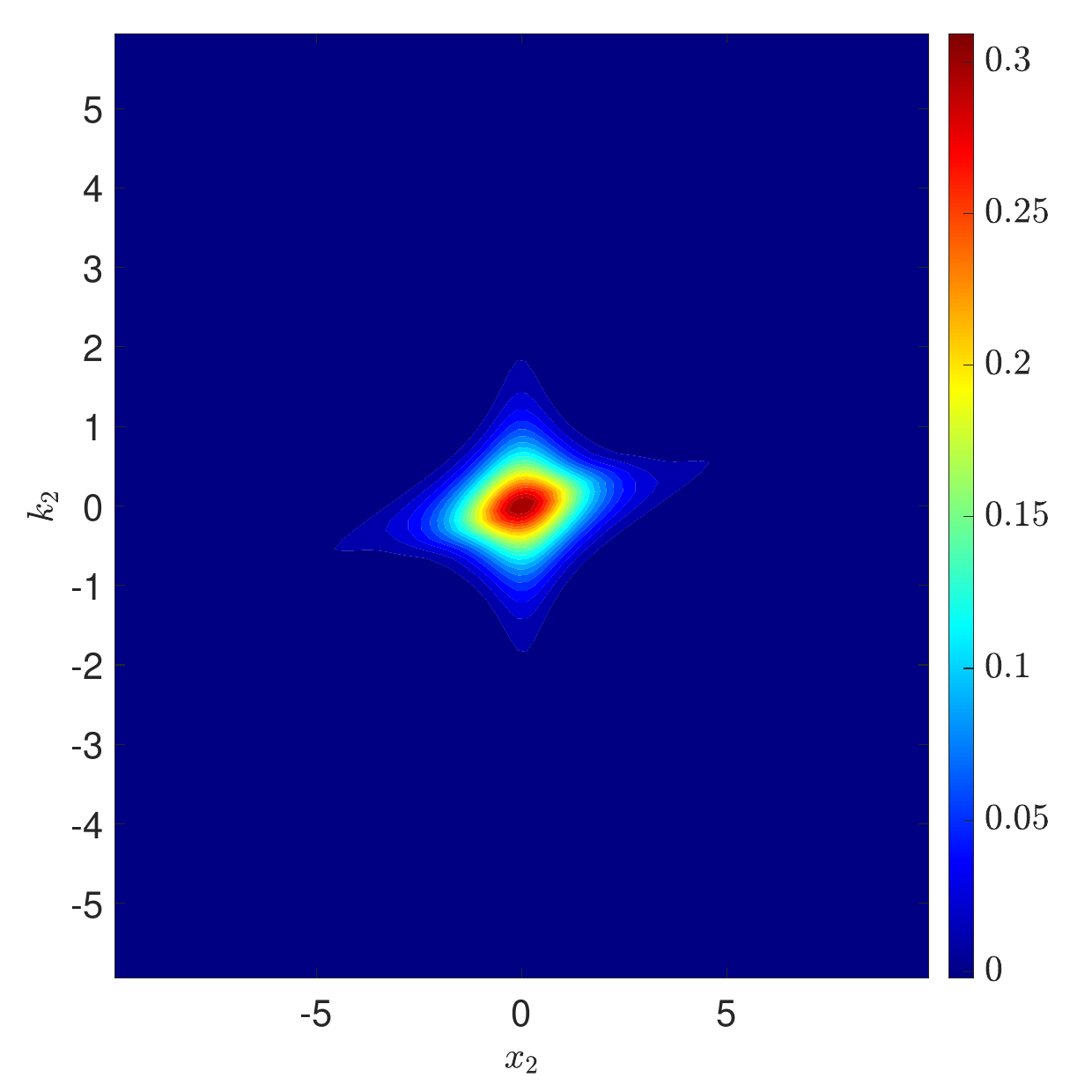}}
	\subfigure[$X_{12}(x_1,x_2,4).$]
	{\includegraphics[width=0.32\textwidth,height=0.25\textwidth]{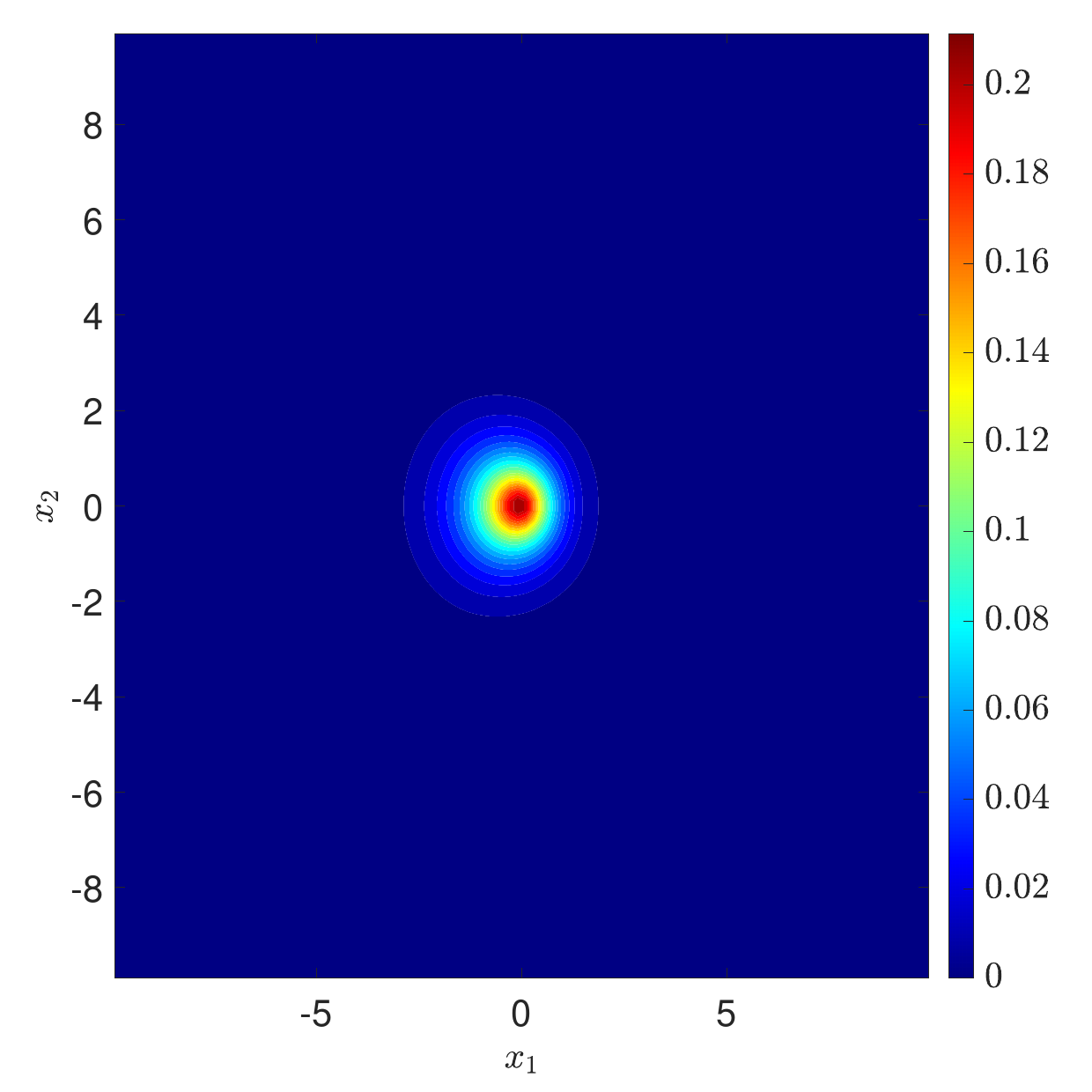}}\\
	\subfigure[$W_1(x,k,6).$]
	{\includegraphics[width=0.32\textwidth,height=0.25\textwidth]{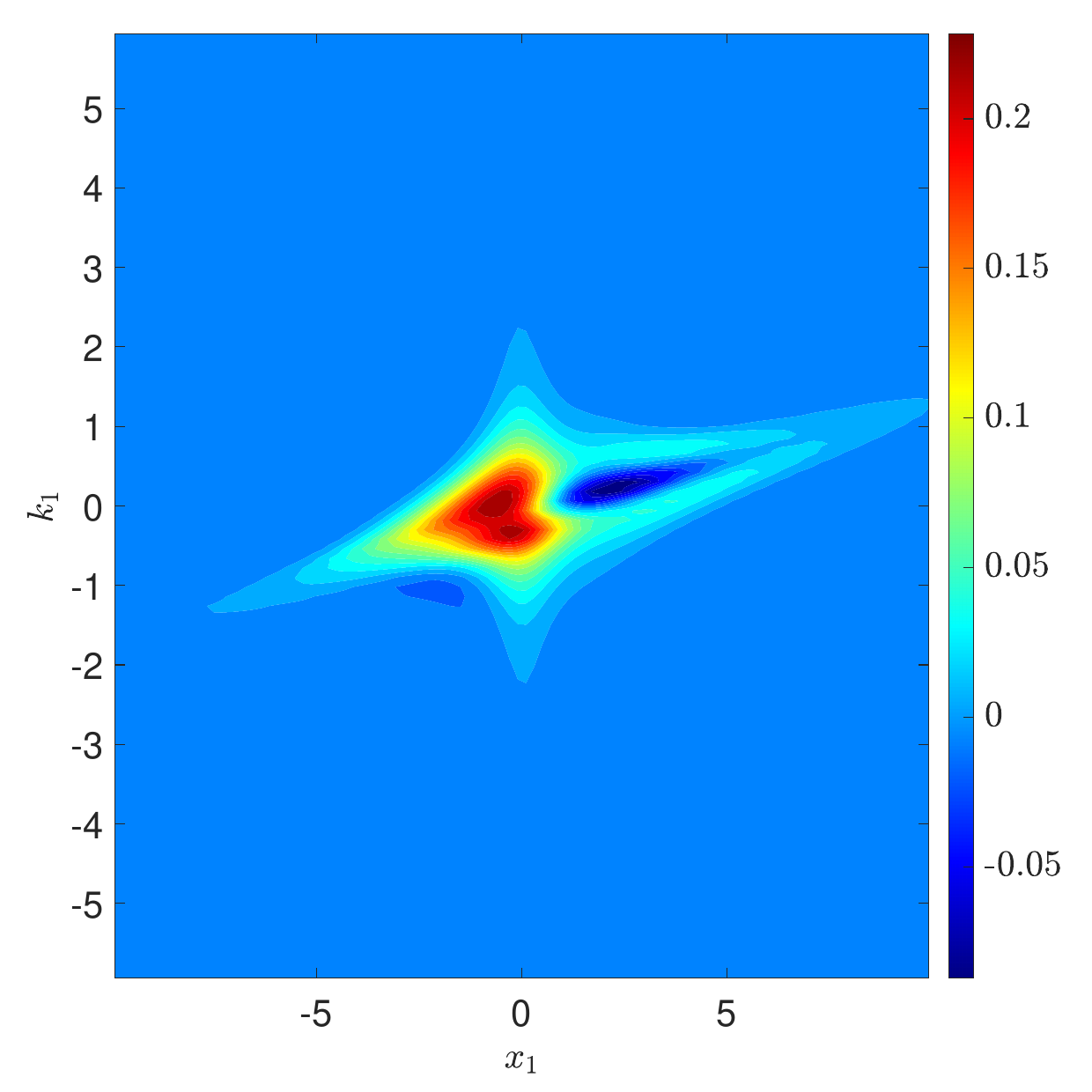}}
	\subfigure[$W_2(x,k,6).$]
	{\includegraphics[width=0.32\textwidth,height=0.25\textwidth]{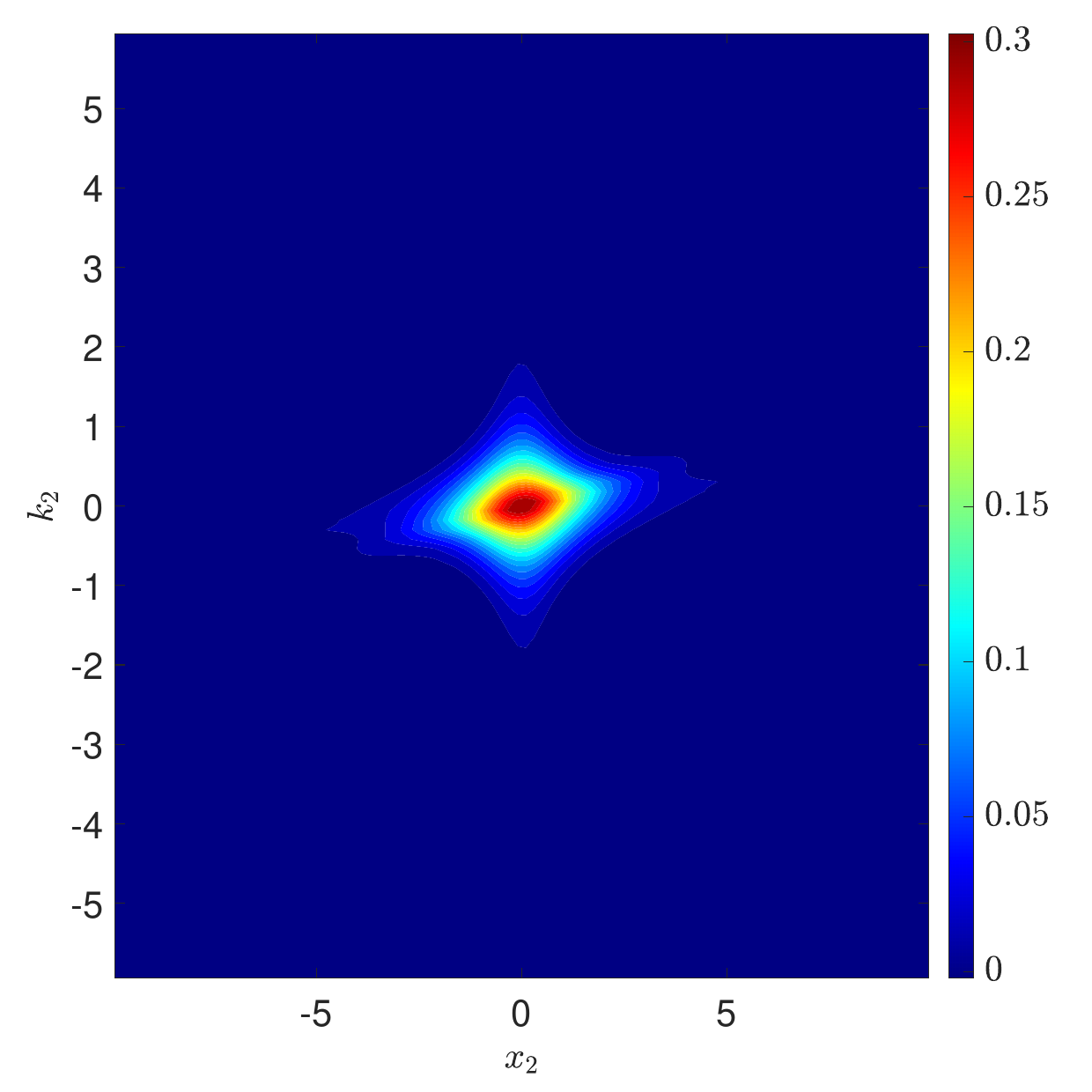}}
	\subfigure[$X_{12}(x_1,x_2,6).$]
	{\includegraphics[width=0.32\textwidth,height=0.25\textwidth]{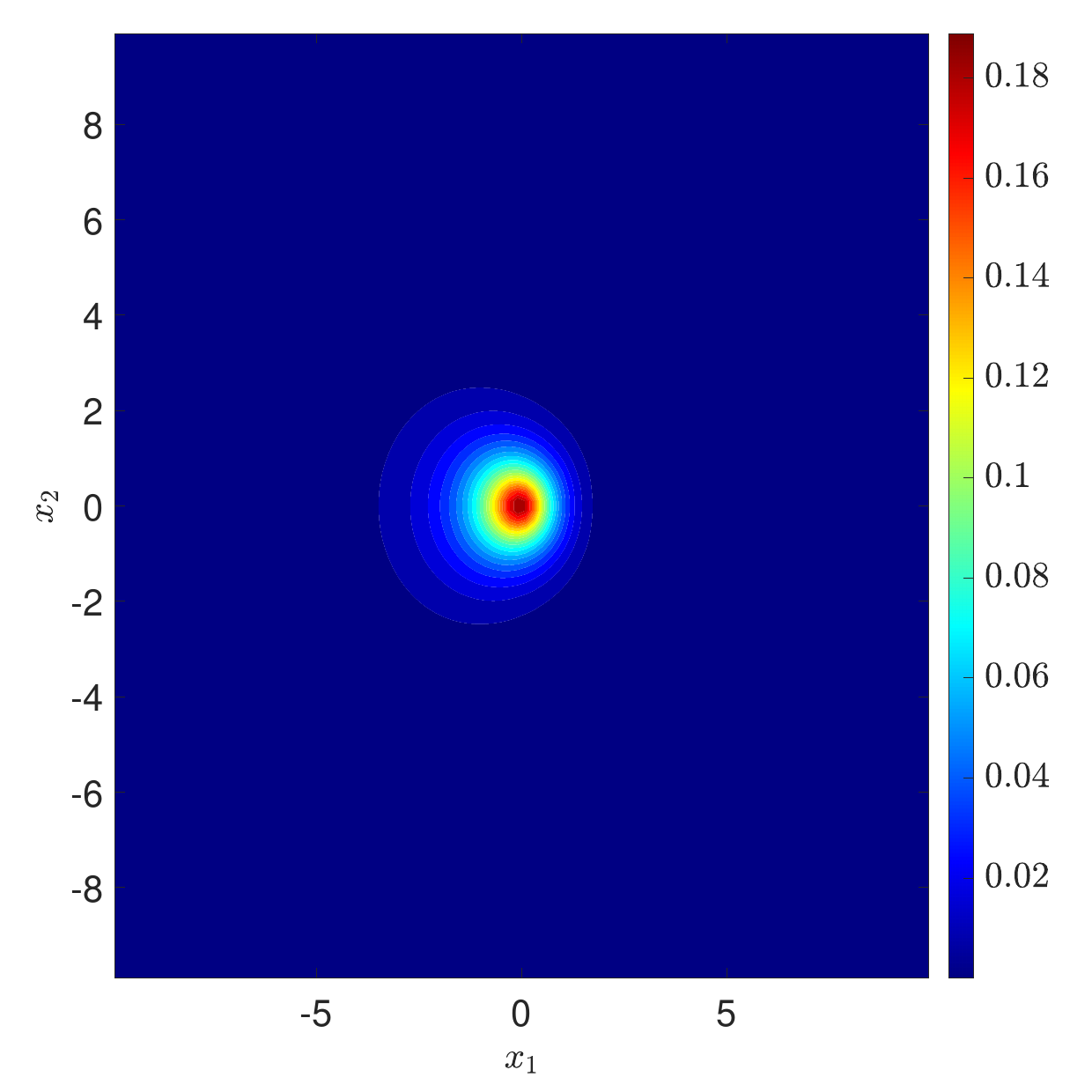}}\\
	\subfigure[$W_1(x,k,8).$]
	{\includegraphics[width=0.32\textwidth,height=0.25\textwidth]{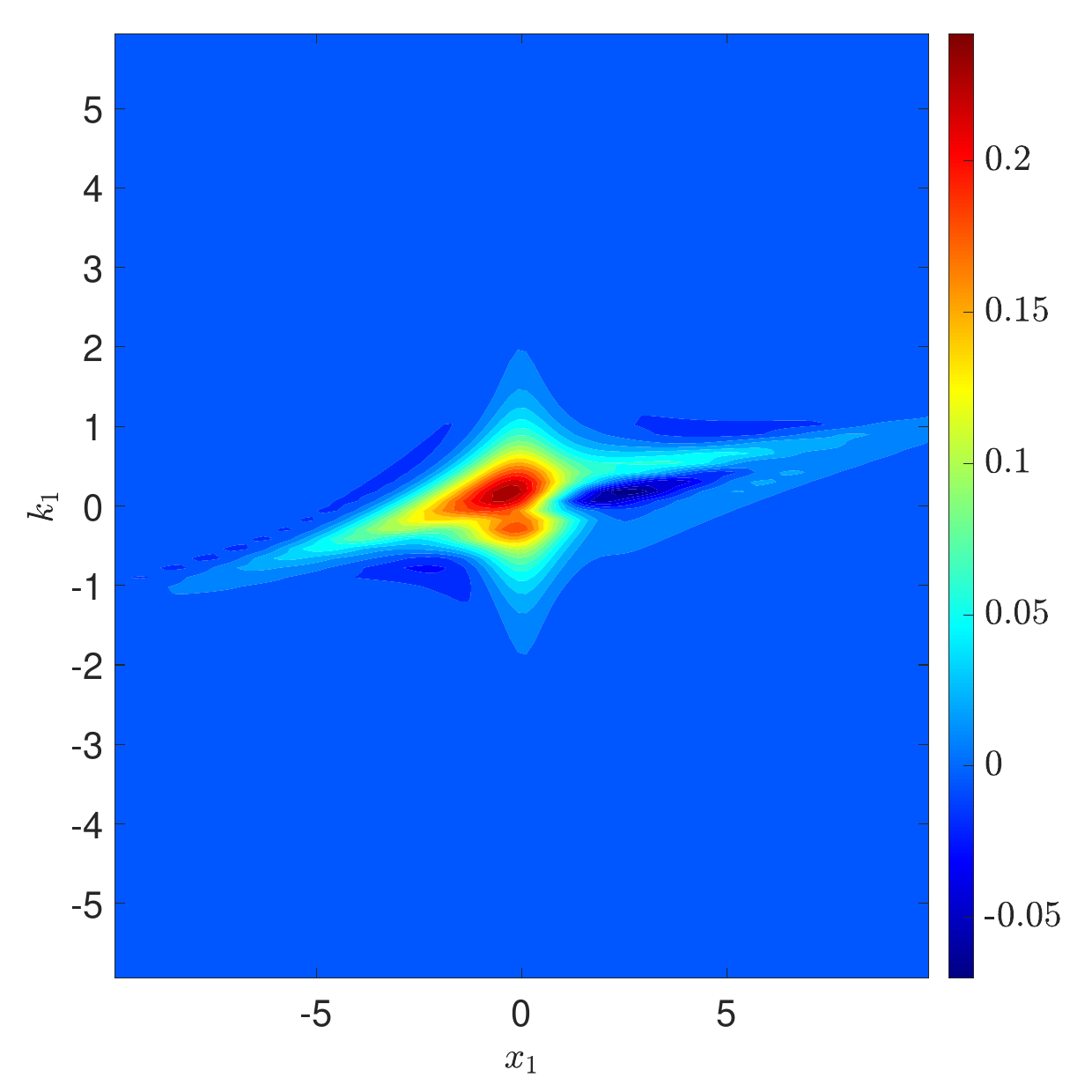}}
	\subfigure[$W_2(x,k,8).$]
	{\includegraphics[width=0.32\textwidth,height=0.25\textwidth]{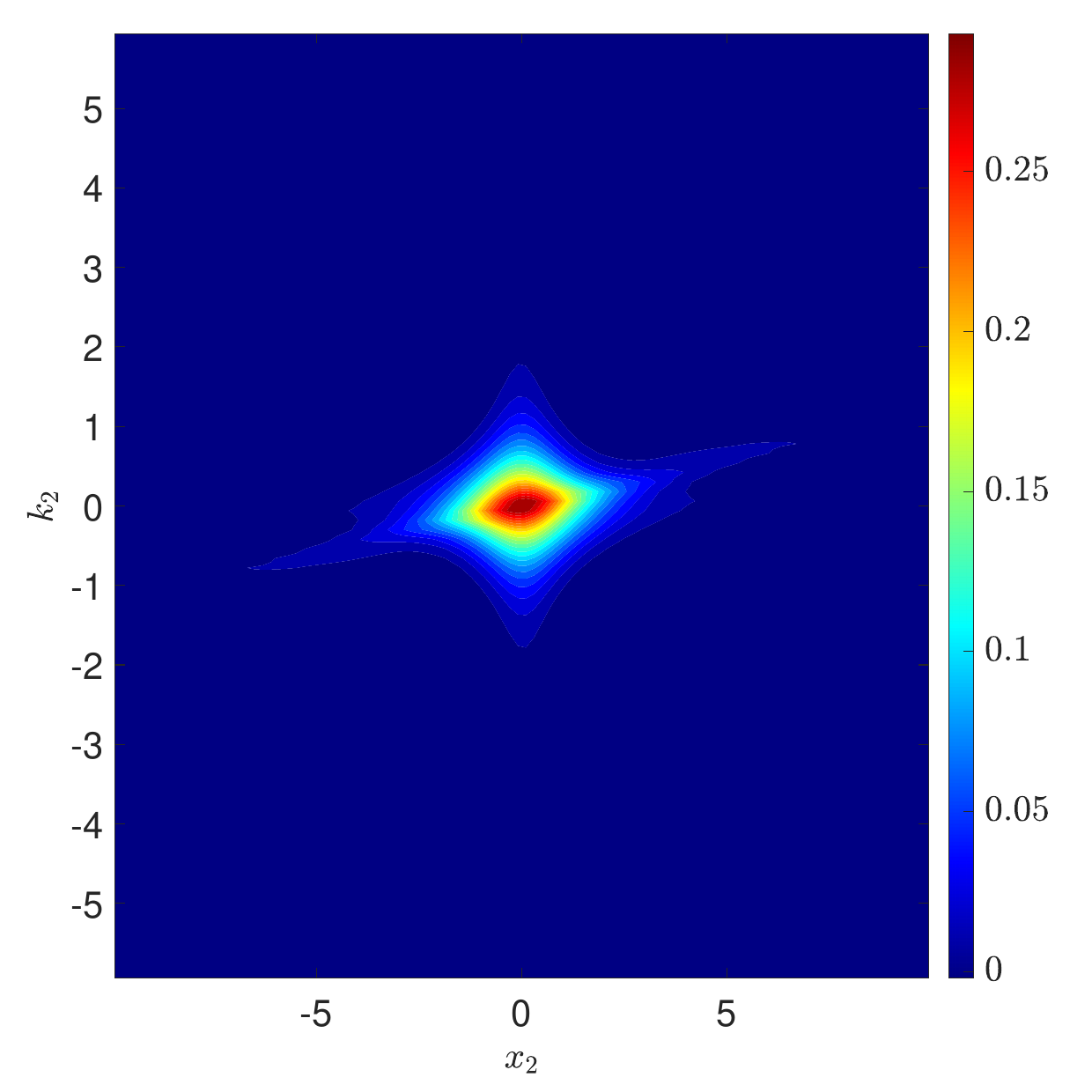}}
	\subfigure[$X_{12}(x_1,x_2,8).$]
	{\includegraphics[width=0.32\textwidth,height=0.25\textwidth]{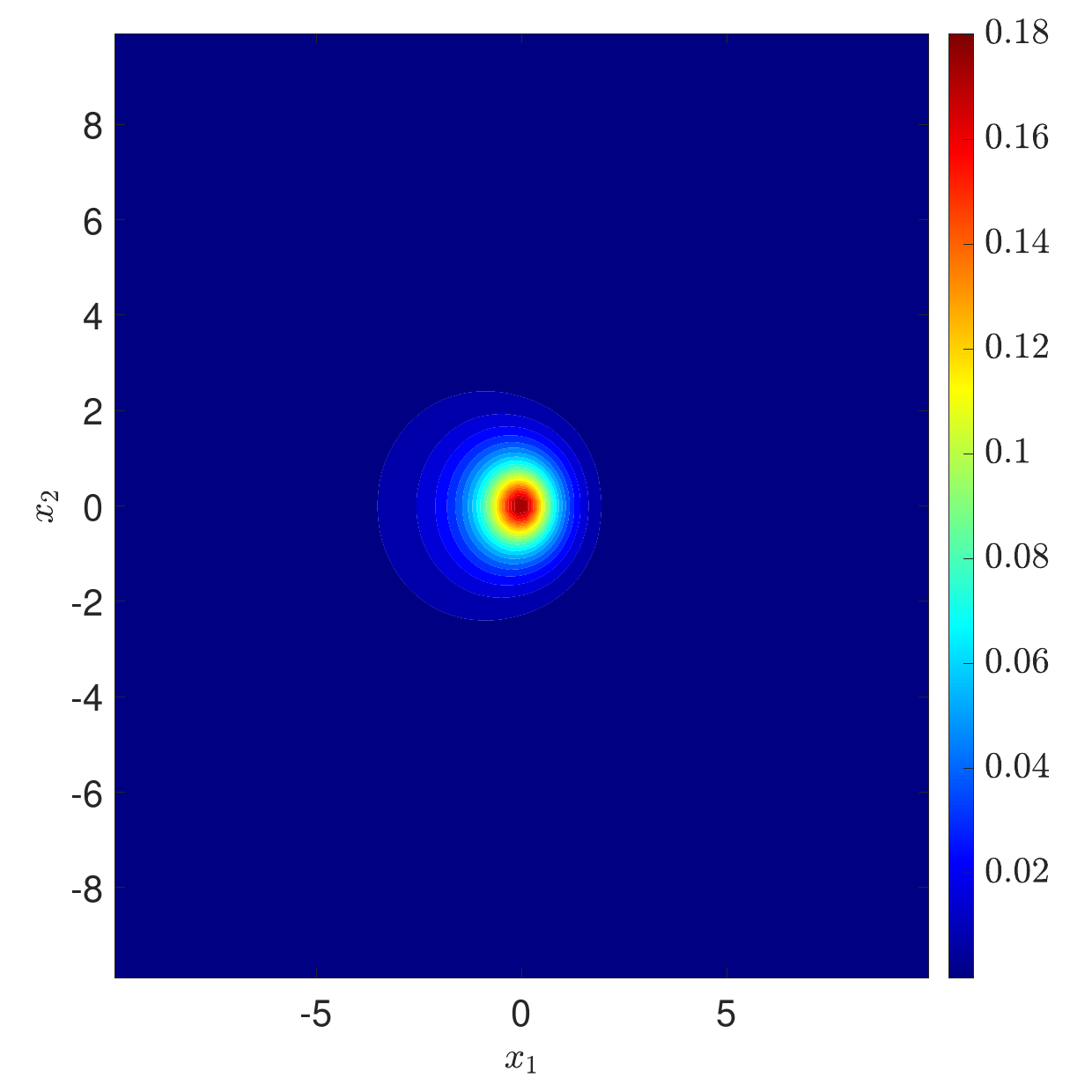}}
	\caption{3D Coulomb potential. The columns show $W_1$, $W_2$ and $X_{12}$ from left to right. The rows correspond to $t=2,4,6,8$ from top to bottom.}
	\label{fig::Coulomb_WX}
\end{figure}

We use the empirical estimates and absolute tolerance of
\cref{sec:log-example}. For $[\delta,b]=[2.3\times10^{-5},40]$,
$\varepsilon=10^{-15}$, $M_x=10\sqrt{3}$ and $M_k=6\sqrt{3}$,
\eqref{eq:3d-soe-convolution-error} gives an estimated bound of
$5.19\times10^{-11}$ on $|E|$, or $1.05\times10^{-11}$ on $|C_3E|$ since
$C_3=-2/\pi^2$.
As shown in \cref{fig:coulomb-sog-error}, the SOG approximation with $M=400$ satisfies the prescribed relative error tolerance
at all sampled points in $[\delta,b]$.
Further compression of $J$ via \eqref{eq:coulomb-radial-fit} with $\widetilde M=38$ yields a maximum entrywise relative
error of $5.73\times10^{-15}$.
We use 38 complex conjugate pairs of CP terms for $V_w$.
As the packet approaches the proton, $X_{12}$ peaks near the origin and
$W_1$ spreads in $k_1$, consistent with the uncertainty principle
(\cref{fig::Coulomb_WX}). The contours of $W_1$ stretch along a tilted
band, and a negative lobe appears beside the positive peak. 
$W_2$ is symmetric about the origin and exhibits only small negative values. 
The symmetry between the second and third coordinate directions implies that $W_3$ evolves in the same way as $W_2$.

In \cref{fig:coulomb-means}, the packet center approaches the proton and
crosses the origin with negative mean momentum. As the mean momentum
changes sign, the center turns back toward the proton. The smaller
excursion on the far side of the origin is consistent with the anharmonic
motion observed in \cite{xiong2023characteristicspectralmixed}.

\section{Conclusion and discussion}
\label{sec::Conclusion and discussion}
In this work, we develop a DLRA method for the Wigner equation with low-regularity potentials by separating the Wigner kernel
across the Fourier conjugate pairs $z_\ell$.
Under suitable integrability assumptions, we bound the real CP and TT ranks of the kernel in terms of the corresponding ranks of the potential. 
These bounds are independent of the computational domain and grid resolution.
The resulting representation reduces the evaluation of $\Theta_V[f]$ to 1D convolutions on the TT cores of $f$.
For the 2D logarithmic and 3D Coulomb potentials, we use a sum of Gaussians to approximate the singular radial factor and derive bounds on the convolution error that guide the choice of approximation parameters.
Numerical experiments in 4D phase space show that the proposed method closely matches the full-grid results for the reduced
Wigner functions while substantially reducing storage requirements and computational time per step.
In 6D phase space, we simulate wave packet reflection at a rectangular barrier on a $200^6$ grid and Coulomb dynamics on a $100^6$ grid.
These results provide benchmarks for other Wigner solvers,
including particle methods \cite{kosina2003monte,muscato2016stochastic,shao2019branching}.

In the present work, the TT ranks of $f$ remain fixed during
time integration. Allowing them to vary with the solution may
further improve computational efficiency. The rank-adaptive
strategy proposed in \cite{ceruti2023rankadaptivetree}
offers a possible approach. Another direction is the
self-consistent Wigner-Poisson system \cite{chen2022higherorder},
which requires an efficient update of the separated representation
of $V_w$ as the potential evolves.
Finally, we plan to explore Hermite spectral methods on unbounded domains \cite{chou2023adaptive}.
Expanding each TT core $F_\ell$ in Hermite functions of $k_\ell$ on $\mathbb R$ would allow us to evolve the spectral coefficients
directly, without truncating the wave vector domain or introducing a fixed $\bk$-grid.

\bibliographystyle{siamplain}
\bibliography{references}

\begin{thebibliography}{10}

\bibitem{beylkin2005Approximation}
{\sc G.~Beylkin and L.~Monz{\'o}n}, {\em On approximation of functions by
  exponential sums}, Applied and Computational Harmonic Analysis, 19 (2005),
  pp.~17--48.

\bibitem{ceruti2023rankadaptivetree}
{\sc G.~Ceruti, C.~Lubich, and D.~Sulz}, {\em Rank-adaptive time integration of
  tree tensor networks}, SIAM Journal on Numerical Analysis, 61 (2023),
  pp.~194--222, \url{https://doi.org/10.1137/22M1473790}.

\bibitem{chen2006novel}
{\sc X.~Chen, C.-F. Li, and Y.~Ban}, {\em Novel displacement in transmission
  through a two-dimensional semiconductor barrier}, Physics Letters A, 354
  (2006), pp.~161--165.

\bibitem{chen2022higherorder}
{\sc Z.~Chen, H.~Jiang, and S.~Shao}, {\em A higher-order accurate operator
  splitting spectral method for the {{Wigner}}--{{Poisson}} system}, Journal of
  Computational Electronics, 21 (2022), pp.~756--770.

\bibitem{chou2023adaptive}
{\sc T.~Chou, S.~Shao, and M.~Xia}, {\em Adaptive {Hermite} spectral methods in
  unbounded domains}, Applied Numerical Mathematics, 183 (2023), pp.~201--220.

\bibitem{eckart1936approximation}
{\sc C.~Eckart and G.~Young}, {\em The approximation of one matrix by another
  of lower rank}, Psychometrika, 1 (1936), pp.~211--218.

\bibitem{frensley1987wignerfunction}
{\sc W.~R. Frensley}, {\em Wigner-function model of a resonant-tunneling
  semiconductor device}, Physical Review B, 36 (1987), pp.~1570--1580.

\bibitem{hitchcock1927expression}
{\sc F.~L. Hitchcock}, {\em The expression of a tensor or a polyadic as a sum
  of products}, Journal of Mathematics and Physics, 6 (1927), pp.~164--189.

\bibitem{jacoboni2004wignerfunction}
{\sc C.~Jacoboni and P.~Bordone}, {\em The {{Wigner-function}} approach to
  non-equilibrium electron transport}, Reports on Progress in Physics, 67
  (2004), p.~1033.

\bibitem{jacoboni2001quantum}
{\sc C.~Jacoboni, R.~Brunetti, P.~Bordone, and A.~Bertoni}, {\em Quantum
  transport and its simulation with the {{Wigner-function}} approach},
  International Journal of High Speed Electronics and Systems, 11 (2001),
  pp.~387--423.

\bibitem{koch2007dynamical}
{\sc O.~Koch and C.~Lubich}, {\em Dynamical low-rank approximation}, SIAM
  Journal on Matrix Analysis and Applications, 29 (2007), pp.~434--454.

\bibitem{kolda2009tensor}
{\sc T.~G. Kolda and B.~W. Bader}, {\em Tensor decompositions and
  applications}, SIAM Review, 51 (2009), pp.~455--500.

\bibitem{kosina2003monte}
{\sc H.~Kosina, M.~Nedjalkov, and S.~Selberherr}, {\em A {{Monte Carlo}} method
  seamlessly linking quantum and classical transport calculations}, Journal of
  Computational Electronics, 2 (2003), pp.~147--151.

\bibitem{lubich2014projectorsplitting}
{\sc C.~Lubich and I.~V. Oseledets}, {\em A projector-splitting integrator for
  dynamical low-rank approximation}, BIT Numerical Mathematics, 54 (2014),
  pp.~171--188.

\bibitem{lubich2015time}
{\sc C.~Lubich, I.~V. Oseledets, and B.~Vandereycken}, {\em Time integration of
  tensor trains}, SIAM Journal on Numerical Analysis, 53 (2015), pp.~917--941.

\bibitem{majari2023Electronic}
{\sc P.~Majari and G.~G. Naumis}, {\em Electronic {{Goos-H\"anchen}} shifts in
  phosphorene}, Physica B: Condensed Matter, 668 (2023), p.~415238.

\bibitem{muscato2016stochastic}
{\sc O.~Muscato and W.~Wagner}, {\em A class of stochastic algorithms for the
  {Wigner} equation}, SIAM Journal on Scientific Computing, 38 (2016),
  pp.~A1483--A1507, \url{https://doi.org/10.1137/16M105798X}.

\bibitem{oseledets2011tensortrain}
{\sc I.~V. Oseledets}, {\em Tensor-train decomposition}, SIAM Journal on
  Scientific Computing, 33 (2011), pp.~2295--2317.

\bibitem{schleich2015quantum}
{\sc W.~P. Schleich}, {\em Quantum Optics in Phase Space}, John Wiley \& Sons,
  2015.

\bibitem{schmidt1907zur}
{\sc E.~Schmidt}, {\em {Zur Theorie der linearen und nichtlinearen
  Integralgleichungen. I. Teil: Entwicklung willk{\"u}rlicher Funktionen nach
  Systemen vorgeschriebener}}, Mathematische Annalen, 63 (1907), pp.~433--476,
  \url{https://doi.org/10.1007/BF01449770}.

\bibitem{shao2011adaptive}
{\sc S.~Shao, T.~Lu, and W.~Cai}, {\em Adaptive conservative cell average
  spectral element methods for transient {{Wigner}} equation in quantum
  transport}, Communications in Computational Physics, 9 (2011), pp.~711--739.

\bibitem{shao2026dynamical}
{\sc S.~Shao and Y.~Shao}, {\em Dynamical low-rank methods for the {Wigner}
  equation {I}: separable difference potential}, arXiv preprint
  arXiv:2606.24190,  (2026).

\bibitem{shao2023nonlocalization}
{\sc S.~Shao and L.~Su}, {\em Nonlocalization of singular potentials in quantum
  dynamics}, Journal of Computational Electronics, 22 (2023), pp.~930--945.

\bibitem{shao2026adaptive}
{\sc S.~Shao, L.~Su, and J.~Xiao}, {\em An adaptive {Hermite} approximation to
  the {Wigner} function in momentum space}, submitted,  (2026).

\bibitem{shao2019branching}
{\sc S.~Shao and Y.~Xiong}, {\em A branching random walk method for many-body
  {{Wigner}} quantum dynamics}, Numerical Mathematics: Theory, Methods and
  Applications, 12 (2019), pp.~21--71.

\bibitem{su2025nonlocalized}
{\sc L.~Su}, {\em Nonlocalized Modeling and High-precision {Wigner} Functions},
  PhD thesis, Peking University, 2025.
\newblock In Chinese.

\bibitem{wigner1932quantum}
{\sc E.~Wigner}, {\em On the quantum correction for thermodynamic equilibrium},
  Physical Review, 40 (1932), pp.~749--759.

\bibitem{xiong2023characteristicspectralmixed}
{\sc Y.~Xiong, Y.~Zhang, and S.~Shao}, {\em A characteristic-spectral-mixed
  scheme for six-dimensional {{Wigner}}--{{Coulomb}} dynamics}, SIAM Journal on
  Scientific Computing, 45 (2023), pp.~B906--B931.

\end{thebibliography}

\appendix 
\section{Local evolution equations for a TT kernel}\label{app::tt}
For the TT kernel \eqref{TT_toVw}, the transport matrices in
\eqref{ps:recurA} remain unchanged. The difference lies in the
convolution term. Define
\[
\mathcal C_j^{ab}g=g*_{k_j}(U_j)_{ab},\qquad
1\leq a\leq R_{j-1},\quad 1\leq b\leq R_j.
\]
In view of \eqref{sec2:localconv} and \eqref{sec2:ttaction}, we have
\begin{equation}\label{ps:theta}
	\Theta_V=\sum_{a_1=1}^{R_1}\cdots\sum_{a_{d-1}=1}^{R_{d-1}}
	\mathcal C_1^{1a_1}\mathcal C_2^{a_1a_2}\cdots\mathcal C_d^{a_{d-1}1}.
\end{equation}
At the partition after $z_j$, fixing $a_j=b$ separates each product
into two parts. Summing the products on the left over
$a_1,\ldots,a_{j-1}$ and those on the right over $a_{j+1},\ldots,a_{d-1}$
gives operators $\mathcal C_{\leq j}^{b}$ and $\mathcal C_{>j}^{b}$,
respectively. Denote their matrices in the bases $X_j$ and $Y_j$
by $D_{\leq j,b}$ and $D_{>j,b}$, defined as in \eqref{ps:Bcp} with
$\mathcal C_{\leq j,s}$ and $\mathcal C_{>j,s}$ replaced by these
two operators. 

For $K_\ell$, we retain both indices $a_{\ell-1}=a$ and $a_\ell=b$.
For $S_\ell$, only the index $a_\ell=b$ remains. Thus \eqref{ps:K}
and \eqref{ps:S} become
\begin{equation}\label{ps:localK}
	\begin{aligned}
		\partial_\tau K_\ell={}&
		-\frac{\hbar}{m}k_\ell\partial_{x_\ell}K_\ell
		+A_{\leq \ell-1} K_\ell+K_\ell A_{>\ell}^{\mathsf T}\\
		&+\sum_{a=1}^{R_{\ell-1}}\sum_{b=1}^{R_\ell}
		D_{\leq \ell-1,a}(\mathcal C_\ell^{ab}K_\ell)D_{>\ell,b}^{\mathsf T}.
	\end{aligned}
\end{equation}
\begin{equation}\label{ps:localS}
	\frac{\D S_\ell}{\D\tau}=
	-A_{\leq \ell} S_\ell-S_\ell A_{>\ell}^{\mathsf T}
	-\sum_{b=1}^{R_\ell} D_{\leq \ell,b} S_\ell D_{>\ell,b}^{\mathsf T}.
\end{equation}

The two sums in the core equation can be evaluated without expanding
\eqref{ps:theta}. Indeed, the left partial operators satisfy
$\mathcal C_{\leq j}^{b}=\sum_a\mathcal C_{\leq j-1}^{a}\mathcal C_j^{ab}$,
and a similar relation holds on the right. Using \eqref{ps:bases} gives
\begin{equation}\label{ps:recurTT}
	\begin{aligned}
		D_{\leq j,b}&=\sum_{a=1}^{R_{j-1}}\int_{\Omega_j}
		Q_j^{\mathsf T}D_{\leq j-1,a}(\mathcal C_j^{ab}Q_j)\,\D z_j,\\
		D_{>j-1,a}&=\sum_{b=1}^{R_j}\int_{\Omega_j}
		\widehat Q_jD_{>j,b}[\mathcal C_j^{ab}(\widehat Q_j^{\mathsf T})]\,\D z_j.
	\end{aligned}
\end{equation}
Unlike the independent recursions in \eqref{ps:recurCP}, each update
in \eqref{ps:recurTT} involves a sum over the adjacent TT index.
For instance, in the 6D case the middle core involves
$R_1R_2$ pairs of indices, whereas each boundary core has only one
free kernel index.

The sweep in Algorithm~\ref{ps:alg} applies with
\eqref{ps:cpK}, \eqref{ps:cpS} and \eqref{ps:recurCP} replaced by
\eqref{ps:localK}, \eqref{ps:localS} and \eqref{ps:recurTT}, respectively.
The boundary values are $D_{\leq 0,1}=D_{>d,1}=1$.

\section{Proof of the convolution estimate for the logarithmic potential}\label{app:sog-proof}
We prove the $d=2$ case of \cref{thm:sog-convolution}.
The case $d=3$ follows by the same argument in spherical coordinates.
\begin{proof}
In polar coordinates, let $\bk'=r\bm\omega$ with
$\bm\omega=(\cos\theta,\sin\theta)$ and set
\[
 A(r)=\int_0^{2\pi}\sin(2r\bx\cdot\bm\omega)
 f(\bx,\bk-r\bm\omega)\,\D\theta .
\]
By \eqref{soe:conv},
\[
 E(\bx,\bk)=\int_0^\infty [1-r^2S_M(r)]A(r)\,\frac{\D r}{r}
 =E_1+E_2+E_3,
\]
where the three integrals are taken over $(0,\delta)$, $[\delta,b]$
and $(b,\infty)$, respectively.

We first derive a bound valid for all $r>0$. Set $p_0=p_1\me^{-\eta}$.
Since $p_m-p_{m-1}=(1-\me^{-\eta})p_m$ and $\me^{-pr^2}$ decreases
with $p$, \eqref{soe:weights} gives
\[
 0\leq r^2S_M(r)
 \leq\frac{\eta}{1-\me^{-\eta}}\,
 r^2\sum_{m=1}^M\int_{p_{m-1}}^{p_m}\me^{-pr^2}\,\D p
 \leq\frac{\eta}{1-\me^{-\eta}}<2 .
\]
Here we used $0<\eta\leq1$ in the last inequality. Consequently,
\begin{equation}\label{2d global radial bound}
 |1-r^2S_M(r)|\leq1,\qquad r>0.
\end{equation}

For $0<r<\delta$, we exploit the oddness of the sine factor.
If $\bx=\mathbf 0$, then $A(r)=0$. Otherwise, let $\mathbf e=\bx/|\bx|$
and reflect $\bm\omega$ across the line perpendicular to $\mathbf e$,
\[
 \bm\omega^*=\bm\omega-2(\mathbf e\cdot\bm\omega)\mathbf e.
\]
This reflection preserves the angular measure and reverses the sign
of $\bx\cdot\bm\omega$. Averaging the two expressions for $A(r)$ yields
\[
 A(r)=\frac12\int_0^{2\pi}\sin(2r\bx\cdot\bm\omega)
 \big[f(\bx,\bk-r\bm\omega)-f(\bx,\bk-r\bm\omega^*)\big]\,\D\theta .
\]
The difference in brackets is bounded in absolute value by
$2rM_f^1|\mathbf e\cdot\bm\omega|$. It follows that
\[
 |A(r)|\leq 2r^2M_xM_f^1\int_0^{2\pi}
 |\mathbf e\cdot\bm\omega|^2\,\D\theta
 =2\pi M_xM_f^1 r^2.
\]
Combining this estimate with \eqref{2d global radial bound}, we obtain
\[
 |E_1|\leq 2\pi M_xM_f^1\int_0^\delta r\,\D r
 =\pi M_xM_f^1\delta^2.
\]
On $[\delta,b]$, \eqref{SOE error} and $|A(r)|\leq 2\pi M_f$ give
\[
 |E_2|\leq 2\pi M_f\varepsilon\int_\delta^b\frac{\D r}{r}
 =2\pi M_f\varepsilon\log\frac b\delta.
\]
Finally, since $|\bk-r\bm\omega|\geq r-M_k$, we have
\[
 |E_3|\leq 2\pi C_f\int_b^\infty\me^{-\beta(r-M_k)}\frac{\D r}{r}
 \leq \frac{2\pi C_f}{\beta b}\me^{-\beta(b-M_k)}.
\]
Under the support assumption, $r>b\geq M_k+R_f$ implies
$|\bk-r\bm\omega|>R_f$ and hence $E_3=0$. Adding the three bounds
completes the proof.
\end{proof}

\end{document}